\documentclass[12pt,a4paper]{article}
\usepackage[margin=28mm]{geometry}
\usepackage{amsmath,amssymb,amsthm,mathtools}
\usepackage{booktabs,array,color,comment}
\usepackage{xcolor}
\usepackage[T1]{fontenc}
\usepackage{lmodern,microtype}
\usepackage[colorlinks=true,linkcolor=blue!55!black,citecolor=blue!55!black,urlcolor=blue!55!black]{hyperref}

\usepackage{setspace}
\usepackage{tikz}
\usetikzlibrary{arrows.meta,calc,positioning}
\newcommand{\cfig}[2][0.62]{\begin{tikzpicture}[scale=#1,>=Stealth,baseline=-0.6ex]
  \draw[black!30] (0,0) circle (1);#2\fill (0,0) circle (0.9pt);\end{tikzpicture}}
\newcommand{\ray}[1]{\draw[->,thick] (0,0)--(#1:1);}
\newcommand{\dray}[1]{\draw[->,thick,shift={(#1+90:0.07)}] (0,0)--(#1:1);\draw[->,thick,shift={(#1-90:0.07)}] (0,0)--(#1:1);}
\newcommand{\oline}[1]{\draw[black!40,thin] (#1:1.22)--(#1+180:1.22);}
\newcommand{\rlab}[3][1.28]{\node[font=\scriptsize,inner sep=0pt] at (#2:#1) {#3};}

\newtheorem{theorem}{Theorem}
\newtheorem{lemma}[theorem]{Lemma}
\newtheorem{proposition}[theorem]{Proposition}
\newtheorem{corollary}[theorem]{Corollary}
\theoremstyle{definition}
\newtheorem{definition}{Definition}

\newtheorem{remark}{Remark}
\newcommand{\R}{\mathbb R}
\newcommand{\one}{\mathbf 1}
\newcommand{\tr}{\operatorname{tr}}
\newcommand{\diag}{\operatorname{diag}}
\newcommand{\rank}{\operatorname{rank}}

\newcommand{\ran}{\operatorname{ran}}
\newcommand{\calC}{\mathcal C}
\newcommand{\calE}{\mathcal E}
\newcommand{\Gram}{\operatorname{Gram}}

\newcommand{\Span}{\operatorname{span}}

\numberwithin{equation}{section}

\title{Global Convergence of the Pearson Correlation Map in Order Four}
\author{Che Cheng, Ting-Li Chen, Tsung-Hsi Tsai, Su-Yun Huang, Chun-houh Chen,\\ Hsiang-Ping Huang, I-Ping Tu\\[1ex]
\small Institute of Statistical Science, Academia Sinica}
\date{}

\begin{document}
\maketitle

\begin{abstract}
Let $\mathcal E_4$ denote the elliptope of real $4\times4$ correlation matrices, and let $F$ map a matrix to the Pearson correlation matrix of its rows.
We prove that, except at the all-ones matrix where row correlations are undefined, every orbit $R_{k+1}=F(R_k)$ is well defined and converges to a single fixed point.
The proof uses an exact rank-transition formula under centering, a geometric analysis of rank-two configurations, and a decomposition of rank-three dynamics according to the support and sign pattern of the kernel vector.
The resulting sectors are controlled by an antipodal-pair drift, volume and condition-number monotonicity, and convex-hull contraction.
A first-exit argument establishes convergence for orbits approaching the relevant fixed configurations.
We also obtain a complete classification of the fixed points, consisting of rank-one sign-fixed matrices, two isolated types and a continuous family of rank-two fixed points, and three types of rank-three fixed points. Moreover, for Lebesgue-almost every initial correlation matrix, the orbit converges to a rank-one sign-fixed matrix, although all iterates $R_k$, $k\geq 1$, have rank three.
\end{abstract}

\section{Introduction}\label{sec:introduction}

Repeated Pearson correlation is an early example of a nonlinear
matrix iteration arising in multivariate analysis.
Iterative intercolumnar correlation was introduced in the clustering
work of McQuitty and McQuitty--Clark
\cite{McQuitty1968,McQuittyClark1968}, and Breiger, Boorman,
and Arabie developed the CONCOR procedure for blockmodeling
relational data \cite{BreigerBoormanArabie1975}.
Chen later studied the same iteration through generalized
association plots, established its rank-reduction structure,
and analyzed the elliptical geometry that appears when the
rank reaches two \cite{Chen2002}.
Large-scale numerical work continues to show rapid and highly
structured convergence over a broad range of dimensions
\cite{AlhajjHassanEmpirical2025}, while finite-step probabilistic
bounds have recently been developed under random initialization
\cite{AlhajjHassanFinite2026}.

Despite the simple definition of the map, establishing
global convergence is challenging.
Although every orbit of a $4\times4$ correlation matrix has rank at most three after the
first iteration, its rank need not decrease further
in finitely many steps, even when the limiting matrix
has lower rank.
Thus, the analysis must account not only for dynamics
within each rank stratum but also for orbits approaching
lower-rank boundaries.
Kruskal gave an early local analysis near a prescribed two-class
sign pattern \cite{Kruskal1977}; a recent study identified a defect
in the stated quantitative one-step estimate and supplied a
corrected local quadratic bound \cite{AlhajjHassanLocal2026}.
In dimension three, global convergence has recently been
established by Alhajj Hassan \cite{AlhajjHassanN3_2026}:
every legal $3\times3$ orbit converges to one of seven fixed points.
The same work also provides the fixed-point classification,
a relative Lyapunov stability analysis, and a detailed study
of the basin geometry.

Order four is the first case left open there.
Among the open problems for $n\ge4$ listed in Section~11 of that work are the classification of the fixed points (Problem~1) and global convergence (Problem~2).
The present paper settles both for $n=4$ (Corollary~\ref{fixedpoints} and Theorem~\ref{main}).
It also answers two further questions from that list for $n=4$: no orbit approaches the all-ones matrix, even along a subsequence (Problem~6), and no fixed point of rank greater than one is locally asymptotically stable (the last question of Problem~3). Both are derived at the end of Section~\ref{sec:global}, where the stability notion is recalled.
Two features distinguish order four from order three.
First, for Lebesgue-almost every initial correlation matrix, every iterate after the first has rank three. In this rank-three setting, the projective kernel direction no longer determines the full correlation matrix: additional shape degrees of freedom remain.
Second, the set of fixed points is no longer finite.
It contains a compact one-parameter family $\calC$ of rank-two
fixed matrices (Section~\ref{ranktwo}).
Consequently, showing that an orbit approaches $\calC$ does not
by itself establish convergence to a single member of the family.
This requires a local analysis along the family together with
a first-exit capture argument (Section~\ref{sec:capture}).

The purpose of this paper is to prove global convergence in
order four. Let
\[
 \calE_4=\{R\in\R^{4\times4}:R=R^\top\succeq0,\
 \diag R=\one\},
 \qquad J=\one\one^\top,
 \qquad H=I-J/4.
\]
Here $R\succeq0$ means that $R$ is positive semidefinite.
For $R\in\calE_4\setminus\{J\}$ define
\[
 F(R)=D^{-1}RHRD^{-1},
 \qquad D=\diag(d_1,\ldots,d_4),
 \qquad d_i^2=(RHR)_{ii}.
\]
Here $H$ centers the rows of $R$, while $D$ normalizes their
centered Euclidean norms.
Thus $F(R)_{ij}$ is the Pearson correlation between
rows $i$ and $j$ of $R$. 
We call a correlation matrix $R\in\calE_4\setminus\{J\}$
{\it legal}, and an orbit legal if its initial matrix is legal.

\begin{theorem}[Global convergence in order four]\label{main}
For every $R_0\in\calE_4\setminus\{J\}$, the orbit
\[
 R_{k+1}=F(R_k),\qquad k\ge0,
\]
is well defined for all $k$ and converges to a matrix
$R_\infty\in\calE_4\setminus\{J\}$ satisfying
$F(R_\infty)=R_\infty$. Moreover:
\begin{itemize}
\item[(i)] up to a simultaneous permutation of rows and columns, $R_\infty$ is a nonconstant sign-fixed matrix, a rank-two fixed matrix of type $A$ or $B$ or a member of the family $\calC$, or a rank-three fixed matrix of type $P$, $Q$, or $T$, and these are all the legal fixed points;
\item[(ii)] for Lebesgue-almost every $R_0$, the limit $R_\infty$ is a sign-fixed matrix, and $\rank R_k=3$ for every $k\ge1$.
\end{itemize}
\end{theorem}

The fixed-point types named in (i) are defined in Sections~\ref{sec:structure}--\ref{sec:rankthree} and listed in Table~\ref{tab:fixedpoints}. Part~(i) is proved as Corollary~\ref{fixedpoints} and part~(ii) as Theorem~\ref{generic}. In part~(ii), Lebesgue measure is taken on the six free off-diagonal entries of a correlation matrix.
A sign-fixed matrix is a matrix $ss^\top$ with $s\in\{-1,1\}^4$ and $s\neq\pm\one$ (Definition~\ref{def:signtrap}).
It divides the four indices into two nonempty classes according to the sign of $s_i$, and after a simultaneous permutation of rows and columns it has the two-block form that Breiger, Boorman, and Arabie describe as the limit of CONCOR (page~334 of \cite{BreigerBoormanArabie1975}).
When the limit is a sign-fixed matrix, the paper does not give a general rule for determining which one is reached from the initial matrix.

\begin{table}[ht]
\centering
\caption{Fixed-point classification in order four.
Counts include distinct simultaneous row and column
permutations.}
\label{tab:fixedpoints}

\smallskip
\begin{tabular}{clc}
\hline
Rank & Fixed-point type & Number \\
\hline
1 & Sign-fixed matrices $ss^\top$, $s\neq\pm\one$ & 7 \\
\hline
2 & Type $A$ & 6 \\
  & Type $B$ & 12 \\
  & Continuous family $\calC$ & Uncountably many \\
\hline
3 & Type $P$ & 6 \\
  & Type $Q$ & 4 \\
  & Type $T$ & 1 \\
\hline
\end{tabular}
\end{table}

The proof has three main ingredients.
\begin{itemize}
\item
First, the centering operation gives the exact rank transition
\[
 \rank F(R)=\rank R-\mathbb I {\{\one\in\ran R\}},
\]
where $\ran R$ denotes the column space of $R$ and $\mathbb I\{\cdot\}$ denotes the indicator function.
Consequently, every orbit has rank at most three
after its first iteration.

\item
Second, convergence of all rank-at-most-two orbits
is established through planar Gram geometry
(Theorem~\ref{ranktwotheorem}).

\item
Third, a rank-three matrix has a one-dimensional kernel. The support and sign pattern of its kernel vector divide the dynamics into four sectors: positive support two, positive support three, positive full support, and mixed signs.
These sectors are controlled, respectively, by an antipodal-pair drift, volume monotonicity, condition-number monotonicity, and convex-hull contraction.
First-exit capture arguments then connect these dynamics to the previously analyzed boundary configurations and establish convergence to a single fixed point (Theorem~\ref{rankthreetheorem}).
\end{itemize}

\begin{figure}[ht]
\centering
\begin{tikzpicture}[>=Stealth,
  box/.style={draw,rounded corners=2pt,align=center,inner sep=3pt,font=\footnotesize,minimum width=3.1cm,minimum height=1.0cm},
  every path/.style={thick}]
  \node[box] (S34) at (0,5.6)    {positive full support\\[-1pt]{\scriptsize $T$}};
  \node[box] (S3pm) at (3.8,5.6) {mixed-sign kernel\\[-1pt]{\scriptsize no fixed point}};
  \node[box] (S33) at (1.9,4.2) {positive support three\\[-1pt]{\scriptsize $Q$}};
  \node[box] (S32) at (1.9,2.8) {positive support two\\[-1pt]{\scriptsize $P$}};
  \node[box] (S2)  at (1.9,1.4) {rank two\\[-1pt]{\scriptsize $A,\ B,\ \calC$}};
  \node[box] (S1)  at (1.9,0.0) {rank one\\[-1pt]{\scriptsize sign-fixed matrices}};
  \draw[->] (S34)--(S33);
  \draw[->] (S3pm)--(S33);
  \draw[->] (S33)--(S32);
  \draw[->] (S32)--(S2);
  \draw[->] (S2)--(S1);
  \draw[black!50,thin,dashed] (-1.6,2.1)--(5.4,2.1);
  \node[font=\scriptsize,anchor=south west,black!70] at (3.6,2.12) {rank three};
  \node[font=\scriptsize,anchor=north west,black!70] at (3.6,2.08) {rank $\le2$};
\end{tikzpicture}
\caption{The classes of legal matrices used in the analysis: the four kernel configurations in rank three, rank two, and rank one, each with the fixed-point types it contains. The limit of an orbit that starts in a given class lies in that class or in a class reached from it along the arrows; see Theorem~\ref{ranktwotheorem}, Propositions~\ref{pairglobal}, \ref{supportthree}, and~\ref{fullsupport}, and, for mixed-sign kernels, the discussion preceding Proposition~\ref{boundary}.}
\label{fig:sectors}
\end{figure}
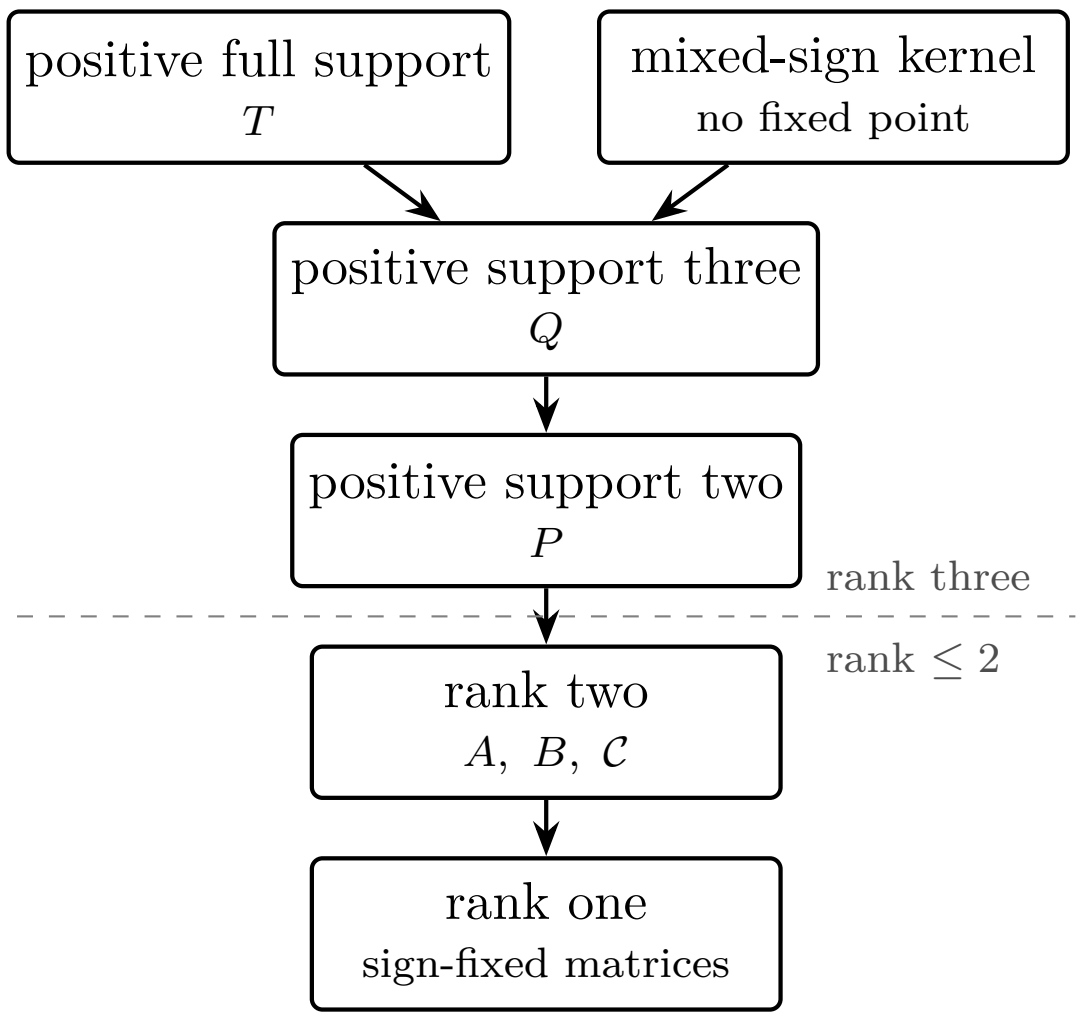

Figure~\ref{fig:sectors} shows these classes of matrices and the fixed-point types that each contains.

The elliptope and its rank/facial geometry have a substantial
independent literature; see, for example, Laurent and Poljak
\cite{LaurentPoljak1996}.
Here the geometry is used dynamically: rank strata,
Gram configurations, and kernel transport organize the orbit
and identify the possible routes to the boundary.
Beyond global convergence, we obtain a complete classification of the fixed points: rank-one sign-fixed matrices, two isolated types and a continuous family of rank-two fixed points, and three types of rank-three fixed points (Corollary~\ref{fixedpoints}).
We further show that, for Lebesgue-almost every
initial correlation matrix, the orbit converges
to a sign-fixed matrix, although its rank remains
three at every finite iteration after the first
(Theorem~\ref{generic}).

\paragraph{Organization.} The remainder of the paper is organized as follows. Section~\ref{sec:structure} establishes structural properties of the Pearson map, and Section~\ref{ranktwo} analyzes rank-at-most-two dynamics. Section~\ref{sec:rankthree} studies the four rank-three sectors, while Section~\ref{sec:capture} develops the boundary-capture arguments and establishes rank-three convergence. Section~\ref{sec:global} synthesizes the preceding results to establish global convergence and presents the complete fixed-point classification and the almost-everywhere
convergence theorem. Section~\ref{sec:conclusion} provides concluding remarks. The proofs are collected in the appendices.

\section{Structural properties of the Pearson map}
\label{sec:structure}

We first establish several structural properties of the Pearson map that reduce the global convergence problem to the analysis of rank-two and rank-three matrices. These results also show that every orbit enters a compact invariant set and provide convergence criteria based on sign traps and cluster points, which will be used in the subsequent analysis.

\begin{figure}[ht]
\centering
\begin{tikzpicture}[scale=0.84,>=Stealth,every node/.style={font=\scriptsize}]
\begin{scope}
  \draw[black!35] (0,0) circle (1);
  \draw[black!45,dashed] (30.3:1.45)--(210.3:1.45);
  \foreach \a/\l/\p in {15/y_1/right,50/y_2/above right,95/y_3/above,205/y_4/left}
     \draw[->,thick] (0,0)--(\a:1) node[\p=-1pt]{$\l$};
  \fill (0,0) circle (1pt);
  \node at (0,-1.3) {before: $y_i$};
\end{scope}
\begin{scope}[shift={(0,-3.4)}]
  \draw[black!35] (0,0) circle (1);
  \draw[black!45,rotate=30.3] (0,0) ellipse (1.595 and 0.850);
  \foreach \x/\y in {1.442/0.582,1.152/1.005,0.2/1.007,-1.411/-0.733}
     \draw[black!55] (0,0)--(\x,\y);
  \foreach \x/\y in {1.442/0.582,1.152/1.005,0.2/1.007,-1.411/-0.733}
     \fill[black!55] (\x,\y) circle (1pt);
  \draw[->,thick] (0,0)--(0.927,0.375);
  \draw[->,thick] (0,0)--(0.754,0.657);
  \draw[->,thick] (0,0)--(0.195,0.981);
  \draw[->,thick] (0,0)--(-0.887,-0.461);
  \node at (1.72,0.62) {$y_1'$};
  \node at (1.38,1.16) {$y_2'$};
  \node at (0.12,1.26) {$y_3'$};
  \node at (-1.68,-0.78) {$y_4'$};
  \fill (0,0) circle (1pt);
  \node at (0,-1.3) {after: gray $\Sigma_Y^{1/2}y_i$, black $y_i'$};
\end{scope}
\end{tikzpicture}
\caption{One step of the Pearson map for a planar configuration of four unit Gram vectors. Top: the vectors $y_1,\ldots,y_4$, at angles $15^\circ$, $50^\circ$, $95^\circ$, and $205^\circ$; the dashed line is the eigendirection of $\Sigma_Y$ with the larger eigenvalue. Bottom: the transformed vectors $\Sigma_Y^{1/2}y_i$ (gray), which lie on an ellipse, and their normalizations $y_i'$ (black), at angles approximately $22^\circ$, $41^\circ$, $79^\circ$, and $207.5^\circ$.}
\label{fig:onestep}
\end{figure}
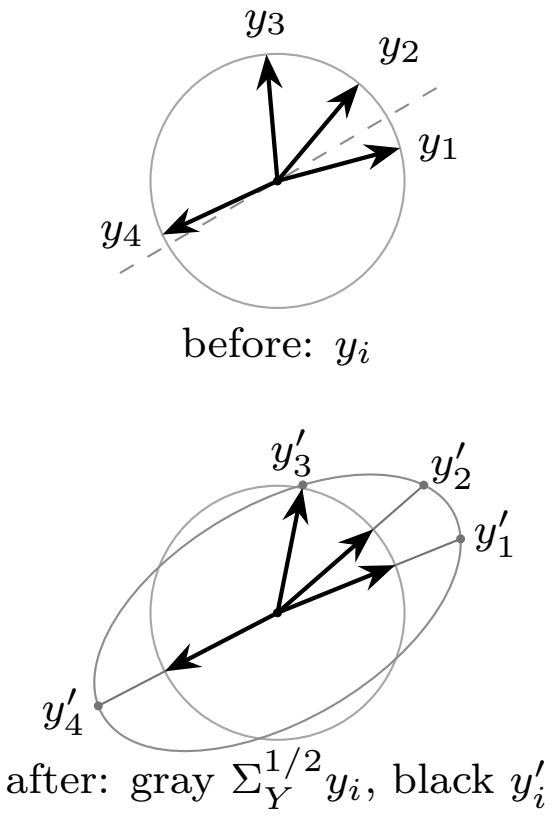

It is useful to interpret a correlation matrix through its Gram representation. Let
\[
R=YY^\top,\qquad
Y=\begin{pmatrix}
y_1^\top\\
\vdots\\
y_4^\top
\end{pmatrix},
\qquad \|y_i\|=1,\quad i=1,\ldots,4.
\]
Then $R_{ij}=y_i^\top y_j$, so $R$ is determined by
the pairwise inner products of four unit vectors.
The Pearson map has a simple interpretation in terms of these
Gram vectors. Let
\[
\Sigma_Y=Y^\top H Y
=\sum_{i=1}^4 (y_i-\bar y)(y_i-\bar y)^\top,
\qquad
\bar y=\frac14\sum_{i=1}^4 y_i.
\]
Here $\Sigma_Y$ is the centered scatter matrix of the Gram
vectors. Since
\[
RHR=Y\Sigma_Y Y^\top,
\]
the diagonal normalization matrix $D$ satisfies
\[
d_i^2=(RHR)_{ii}=y_i^\top\Sigma_Y y_i.
\]
Thus, the Pearson map first applies the common linear
transformation $\Sigma_Y^{1/2}$ to the Gram vectors and
then normalizes each transformed vector to unit length.
Writing $\operatorname{rownorm}(A)$ for the matrix obtained
by normalizing each nonzero row of $A$ to unit Euclidean
norm, the updated Gram representation is
\[
Y'=\operatorname{rownorm}(Y\Sigma_Y^{1/2})
  =D^{-1}Y\Sigma_Y^{1/2},
\]
and hence $F(R)=Y'Y'^\top$.
Figure~\ref{fig:onestep} illustrates one such step.

\begin{lemma}[Well-posedness, Gram representation, and rank transition]
\label{compact}
For $R\in\calE_4\setminus\{J\}$, the Pearson correlation
map $F(R)$ is well defined, and
\[
F(R)\in\mathcal K_4
=
\left\{
R\in\calE_4:
\min_{i<j}R_{ij}\le\frac34
\right\},
\]
where $\mathcal K_4$ is compact and invariant under $F$.
Moreover,
\[
\rank F(R)
=
\rank R-\mathbb I\{\one\in\operatorname{ran}R\}.
\]
Let $\ker R$ denote the kernel (null space) of $R$.
If $\rank R=3$ and $\ker R=\Span\{w\}$, then
$\one\in\operatorname{ran}R$ if and only if
$\one^\top w=0$.
In this case, $\rank F(R)=2$.
Otherwise, $\rank F(R)=3$ and
$\ker F(R)=\Span\{Dw\}$.
\end{lemma}

The bound $3/4=1-1/n$, with $n=4$, follows
from the centering and normalization argument
in the proof of Lemma~\ref{compact}.
The identity $\rank F(R)=\rank(RH)$ holds in every dimension.
Chen used it to show that the rank does not increase along an orbit (Lemma~3.1 in \cite{Chen2002}), and Alhajj Hassan states it together with the factorization of the map (Proposition~2 in \cite{AlhajjHassanN3_2026}).
The bound $3/4$ ensures that the image of $F$ remains
uniformly separated from $J$, where the
Pearson map is undefined.
The rank-transition formula also shows that
every orbit has rank at most three after its
first iteration.
Consequently, from the first iteration on, the Gram vectors $y_1,\ldots,y_4$ of each iterate can be taken in $\R^3$, determined up to a common orthogonal transformation. A legal orbit is then represented by four points moving on the unit sphere of $\R^3$, and each entry $R_{ij}=y_i^\top y_j$ is the cosine of the angle between the $i$th and $j$th points. An interactive web page accompanying this paper displays this motion, together with the entries of the iterates step by step, for an initial $4\times4$ correlation matrix chosen by the reader. The computations on that page are numerical illustrations and are not part of the proofs. The page is available from the authors on request.

We first describe the rank-one case.

\begin{definition}[Sign-fixed matrices and sign traps]
\label{def:signtrap}
A rank-one correlation matrix of the form
\[
S=ss^\top,\qquad
s\in\{-1,1\}^4,\qquad s\neq\pm\one,
\]
is called a {\sf sign-fixed matrix}.
For such a matrix $S$, an open neighborhood $\mathcal U_S$
of $S$ is called a {\sf sign trap} if every legal orbit
entering $\mathcal U_S$ remains in $\mathcal U_S$
and converges to $S$.
\end{definition}

Every sign-fixed matrix satisfies $F(S)=S$.
The excluded choices $s=\pm\one$ both give $S=J$,
where the Pearson map is undefined.
Thus, by Lemma~\ref{compact}, the global convergence
problem reduces to the analysis of rank-two and
rank-three dynamics.
The following lemma establishes useful convergence
properties involving sign traps and cluster points.

\begin{lemma}[Sign traps and finite cluster sets]
\label{finite}
Let $S$ be a sign-fixed matrix, and let
$\{R_k\}_{k\ge0}$ be a legal orbit.
The following statements hold.
\begin{enumerate}
\item
There exists a sign trap $\mathcal U_S$ for $S$.

\item
If $\{R_k\}_{k\ge0}$ has finitely many cluster points,
all of which are fixed matrices, then
$R_k$ converges to one of them.

\item
If $L$ is a cluster point of $\{R_k\}_{k\ge0}$ and
$F^m(L)\in\mathcal U_S$ for some $m\ge0$ and some sign trap $\mathcal U_S$ for $S$,
then $R_k$ eventually enters $\mathcal U_S$
and $R_k\to S$.
\end{enumerate}
\end{lemma}

\begin{remark}
Compactness guarantees that the cluster set of a
legal orbit is nonempty, but does not imply that
it is finite or consists entirely of fixed points.
The preceding lemma guarantees convergence if
the cluster set is a finite collection of fixed
points, or if some cluster point has a forward
iterate lying in a sign trap.
\end{remark}

The proofs of Lemmas~\ref{compact} and~\ref{finite}
are given in Appendix~\ref{app:structural}.

\section{Rank-two dynamics}\label{ranktwo}

For a legal correlation matrix $R$ with $\rank R\le2$, the matrix $R$ can be represented by four unit Gram vectors $y_1,\ldots,y_4\in\R^2$.
Throughout this section, a line means a line through the origin; two unit vectors on the same line are therefore identical or antipodal.
If all four vectors lie on one line, then $R$ has rank one and is sign-fixed, as discussed in Section~\ref{sec:structure}.
It remains to analyze rank-two configurations, which occupy at least two distinct lines.
A distinguished family of rank-two fixed points arises when the centered scatter matrix of the planar Gram vectors is a scalar multiple of the identity.

\begin{definition}[The family $\calC$]
\label{def:C}
Let $\calC$ denote the collection of rank-two correlation
matrices $R=YY^\top$ whose planar Gram vectors satisfy
\[
\Sigma_Y=Y^\top H Y=cI_2
\]
for some $c>0$.
\end{definition}

For $R\in\calC$, the Gram update gives
\[
Y'
=\operatorname{rownorm}(Y\Sigma_Y^{1/2})
=\operatorname{rownorm}(\sqrt{c}\,Y)
=Y,
\]
and hence $F(R)=R$.
Thus, every matrix in $\calC$ is a fixed point
of the Pearson map.
An important feature of $\calC$ is that it contains
a continuous family of distinct rank-two fixed points,
rather than a finite collection.
An explicit parametrization of $\calC$ is given in Appendix~\ref{app:ranktwo}, equation~\eqref{Cfamily}.

\begin{figure}[ht]
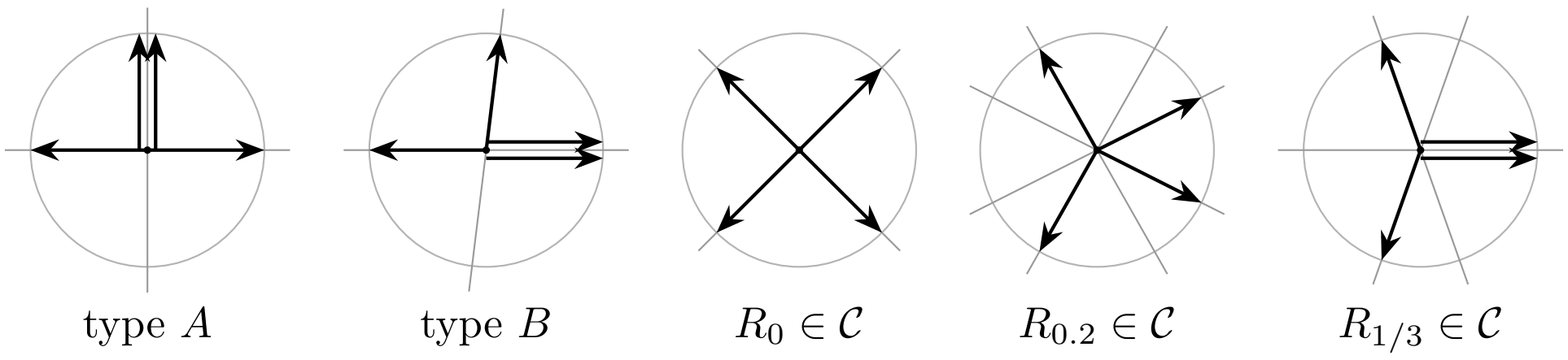

\centering
\begin{tabular}{@{}ccccc@{}}
\cfig[0.95]{\oline{0}\oline{90}\ray{0}\ray{180}\dray{90}} &
\cfig[0.95]{\oline{0}\oline{83.05}\dray{0}\ray{180}\ray{83.05}} &
\cfig[0.95]{\oline{45}\oline{135}\ray{45}\ray{-45}\ray{135}\ray{225}} &
\cfig[0.95]{\oline{26.77}\oline{-26.77}\oline{119.53}\oline{240.47}\ray{26.77}\ray{-26.77}\ray{119.53}\ray{240.47}} &
\cfig[0.95]{\oline{0}\oline{109.47}\oline{250.53}\dray{0}\ray{109.47}\ray{250.53}}\\[4pt]
{\footnotesize type $A$} & {\footnotesize type $B$} & {\footnotesize $R_0\in\calC$} & {\footnotesize $R_{0.2}\in\calC$} & {\footnotesize $R_{1/3}\in\calC$}
\end{tabular}
\caption{Planar Gram configurations of rank-two fixed points. Thin lines are the lines through the origin that carry the vectors, and a doubled arrow marks two identical vectors. From left to right: type $A$; type $B$, where the fourth vector makes an angle of approximately $83^\circ$ with the identical pair, since its correlation with that pair is $\rho$; and the members $R_t$ of $\calC$ in the parametrization~\eqref{Cfamily} for $t=0$, $t=0.2$, and $t=1/3$.}
\label{fig:ranktwofixed}
\end{figure}

Besides $\calC$, there are two other rank-two fixed-point
types, denoted by $A$ and $B$.
They are described through their planar Gram representations:
\[
A=\Gram(u,-u,v,v),\qquad u\perp v,
\]
and
\[
B=\Gram(x,x,-x,y),\qquad x^\top y=\rho,
\]
where $u,v,x,y$ are unit vectors in $\R^2$,
$\Gram(z_1,\ldots,z_4)$ denotes the matrix
$(z_i^\top z_j)_{i,j=1}^4$, and $\rho$ is the
unique solution in $(3/25,1/8)$ of
\begin{equation}\label{rho}
14\rho-1-\rho^2
=
4\sqrt2\,\rho\sqrt{1-\rho^2}.
\end{equation}
Numerically, $0.121<\rho<0.122$. To understand the role of $\rho$, consider the family
$\Gram(x,x,-x,y)$ with $x^\top y=r\in(-1,1)$.
The Pearson map preserves this configuration type
but generally changes the correlation $r$.
The configuration is a fixed point precisely when
$r=\rho$.
Thus, $\rho$ determines the isolated rank-two
fixed-point type $B$.
Written out, with the vectors in the order above,
\[
A=\begin{pmatrix}
1&-1&0&0\\
-1&1&0&0\\
0&0&1&1\\
0&0&1&1
\end{pmatrix},
\qquad
B=\begin{pmatrix}
1&1&-1&\rho\\
1&1&-1&\rho\\
-1&-1&1&-\rho\\
\rho&\rho&-\rho&1
\end{pmatrix}.
\]
All simultaneous row and column permutations of $A$ and $B$ are included.
Figure~\ref{fig:ranktwofixed} shows planar Gram configurations of these fixed points.

\begin{theorem}[Rank-two convergence]
\label{ranktwotheorem}
Every legal rank-at-most-two orbit converges to a fixed
matrix, which is either a sign-fixed matrix, a matrix
of type $A$ or $B$, or a member of $\calC$.
Moreover, its limit belongs to $\calC$ if and only if
$R_0\in\calC$, in which case $R_k=R_0$ for all $k\ge0$.
\end{theorem}

In particular, the second assertion implies that no nonstationary rank-at-most-two orbit can converge to a member of the continuous fixed-point family $\calC$. The proof distinguishes planar Gram configurations according to the number and arrangement of their lines through the origin, treating two-line configurations, configurations in an open half-plane, three-line configurations outside an open half-plane, and four surrounding lines. The complete analysis is given in Appendix~\ref{app:ranktwo}.
Figure~\ref{fig:cases} shows one configuration of each kind.

\begin{figure}[ht]
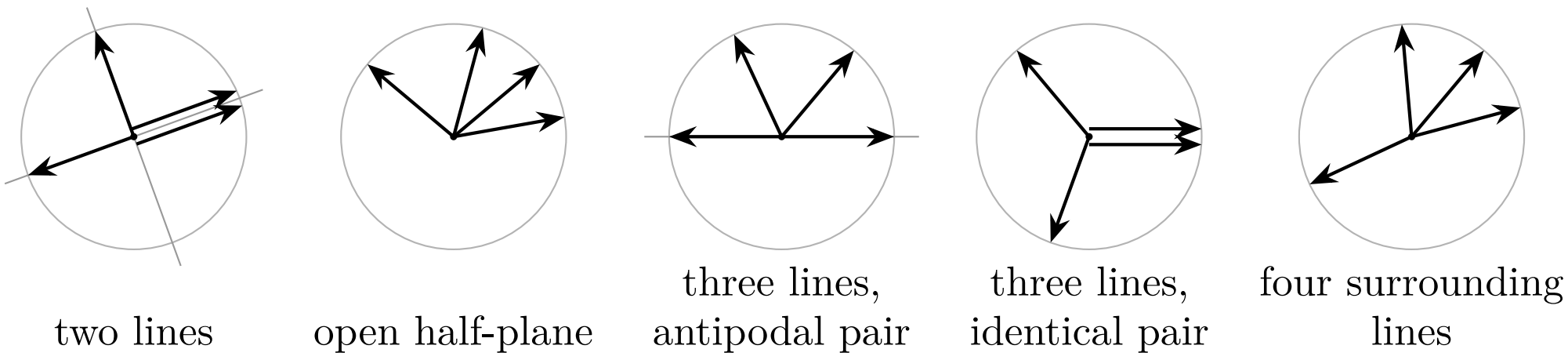

\centering
\begin{tabular}{@{}ccccc@{}}
\cfig[0.95]{\oline{20}\oline{110}\dray{20}\ray{200}\ray{110}} &
\cfig[0.95]{\ray{10}\ray{40}\ray{75}\ray{140}} &
\cfig[0.95]{\oline{0}\ray{0}\ray{180}\ray{50}\ray{115}} &
\cfig[0.95]{\dray{0}\ray{130}\ray{250}} &
\cfig[0.95]{\ray{15}\ray{50}\ray{95}\ray{205}}\\[4pt]
{\footnotesize two lines} & {\footnotesize open half-plane} & {\footnotesize \shortstack{three lines,\\antipodal pair}} & {\footnotesize \shortstack{three lines,\\identical pair}} & {\footnotesize \shortstack{four surrounding\\lines}}
\end{tabular}
\caption{The planar Gram configurations distinguished in the proof of Theorem~\ref{ranktwotheorem}: two lines; at least three lines with all four vectors in an open half-plane; three lines not in an open half-plane, where the line carrying two vectors carries an antipodal pair or an identical pair; and four lines surrounding the origin.}
\label{fig:cases}
\end{figure}

\section{Rank-three dynamics}\label{sec:rankthree}

Suppose $\rank R=3$ and $\ker R=\Span\{w\}$. By Lemma~\ref{compact}, if $\one^\top w=0$, then $\rank F(R)=2$, and the subsequent dynamics are covered by Theorem~\ref{ranktwotheorem}.
Otherwise, the rank remains three and $\ker F(R)=\Span\{Dw\}$, where $D$ is diagonal with strictly positive entries.
Thus, as long as the rank remains three, the support and sign pattern of the kernel vector are preserved under iteration.
Since $R$ has unit diagonal entries, the kernel vector
cannot have support of size one.
The relation $Rw=0$ is equivalent to $\sum_{i=1}^4 w_i y_i=0$.
In particular, a nonnegative kernel vector expresses
the origin as a convex combination of the Gram vectors.
Up to permutation of coordinates and multiplication of
$w$ by $-1$, there are four possible cases,
each with a natural geometric interpretation:

\begin{itemize}
\item
{\it Positive support two:}
$w$ has exactly two nonzero entries, both positive.
The corresponding Gram vectors form an antipodal pair.

\item
{\it Positive support three:}
$w$ has exactly three nonzero entries, all positive.
The origin lies in the interior of the triangular face
formed by the corresponding three Gram vectors.

\item
{\it Positive full support:}
$w$ is strictly positive.
The origin lies in the interior of the tetrahedron
formed by the four Gram vectors.

\item
{\it Mixed-sign kernel:}
$w$ has both positive and negative entries.
The origin lies outside the convex hull of the
four Gram vectors.
\end{itemize}

The following analysis classifies the rank-three fixed points and establishes convergence for each of the four kernel configurations described above.
The positive-support-two, positive-support-three,
and positive-full-support sectors contain only fixed
points of types $P$, $Q$, and $T$, respectively,
while the mixed-sign sector contains no rank-three fixed points.
Thus, together with their simultaneous row and column
permutations, $P$, $Q$, and $T$ exhaust the rank-three
fixed points.
The limit of an orbit, however, need not belong to
its initial sector. For example, a nonstationary
orbit in the positive-support-three sector may
converge to $P$, as described in
Proposition~\ref{supportthree}.
The three matrices are
\[
P=
\begin{pmatrix}
1&-1&0&0\\
-1&1&0&0\\
0&0&1&1/3\\
0&0&1/3&1
\end{pmatrix},
\qquad
Q=
\begin{pmatrix}
\frac32 I_3-\frac12 J_3&0\\
0&1
\end{pmatrix},
\qquad
T=\frac43 H,
\]
where $I_3$ and $J_3$ denote the $3\times3$ identity
and all-ones matrices, respectively.

Figure~\ref{fig:sectors} in Section~\ref{sec:introduction} summarizes the classes of matrices used in the analysis, together with the fixed-point types that they contain.

\subsection{Positive support two: an antipodal pair}
\label{subsec:pstwo}

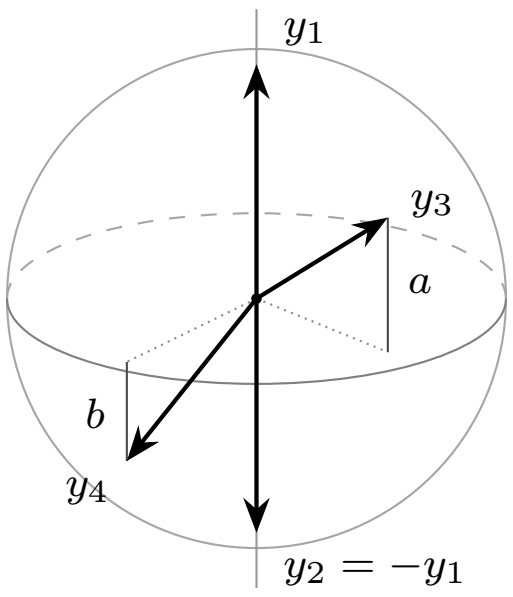
\begin{figure}[ht]
\centering
\begin{tikzpicture}[scale=1.65,>=Stealth,every node/.style={font=\scriptsize}]
  \draw[black!35] (0,0) circle (1);
  \draw[black!35,dashed] (1,0) arc[start angle=0,end angle=180,x radius=1,y radius=0.342];
  \draw[black!50] (-1,0) arc[start angle=180,end angle=360,x radius=1,y radius=0.342];
  \draw[black!40,thin] (0,-1.16)--(0,1.16);
  \draw[black!45,thin,densely dotted] (0,0)--(0.5265,-0.2146) (0,0)--(-0.5197,-0.2539);
  \draw[black!70,thin] (0.5265,0.3244)--(0.5265,-0.2146);
  \draw[black!70,thin] (-0.5197,-0.6512)--(-0.5197,-0.2539);
  \draw[->,thick] (0,0)--(0,0.9397);
  \draw[->,thick] (0,0)--(0,-0.9397);
  \draw[->,thick] (0,0)--(0.5265,0.3244);
  \draw[->,thick] (0,0)--(-0.5197,-0.6512);
  \fill (0,0) circle (0.6pt);
  \node[right] at (0.02,1.07) {$y_1$};
  \node[right] at (0.02,-1.08) {$y_2=-y_1$};
  \node[right] at (0.53,0.38) {$y_3$};
  \node[below left] at (-0.50,-0.63) {$y_4$};
  \node[right] at (0.52,0.06) {$a$};
  \node[left] at (-0.52,-0.46) {$b$};
\end{tikzpicture}
\caption{A configuration with an antipodal pair. The vectors $y_1$ and $y_2=-y_1$ are drawn at the poles of the unit sphere, and $a=y_1^\top y_3$ and $b=y_1^\top y_4$ are the heights of $y_3$ and $y_4$ over the equatorial plane.}
\label{fig:antipodal}
\end{figure}

Suppose the kernel vector has positive support of size two.
After a permutation of coordinates, we may write
\[
w=(w_1,w_2,0,0)^\top,
\qquad w_1,w_2>0.
\]
Since $Rw=0$, the corresponding Gram vectors satisfy
\[
w_1y_1+w_2y_2=0.
\]
As $y_1$ and $y_2$ are unit vectors, this implies
$w_1=w_2$ and $y_2=-y_1$.
Thus, the two Gram vectors form an antipodal pair.
Writing
\[
a=y_1^\top y_3,\qquad
b=y_1^\top y_4,\qquad
c=y_3^\top y_4,
\]
the correlation matrix takes the form
\[
R =YY^\top =
\begin{pmatrix}
1&-1&a&b\\
-1&1&-a&-b\\
a&-a&1&c\\
b&-b&c&1
\end{pmatrix}.
\]
We write $R(a,b,c)$ for this matrix, and call the set of legal correlation matrices that take this form after a simultaneous permutation of rows and columns the \emph{antipodal sector}.
Besides the rank-three matrices with positive support two, it contains matrices of rank at most two, namely those for which $y_1$, $y_3$, and $y_4$ are linearly dependent.
By Lemma~\ref{compact}, since $\one^\top w>0$,
the rank remains three under the Pearson map,
and the support and sign pattern of the kernel
vector are preserved.
Consequently, every finite iterate $R_k$ remains
in the positive-support-two sector, with the
Gram vectors indexed by 1 and 2 remaining
antipodal, although the limiting matrix
may have lower rank.
Define
\[
\tau=\max\{|a|,|b|\}. 
\]
Thus, $\tau$ measures the largest absolute correlation
between a vector in the antipodal pair and either
of the remaining two Gram vectors.
Figure~\ref{fig:antipodal} shows this configuration.

\begin{lemma}[Strict maximum drift]\label{pairdrift}
For a legal orbit $\{R_k\}_{k\ge0}$ in the antipodal sector, if $0<\tau(R_k)<1$, then
\[
\tau(R_{k+1})>\tau(R_k).
\]
\end{lemma}

The lemma establishes strict increase of $\tau$ whenever $0<\tau<1$. The endpoint cases require separate consideration: $\tau=0$ allows nonstationary orbits, whereas $\tau=1$ corresponds to configurations of rank at most two. The following proposition describes convergence in all three cases.

\begin{proposition}[Convergence for configurations with an antipodal pair]
\label{pairglobal}
Let $R_0=R(a_0,b_0,c_0)$ be a legal correlation matrix with an antipodal pair, not necessarily of rank three. Then the orbit $\{R_k\}_{k\ge0}$ converges to a fixed matrix $R_\infty$. Writing $\tau_k=\tau(R_k)$, the following cases hold.
\begin{enumerate}
\item[(1)] If $\tau_0=0$, then $\tau_k=0$ for all $k\ge0$. The orbit converges to the square configuration in $\calC$ if $c_0<1/3$, is stationary at $P$ if $c_0=1/3$, and converges to a fixed point of type $A$ if $c_0>1/3$.

\item[(2)] If $0<\tau_0<1$, then $\tau_k$ increases strictly to one, and $R_\infty$ is either a permutation of $B$ or a sign-fixed matrix.

\item[(3)] If $\tau_0=1$, then $\rank R_0\le2$ and $\tau_k=1$ for all $k\ge0$. The orbit is stationary if $R_0$ is of type $B$ or sign-fixed; otherwise, it converges to a sign-fixed matrix.
\end{enumerate}
In particular, $\rank R_\infty=3$ if and only if $R_0$ is a simultaneous row and column permutation of $P$, in which case the orbit is stationary.
\end{proposition}

The boundary case $\tau_0=1$ corresponds to a rank-at-most-two configuration and is covered by Theorem~\ref{ranktwotheorem}. Thus, Proposition~\ref{pairglobal} provides a complete description of convergence for rank-three matrices in the antipodal sector.
Geometrically, $\tau_k\to1$ means that one of the
remaining Gram vectors becomes asymptotically
parallel or antiparallel to the antipodal pair,
leading to a limiting configuration of rank at most two.
The proofs of Lemma~\ref{pairdrift} and
Proposition~\ref{pairglobal} are given in
Appendix~\ref{app:rankthree}.

\subsection{Positive support three}

Suppose the kernel vector has positive support of size three.
After a permutation of coordinates, we may write
\[
w=(w_1,w_2,w_3,0)^\top,
\qquad w_1,w_2,w_3>0.
\]
By Lemma~\ref{compact}, since $\one^\top w>0$,
the rank remains three and the positive-support-three
condition is preserved at every finite iteration.

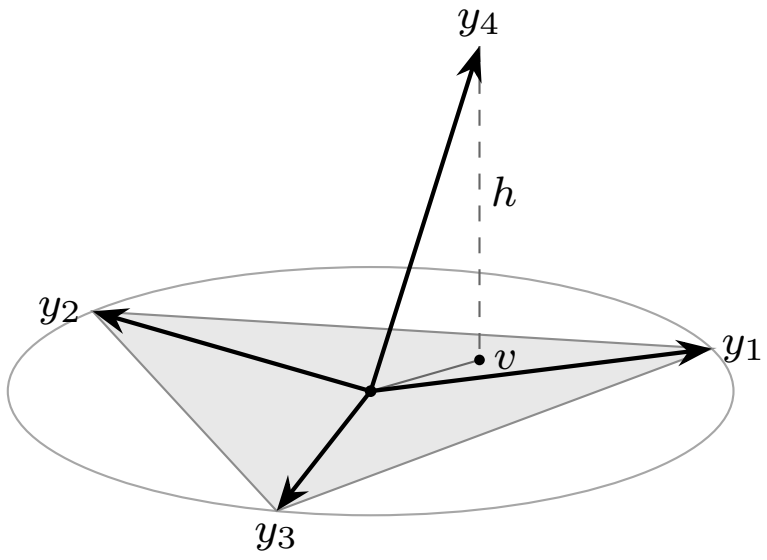
\begin{figure}[ht]
\centering
\begin{tikzpicture}[x=2.4cm,y=2.4cm,>=Stealth,every node/.style={font=\scriptsize}]
  \draw[black!35] (0,0) ellipse [x radius=1,y radius=0.342];
  \fill[black!9] (0.940,0.117)--(-0.766,0.220)--(-0.259,-0.330)--cycle;
  \draw[black!45] (0.940,0.117)--(-0.766,0.220)--(-0.259,-0.330)--cycle;
  \draw[black!60] (0,0)--(0.300,0.086);
  \draw[dashed,black!60] (0.300,0.951)--(0.300,0.086);
  \draw[->,thick] (0,0)--(0.940,0.117) node[right,inner sep=1.5pt] {$y_1$};
  \draw[->,thick] (0,0)--(-0.766,0.220) node[left,inner sep=1.5pt] {$y_2$};
  \draw[->,thick] (0,0)--(-0.259,-0.330) node[below,inner sep=2pt] {$y_3$};
  \draw[->,thick] (0,0)--(0.300,0.951) node[above,inner sep=1.5pt] {$y_4$};
  \fill (0.300,0.086) circle (1pt) node[right,inner sep=2.5pt] {$v$};
  \node[right,inner sep=2pt] at (0.300,0.55) {$h$};
  \fill (0,0) circle (1.1pt);
\end{tikzpicture}
\caption{A configuration with positive support three. The vectors $y_1,y_2,y_3$ lie in a plane through the origin, drawn at an angle, and the origin lies inside their triangle (gray). The fourth vector $y_4$ lies outside this plane; $v$ is its orthogonal projection onto the plane and $h$ is its height over it.}
\label{fig:supportthree}
\end{figure}

The first three Gram vectors span a two-dimensional plane through the origin in $\R^3$, while the fourth lies outside this plane.
See Figure~\ref{fig:supportthree}.
For $i=1,2,3$, let
\[
\Delta_i=\det(R_{-i,-i}),
\]
where $R_{-i,-i}$ denotes the principal submatrix obtained
by deleting row and column $i$ of $R$.
Since the first three Gram vectors are linearly
dependent, $\det(R_{-4,-4})=0$, whereas
$\Delta_1,\Delta_2,\Delta_3>0$.
Each $\Delta_i$ is the squared volume of the parallelepiped
spanned by the three Gram vectors $y_j$ with $j\ne i$.
Define
\[
V=(\Delta_1\Delta_2\Delta_3)^{1/3},
\]
the geometric mean of these squared volumes.
Geometrically, $V$ measures both the spread of
the first three Gram vectors within their plane
and the magnitude of the component of the fourth
vector orthogonal to that plane.
Thus, $V$ can approach zero either because the
limiting configuration has rank at most two or because
the positive dependence among the first three vectors
degenerates to an antipodal pair.

\begin{proposition}[Convergence for positive support three]
\label{supportthree}
Every legal orbit $\{R_k\}_{k\ge0}$ in the positive-support-three sector satisfies
\[
V(R_{k+1})\le V(R_k),
\]
with equality if and only if $R_k$ is a simultaneous row and column permutation of $Q$.
Moreover, the orbit converges to a fixed matrix $R_\infty$, and exactly one of the following holds:
\begin{enumerate}
\item[(1)] $R_0$ is a permutation of $Q$, and the orbit is stationary, with $R_k=R_0$ for all $k\ge0$.

\item[(2)] The orbit is nonstationary and $R_\infty$ is a rank-three fixed point of type $P$.

\item[(3)] The orbit is nonstationary and $\rank R_\infty\le2$.
\end{enumerate}
In cases (2) and (3), $V(R_k)\to0$.
\end{proposition}

The monotonicity of $V$ provides the main mechanism for
controlling the rank-three dynamics in this sector.
The proof is given in Appendix~\ref{app:rankthree},
with the boundary-capture argument developed in
Section~\ref{sec:capture}.

\subsection{Mixed-sign kernels}

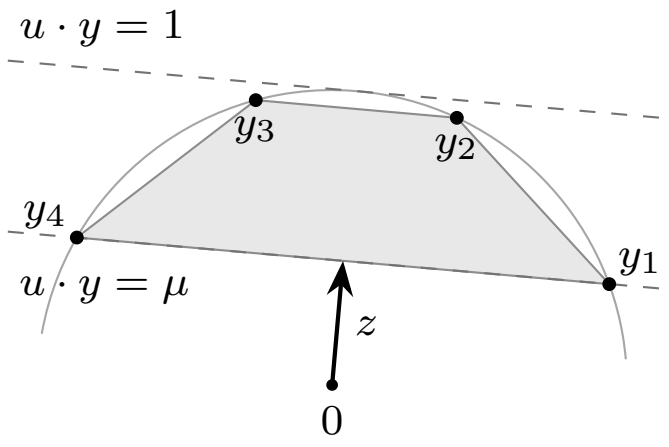
\begin{figure}[ht]
\centering
\begin{tikzpicture}[x=1.95cm,y=1.95cm,>=Stealth,every node/.style={font=\scriptsize}]
  \draw[black!35] (170:1) arc (170:5:1);
  \fill[black!9] (0.940,0.342)--(0.423,0.906)--(-0.259,0.966)--(-0.866,0.500)--cycle;
  \draw[black!45] (0.940,0.342)--(0.423,0.906)--(-0.259,0.966)--(-0.866,0.500)--cycle;
  \draw[dashed,black!55] (-1.10,0.520)--(1.15,0.324);
  \draw[dashed,black!55] (-1.10,1.100)--(1.15,0.903);
  \foreach \p in {(0.940,0.342),(0.423,0.906),(-0.259,0.966),(-0.866,0.500)} \fill \p circle (1.3pt);
  \draw[->,thick] (0,0)--(0.037,0.421);
  \fill (0,0) circle (1.1pt) node[below] {$0$};
  \node[right,inner sep=3pt] at (0.02,0.20) {$z$};
  \node[anchor=north west,inner sep=2pt] at (-1.10,0.41) {$u\cdot y=\mu$};
  \node[anchor=south west,inner sep=2pt] at (-1.10,1.11) {$u\cdot y=1$};
  \node[above right,inner sep=1.5pt] at (0.940,0.342) {$y_1$};
  \node[below,inner sep=3pt] at (0.423,0.906) {$y_2$};
  \node[below,inner sep=3pt] at (-0.259,0.966) {$y_3$};
  \node[above left,inner sep=1.5pt] at (-0.866,0.500) {$y_4$};
\end{tikzpicture}
\caption{The distance $\mu(R)$ when the origin lies outside the convex hull of the Gram vectors, in a planar sketch. Gray: the convex hull; $z$ is its point nearest to the origin, so that $\|z\|=\mu(R)$. With $u=z/\mu(R)$, every Gram vector satisfies $\mu(R)\le u\cdot y_i\le1$ and therefore lies between the two dashed lines; this is used in the proof of Lemma~\ref{mu} in Appendix~\ref{app:mixed}.}
\label{fig:hull}
\end{figure}

A mixed-sign kernel vector has both positive and negative coordinates, with support of size two, three, or four. For $R\in\calE_4$, define
\[
\mu(R)
=
\left\{\min_{\alpha_i\ge0,\ \sum_i\alpha_i=1}
\alpha^\top R\alpha\right\}^{1/2}.
\]
Since $R=YY^\top$, we have
\[
\alpha^\top R\alpha
=
\left\|\sum_{i=1}^4\alpha_i y_i\right\|^2.
\]
Thus, $\mu(R)$ is the distance from the origin to the
convex hull of the four unit Gram vectors.
In particular, $\mu(R)=0$ if and only if the origin
belongs to this convex hull, or equivalently, there
exists a nonzero vector $\alpha\ge0$ such that
$R\alpha=0$.
Figure~\ref{fig:hull} illustrates this distance.

\begin{lemma}[Convex-hull contraction]\label{mu}
For every legal $R\in\calE_4$,
\[
\mu(F(R))
\le
\frac{\sqrt3}{2}\,
\frac{\mu(R)}{1+\mu(R)}.
\]
Consequently,
\[
\mu(R_k)\longrightarrow0
\]
along every legal orbit.
\end{lemma}

If $\rank R=3$ and its one-dimensional kernel has
mixed signs, then $\mu(R)>0$.
The contraction inequality therefore gives
\[
\mu(F(R))<\mu(R),
\]
so $F(R)\ne R$.
Hence, there are no rank-three fixed points with
mixed-sign kernels.
Moreover, since $\mu(R_k)\to0$ and $\mu$ is continuous,
every cluster point $L$ satisfies $\mu(L)=0$.
Consequently, $\ker L$ contains a nonzero
nonnegative vector.
If an orbit with a mixed-sign kernel has a rank-three
cluster point $L$, this nonnegative kernel vector
must have at least one zero coordinate.
Otherwise, its strict positivity would contradict
the preservation of the mixed-sign kernel pattern
along rank-three iterates.
Geometrically, the origin therefore lies on an edge
or a triangular face of the tetrahedron formed by the Gram vectors of $L$,
rather than in its interior.
This observation leads to the following boundary-capture
result.

\begin{proposition}[Boundary capture and mixed-sign convergence]
\label{boundary}
Suppose a legal orbit has a rank-three cluster point
whose kernel contains a nonzero nonnegative vector with at
least one zero coordinate.
Then the orbit converges.
Moreover, every legal rank-three orbit with a
mixed-sign kernel converges.
\end{proposition}

The proofs are given in Appendix~\ref{app:rankthree}. The first assertion of Proposition~\ref{boundary} will also be used in the positive-full-support analysis below.

\subsection{Positive full support}

Suppose the kernel vector is strictly positive.
By Lemma~\ref{compact}, the rank remains three
and the kernel remains strictly positive at every
finite iteration.
Let $X$ be the $4\times3$ matrix whose rows are the
unit vectors corresponding to the vertices of a
regular tetrahedron centered at the origin in $\R^3$.
Every rank-three correlation matrix in this sector
can be represented as
\[
R_M
=
\Lambda^{-1}XMX^\top\Lambda^{-1},
\qquad M\succ0,
\]
where
\[
\Lambda
=
\diag\left(
\sqrt{x_1^\top Mx_1},\ldots,
\sqrt{x_4^\top Mx_4}
\right),
\]
and $x_i^\top$ denotes the $i$th row of $X$.
The matrix $M$ is uniquely determined up to a
positive scalar multiple.
Geometrically, $M$ describes the shape of the
Gram configuration relative to the regular tetrahedron.
When $M$ is a scalar matrix, the configuration is
regular and $R_M=T$.
Otherwise, $M$ describes an anisotropic deformation
of the regular tetrahedron.
Under the Pearson map, the associated positive-definite matrix $M\in\R^{3\times3}$ is updated to 
\[
M'=MC(M)M,\qquad
{\rm where}~
C(M)=X^\top\Lambda^{-1}H\Lambda^{-1}X\succ0.
\]
The condition number of $M$ is scale-invariant
and measures the anisotropy of the Gram configuration.
The following lemma describes its evolution.

\begin{lemma}[Strict condition-number increase]
\label{condition}
Let
\[
\kappa(M)
=
\frac{\lambda_{\max}(M)}
{\lambda_{\min}(M)}.
\]
Then
\[
\kappa(M')\ge\kappa(M),
\]
with equality only when $M=cI_3$ for some $c>0$.
For every nonscalar orbit,
\[
\kappa(M_k)\longrightarrow\infty.
\]
\end{lemma}

\begin{proposition}[Convergence for positive full support]
\label{fullsupport}
Every legal orbit $\{R_k\}_{k\ge0}$ in the
positive-full-support sector converges to
a fixed matrix $R_\infty$.
Moreover, $R_\infty=T$ if and only if $R_0=T$,
in which case $R_k=R_0$ for all $k\ge0$.
Every other orbit in this sector converges
either to a fixed matrix of rank at most two
or to a rank-three fixed point of type $P$ or $Q$.
\end{proposition}

For a nonscalar orbit, the divergence of
$\kappa(M_k)$ forces the orbit toward the boundary
of the positive-full-support sector.
The convergence conclusion follows from the
boundary-capture results.
The proofs are given in Appendix~\ref{app:rankthree}.

\section{Boundary capture for rank-three dynamics}
\label{sec:capture}

The rank-three analysis in the preceding section
shows that nonstationary orbits are often driven
toward the boundary of their respective sectors.
However, approaching a boundary does not by itself
establish convergence to a single matrix.
In particular, a rank-three orbit may approach
the rank-two fixed-point set while retaining rank
three at every finite iteration.
The purpose of this section is to show that
accumulation near the relevant boundary fixed points
or fixed sets forces convergence of the entire orbit.

To measure the transverse component relative to
the rank-two stratum, define
\[
\nu(R)=\lambda_3(R),
\]
where $\lambda_3(R)$ is the third largest eigenvalue
of $R$.
Since $R\succeq0$, we have $\nu(R)=0$ if and only if
$\rank R\le2$.
Thus, $\nu(R)$ measures the remaining rank-three
component of a matrix approaching the rank-two boundary.
Near the rank-two fixed points, this component
contracts quadratically under the Pearson map.

\begin{lemma}[Quadratic contraction near rank two]
\label{quadratic}
There exist neighborhoods of $A$, $B$, and $\calC$,
and a constant $K>0$, such that
\[
\nu(F(R))\le K\nu(R)^2
\]
for every legal $R$ in these neighborhoods.
\end{lemma}

The quadratic contraction controls the approach
to the rank-two boundary, but it does not by itself
guarantee convergence to a particular fixed point.
The remaining difficulty is to rule out an orbit
that repeatedly approaches a boundary fixed set
and then leaves its neighborhood.
To address this, let $\Omega$ denote the cluster
set of an orbit, that is, the set of limits of
its convergent subsequences.
As established in Appendix~\ref{app:structural},
$\Omega$ is nonempty, compact, and forward invariant
under $F$, and consists of matrices of rank at most three.
The key idea is to argue by contradiction.
Suppose an orbit repeatedly approaches a fixed point
or fixed set but does not converge.
By considering successive exits from a small
neighborhood and taking subsequential limits,
we obtain a backward chain of cluster points.
Such a chain stays in the closure of the smaller neighborhood at every backward step, while its most recent point lies outside the smaller neighborhood itself.
We call this point a \emph{first-exit point}: it is a limit of the iterates at which the orbit first leaves the smaller neighborhood, taken over successively longer stays in it.
The following lemma formalizes this construction.
Near rank-two fixed points, quadratic contraction
forces the backward chain to consist of rank-two
matrices.
The local convergence estimates and previously
established sector results are then used to
rule out the nonconvergent behavior.

\begin{lemma}[Backward chains from first exits]
\label{exit}
Suppose a nonconvergent legal orbit has a cluster point
in $\calC$ or at a fixed point of type
$A$, $B$, $P$, $Q$, or $T$.
Then there exist sufficiently small neighborhoods
$U$ and $V$ of $\calC$ in the former case,
or of the particular fixed point in the latter case,
with $\overline U\subset V$, where $\overline U$
denotes the closure of $U$, such that
the cluster set $\Omega$ contains a sequence
\[
L_0,L_{-1},L_{-2},\ldots
\]
satisfying
\[
F(L_{-m})=L_{-m+1},
\qquad m\ge1,
\]
where $L_{-m}\in\overline U$ for every $m\ge1$,
while $L_0\in V\setminus U$ is a nonfixed
first-exit point.
\end{lemma}

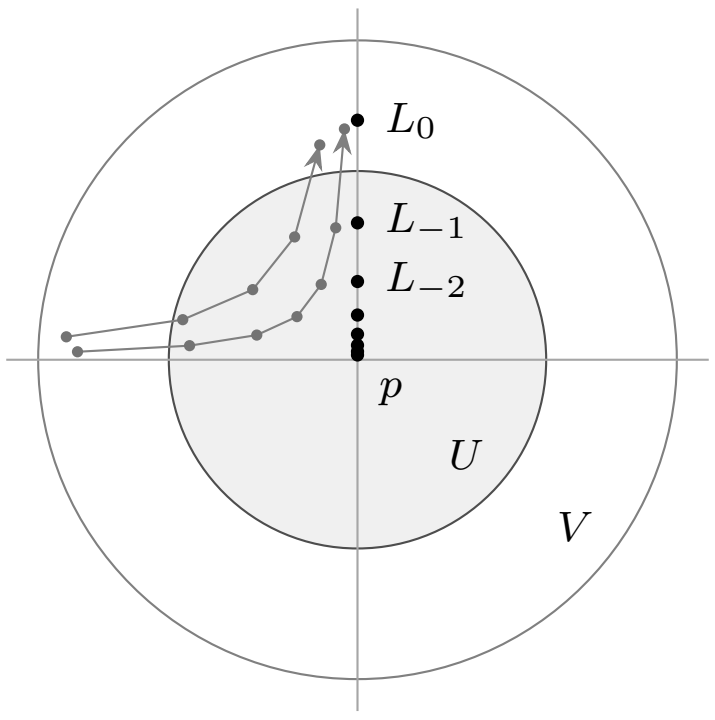
\begin{figure}[ht]
\centering
\begin{tikzpicture}[scale=0.96,>=Stealth,every node/.style={font=\scriptsize}]
  \draw[black!50] (0,0) circle (2.2);
  \fill[black!6] (0,0) circle (1.3); \draw[black!70] (0,0) circle (1.3);
  \draw[black!35,thin] (-2.42,0)--(2.42,0) (0,-2.42)--(0,2.42);
  \draw[black!50,thin,->] plot coordinates {(-2.006,0.158) (-1.204,0.276) (-0.722,0.483) (-0.433,0.846) (-0.26,1.48)};
  \foreach \x/\y in {-2.006/0.158,-1.204/0.276,-0.722/0.483,-0.433/0.846,-0.26/1.48} \fill[black!55] (\x,\y) circle (1.1pt);
  \draw[black!50,thin,->] plot coordinates {(-1.929,0.055) (-1.157,0.097) (-0.694,0.170) (-0.417,0.297) (-0.25,0.519) (-0.15,0.909) (-0.09,1.59)};
  \foreach \x/\y in {-1.929/0.055,-1.157/0.097,-0.694/0.170,-0.417/0.297,-0.25/0.519,-0.15/0.909,-0.09/1.59} \fill[black!55] (\x,\y) circle (1.1pt);
  \foreach \y in {1.65,0.943,0.539,0.308,0.176,0.100,0.057,0.033} \fill (0,\y) circle (1.3pt);
  \node[right] at (0.04,1.65) {$L_0$}; \node[right] at (0.04,0.943) {$L_{-1}$}; \node[right] at (0.04,0.539) {$L_{-2}$};
  \node[below right] at (0,0.02) {$p$};
  \node at (0.75,-0.65) {$U$}; \node at (1.5,-1.15) {$V$};
\end{tikzpicture}
\caption{Schematic picture of the first-exit construction of Lemma~\ref{exit} near a fixed point $p$, with neighborhoods $U$ and $V$ such that $\overline U\subset V$. Gray: two visits of the orbit to $U$, each followed until the orbit leaves $U$. Black: the backward chain $L_0,L_{-1},L_{-2},\ldots$ of cluster points, with $L_{-m}\in\overline U$ for $m\ge1$ and $L_0\in V\setminus U$.}
\label{fig:exit}
\end{figure}

Figure~\ref{fig:exit} gives a schematic picture of the sets and points in Lemma~\ref{exit}.

Combining the first-exit argument with the quadratic
contraction and local convergence estimates gives
the following capture result.

\begin{proposition}[Capture of boundary cluster points]
\label{capture1}
If a legal orbit has a cluster point of rank at
most two, or a cluster point of type $P$, then
the orbit converges.
\end{proposition}

The fixed point $Q$ requires a separate local
capture argument.

\begin{lemma}[Capture at $Q$]\label{Qcapture}
If a legal orbit has a cluster point of type $Q$,
then the orbit converges.
\end{lemma}

The preceding sector analyses, together with the
boundary-capture results, yield the following
convergence theorem for rank-three matrices.

\begin{theorem}[Rank-three convergence]
\label{rankthreetheorem}
Every legal orbit starting from a rank-three
correlation matrix converges to a fixed point.
\end{theorem}

The proofs of Lemmas~\ref{quadratic}, \ref{exit},
and~\ref{Qcapture}, Proposition~\ref{capture1},
and Theorem~\ref{rankthreetheorem}, together with
the supporting local estimates, are given in
Appendix~\ref{app:capture}.

\section{Global convergence and fixed points}
\label{sec:global}

We now combine the preceding results to establish
global convergence (Theorem~\ref{main}).
By Lemma~\ref{compact}, every orbit has rank at most
three after its first iteration.
The rank-one dynamics are stationary, while
Theorems~\ref{ranktwotheorem} and
\ref{rankthreetheorem} establish convergence
for rank-at-most-two and rank-three orbits,
respectively.
Together, these results establish global convergence
in order four.
The same analysis yields the following complete
fixed-point classification.

\begin{corollary}[Fixed-point classification]
\label{fixedpoints}
The complete set of legal fixed points in $\calE_4$
consists of the nonconstant sign-fixed matrices,
the rank-two types $A$ and $B$ and the family $\calC$,
and the rank-three types $P$, $Q$, and $T$,
including all simultaneous row and column permutations.
In particular, there are exactly $6+4+1=11$
labeled rank-three fixed matrices.
\end{corollary}

The preceding corollary identifies all possible
fixed-point limits, summarized by rank and type in
Table~\ref{tab:fixedpoints} of Section~\ref{sec:introduction}.

\begin{theorem}[Almost-everywhere convergence to sign-fixed matrices]
\label{generic}
For Lebesgue-almost every $R_0\in\calE_4$,
the orbit $R_{k+1}=F(R_k)$ converges to a
sign-fixed matrix. Moreover,
\[
\rank R_k=3,\qquad k\ge 1.
\]
\end{theorem}

Here, Lebesgue measure refers to the six free
off-diagonal entries of a correlation matrix.
Thus, for almost every initial correlation matrix,
the limiting matrix has rank one, although the
rank remains three at every finite iteration
after the first.
The proofs of Theorem~\ref{main}, 
Corollary~\ref{fixedpoints}
and Theorem~\ref{generic}, 
together with the logical order of the supporting arguments,
are given in Appendix~\ref{app:final}.

These results also answer two further questions from Section~11 of \cite{AlhajjHassanN3_2026} for $n=4$.
Problem~6 there asks whether an orbit can approach $J$ along a subsequence.
It cannot: by Lemma~\ref{compact}, every iterate $R_k$ with $k\ge1$ lies in $\mathcal K_4$, so one of its off-diagonal entries is at most $3/4$.
The last question of Problem~3 asks whether a fixed point of rank greater than one can be locally asymptotically stable.
In Definition~6 of \cite{AlhajjHassanN3_2026}, which is stated there for order three, local asymptotic stability requires in particular that every orbit starting in some relative neighborhood of the fixed point converge to it.
By Theorem~\ref{generic}, the initial matrices whose orbits converge to a fixed point of rank greater than one form a set of Lebesgue measure zero, whereas every nonempty relatively open subset of $\calE_4$ has positive measure, because $\calE_4$ is convex with nonempty interior.
Hence every relative neighborhood of a fixed point of rank greater than one contains initial matrices whose orbits do not converge to it, and so no such fixed point is locally asymptotically stable.

\section{Concluding remarks}\label{sec:conclusion}

We have established global convergence of the Pearson correlation iteration for every legal $4\times4$ correlation matrix, together with a complete classification of its fixed points.
Moreover, for Lebesgue-almost every initial correlation matrix, the orbit converges to a rank-one sign-fixed matrix, although every iterate $R_k$, $k\ge1$, has rank three.
The proof of global convergence is organized according to rank and kernel geometry. After the first iteration, the rank is at most three. Rank-two dynamics are analyzed through planar Gram configurations, while rank-three dynamics are classified according to the support and sign pattern of the one-dimensional kernel. Different sectors require different monotonicity and contraction arguments, together with boundary capture to establish convergence to a single fixed point.
The interactive web page introduced in Section~\ref{sec:structure} shows the orbit numerically, step by step, for an initial matrix chosen by the reader.
For every class of legal matrices in Figure~\ref{fig:sectors} and every type of fixed point that the results above do not exclude as a limit of orbits starting in that class, the page also provides at least one initial matrix whose computed orbit comes close to a fixed point of that type, to within $10^{-10}$.

Compared with order three, order four presents
additional challenges. The kernel direction of a
rank-three matrix no longer determines its Gram
configuration, leaving additional shape degrees
of freedom. Moreover, the fixed-point set contains
a continuous family $\calC$ of rank-two matrices,
so approaching the fixed-point set does not by
itself guarantee convergence to a single fixed
point. These features make the geometric analysis
and boundary-capture arguments essential.

For $n\ge5$, the geometry becomes more complicated.
In particular, lower-rank strata may have
multidimensional kernels, and the rank-three and
kernel-sector arguments developed here do not
directly extend to higher orders.
Whether global convergence continues to hold
in higher orders remains an open problem.

The nineteen numbered theorems, lemmas, propositions, and corollaries of this paper have also been formalized in the Lean~4 proof assistant with the Mathlib library. For each of them, the corresponding Lean statements are proved, without the placeholder \texttt{sorry} and with only the standard axioms of Lean. The formal proofs do not always use the same intermediate results as the proofs written here. The formalization is available at
\begin{center}
\url{https://github.com/gap-convergence-group/pearson-map-order-four}
\end{center}

\section*{Use of AI Tools}

Large language models (ChatGPT and Claude) were used to generate initial drafts of mathematical proofs, and later to check the manuscript and suggest revisions. The authors reviewed, reorganized, and rewrote the proofs, and revised the main text to make the paper clearer and more accessible to readers. The Lean~4 formalization described in Section~\ref{sec:conclusion} and the interactive web page were developed with the assistance of AI coding tools, including Claude Code (Claude~5 models, including Opus and Fable) and Codex (GPT-6 models, including Astra and Sol). The authors take full responsibility for the content of this paper.

\appendix

\section{Preliminaries and proofs for Section~\ref{sec:structure}: Structural properties}
\label{app:structural}

\subsection{Notation and conventions}
\label{app:fixedpoints}

Throughout, $e_i$ denotes the $i$th standard basis
vector in $\R^4$.

\paragraph{Named fixed matrices.}

The rank-one fixed points are the sign-fixed matrices
$ss^\top$, with nonconstant $s\in\{\pm1\}^4$,
defined in Section~\ref{sec:structure}.
The rank-two fixed points consist of types $A$ and $B$,
defined in Section~\ref{ranktwo}, and the compact
scalar rank-two family $\calC$, parametrized in
\eqref{Cfamily}.
The parameter $\rho$ associated with type $B$
is defined by \eqref{rho}.
The rank-three fixed matrices $P$, $Q$, and $T$
are displayed in Section~\ref{sec:rankthree}.
Each named fixed-point type includes all matrices
obtained from its representative by simultaneous
row and column permutations.
Thus, there are six distinct matrices of type $P$,
four of type $Q$, and one of type $T$.
A matrix $R\in\calE_4$ is \emph{legal} if $R\ne J$,
and $\mathcal K_4$ is the compact invariant set
defined in Lemma~\ref{compact}.

\begin{figure}[ht]
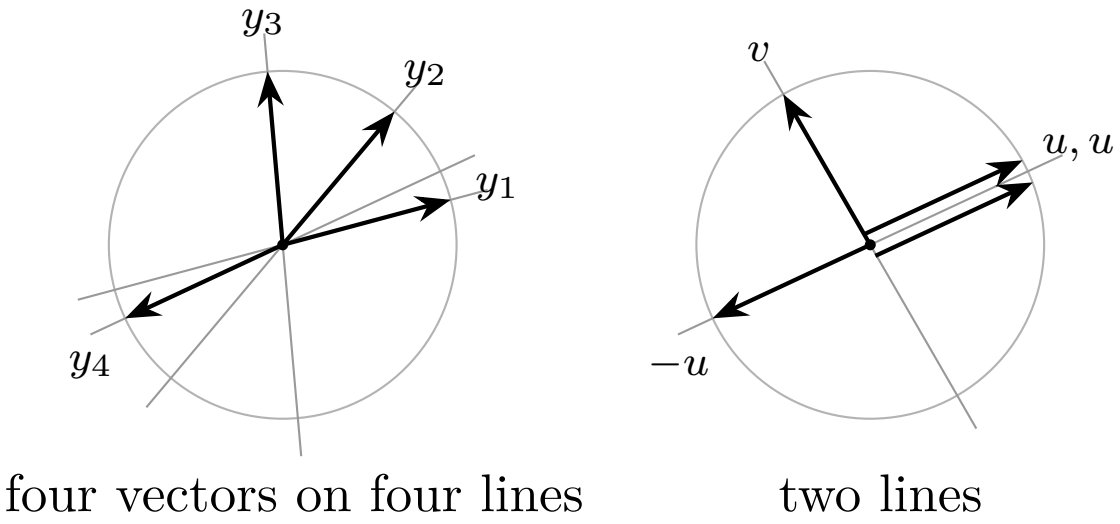

\centering
\begin{tabular}{@{}cc@{}}
\cfig[1.15]{\oline{15}\oline{50}\oline{95}\oline{205}\ray{15}\ray{50}\ray{95}\ray{205}\rlab{15}{$y_1$}\rlab{50}{$y_2$}\rlab{95}{$y_3$}\rlab[1.3]{212}{$y_4$}} &
\cfig[1.15]{\oline{25}\oline{120}\dray{25}\ray{205}\ray{120}\rlab[1.32]{25}{$u,u$}\rlab[1.3]{212}{$-u$}\rlab{120}{$v$}}\\[4pt]
{\footnotesize four vectors on four lines} & {\footnotesize two lines}
\end{tabular}
\caption{Lines and rays. Left: four Gram vectors on four distinct lines. Right: two lines; one of them carries an identical pair $u,u$ and the opposite vector $-u$, and the other carries a single vector $v$.}
\label{fig:linesrays}
\end{figure}

\paragraph{Lines and rays.}
In the planar (rank-two) analysis of Appendix~\ref{app:ranktwo}, a \emph{line} is an undirected one-dimensional subspace of $\R^2$ and a \emph{ray} keeps its direction. Two Gram rows ``on one line'' may be identical or opposite; the distinction between these two cases is essential for the no-return property in Appendix~\ref{app:ranktwo}. The \emph{square} is the configuration $\Gram(u,-u,v,-v)$ with $u\perp v$, the member $t=0$ of \eqref{Cfamily}.
Figure~\ref{fig:linesrays} shows two examples.

\paragraph{Cluster sets.}
For an orbit $\{R_k\}_{k\ge0}$ in $\calE_4\setminus\{J\}$ we write
\[
 \Omega=\bigcap_{N\ge0}\overline{\{R_k:k\ge N\}}
\]
for its cluster set, the set of limits of convergent subsequences. Since $R_k\in\mathcal K_4$ for $k\ge1$ and $\mathcal K_4$ is compact, $\Omega$ is nonempty and compact. It is forward invariant, $F(\Omega)\subset\Omega$, because $F$ is continuous on $\mathcal K_4$: if $R_{k_j}\to L$, then $R_{k_j+1}\to F(L)$. Finally, every point of $\Omega$ has rank at most three, since $\rank R_k\le3$ for $k\ge1$ and rank is lower semicontinuous; in particular, in a sufficiently small neighborhood of a rank-three matrix such as $P$ or $Q$, every point of $\Omega$ has rank exactly three. The orbit converges if and only if $\Omega$ is a single point.

\subsection{Proofs of Lemmas~\ref{compact} and~\ref{finite}}\label{app:structureproofs}
\begin{proof}[Proof of Lemma~\ref{compact}]
In this proof, $n=4$. Let $r_i$ denote the $i$th row of $R$.
If $d_i=0$, then all entries of $r_i$ are equal.
Since $R_{ii}=1$, they must all equal one.
The unit Gram vectors must therefore all coincide,
giving $R=J$. Otherwise put
$v_i=r_iH/d_i$. The vector $v_i$ has zero
coordinate sum and norm one, and coordinate $i$ is maximal.
If $M,m$ are its maximum and minimum, then
$0\le\sum_\ell((v_i)_\ell-m)(M-(v_i)_\ell)=-1-nmM$.
Thus $M-m\ge2/\sqrt n$. 
Choose an index $j$ such that $(v_i)_j=m$.
Since $R_{jj}=1\ge R_{j\ell}$ for every $\ell$,
the $j$th coordinate of $v_j$ is maximal.
Consequently,
\[
(v_i-v_j)\cdot(e_i-e_j)
=(M-m)+\big((v_j)_j-(v_j)_i\big)
\ge M-m.
\]
Therefore
$F(R)_{ij}=1-\|v_i-v_j\|^2/2\le1-1/n$.
This proves legality of all further iterates and invariance of $\mathcal K_4$ under $F$.
If $R_{ab}\le1-1/n$, its unit Gram vectors satisfy
$R_{ia}+R_{ib}\le\sqrt{4-2/n}$. For each $i$, some $j\in\{a,b\}$ satisfies $R_{ij}\le t=\sqrt{1-1/(2n)}$.
Writing $\bar r_i$ for the row mean gives
$d_i^2\ge(1-\bar r_i)^2+(R_{ij}-\bar r_i)^2\ge(1-t)^2/2$.
Thus the normalizers $d_i$ are bounded below by a positive constant on $\mathcal K_4$, so that $F$ is continuous on this compact set; this is the continuity used above for the forward invariance of cluster sets.
Finally, since $RHR=(HR)^\top(HR)$,
\[
\ker(RHR)=\{z:Rz\in\R\one\}.
\]
Consequently,
\[
\dim\ker(RHR)
=
\dim\ker R+
\mathbb I\{\one\in\operatorname{ran}R\}.
\]
Since $D$ is invertible, this gives the rank-transition
formula. When $\one\notin\operatorname{ran}R$,
we have $\ker(RHR)=\ker R$, and hence
$\ker F(R)=D\ker R$, proving the kernel
transport assertion.
\end{proof}

\begin{proof}[Proof of Lemma~\ref{finite}]
(1) At a sign-fixed matrix $S=ss^\top$, let
$u=s^\top H/\|s^\top H\|$.
Consider $R(\varepsilon)=S+\varepsilon Z$,
where $Z$ is an arbitrary symmetric matrix
with zero diagonal 
and $|\varepsilon|$ is sufficiently small.
Let
\[
v_i(\varepsilon)
=
\frac{e_i^\top R(\varepsilon)H}
{\|e_i^\top R(\varepsilon)H\|}.
\]
Then $v_i(0)=s_i u$.
Writing $d_i=\|e_i^\top SH\|$ and
$h_i=e_i^\top ZH$, differentiation gives
\[
v_i'(0)
=
\frac{1}{d_i}
\left[
h_i-\big(h_iv_i(0)^\top\big)v_i(0)
\right].
\]
Consequently, $v_i'(0)u^\top=0$.
Since $F(R)_{ij}=v_iv_j^\top$, it follows that
\[
\left.\frac{d}{d\varepsilon}
F(R(\varepsilon))_{ij}\right|_{\varepsilon=0}
=
v_i'(0)v_j^\top+v_i(v_j'(0))^\top=0.
\]
Thus $DF(S)=0$.
Since the normalization denominators remain positive
in a full affine neighborhood of $S$, the map $F$
is twice continuously differentiable there.
Together with $F(S)=S$ and $DF(S)=0$,
Taylor's theorem gives
\[
\|F(R)-S\|\le C\|R-S\|^2
\]
for every symmetric matrix $R$ with unit diagonal
that is sufficiently close to $S$.
Consequently, a sufficiently small neighborhood
of $S$ is invariant under $F$, and every orbit
entering it converges to $S$.
This establishes the existence of a sign trap.

(2) Since every cluster point is fixed,
compactness and continuity give $\|R_{k+1}-R_k\|\to0$.
Indeed, any subsequence violating this
convergence would have a further subsequence
converging to a fixed point, yielding a
contradiction by continuity.
Small disjoint neighborhoods of the finitely
many fixed points contain the tail of the orbit.
Since the successive differences vanish,
the orbit cannot move between these
neighborhoods indefinitely.
Thus, the cluster set consists of a single
fixed point, and the orbit converges.

(3) For the last assertion, suppose $L$ is a cluster
point and $F^m(L)\in\mathcal U_S$ for some $m\ge0$.
Continuity of $F^m$ implies that the orbit
eventually enters $\mathcal U_S$.
The trapping property then gives convergence
to $S$.
\end{proof}

\section{Proofs for Section~\ref{ranktwo}: Rank-two dynamics}\label{app:ranktwo}

The purpose of this section is to prove
Theorem~\ref{ranktwotheorem} by analyzing
planar Gram configurations according to their
geometric structure.
The proof is organized into five parts:
\begin{itemize}
\item[(1)]
We establish convergence for two-line configurations.

\item[(2)]
We develop a boundary principle that guarantees
convergence when all cluster points have at most
two lines.

\item[(3)]
We analyze configurations with at least three
lines whose Gram vectors lie in an open half-plane, followed
by the remaining three-line configurations.

\item[(4)]
We study the remaining four-line configurations,
whose Gram vectors are not contained in any
open half-plane.

\item[(5)]
We characterize the continuous fixed-point
family $\calC$ and establish the no-return
property, completing the proof of
Theorem~\ref{ranktwotheorem}.
\end{itemize}

\subsection{Two lines, finite boundary fixed points}

For a two-line Gram configuration, choose a signed incidence matrix $E\in\R^{4\times2}$ whose rows belong to $\{(\pm1,0),(0,\pm1)\}$. Then
\[
R=E\begin{pmatrix}1&r\\r&1\end{pmatrix}E^\top,
\qquad -1<r<1.
\]
Put
\[
E^\top HE=
\begin{pmatrix}a&b\\b&c\end{pmatrix},
\qquad \Delta=ac-b^2.
\]
If $E$ has exactly two distinct rows, then
$HE$ has rank one. Consequently, $F(R)$ is
a rank-one sign-fixed matrix, and the orbit
becomes stationary after one iteration.
Otherwise, $E$ has at least three distinct rows,
so $E^\top HE$ is positive definite and $\Delta>0$.
Direct normalization gives
\[
F(R)=E
\begin{pmatrix}
1&g(r)\\
g(r)&1
\end{pmatrix}E^\top,
\]
where
\begin{equation}\label{twoline}
g(r)=\frac{N(r)}
{\sqrt{N(r)^2+\Delta(1-r^2)^2}},
\qquad
N(r)=b(1+r^2)+(a+c)r.
\end{equation}
Thus, the matrix iteration reduces to the scalar
iteration $r_{k+1}=g(r_k)$, with $E$ fixed.
To determine whether the scalar iteration
increases or decreases, we introduce the
auxiliary function
\[
\phi(r)=\frac{r}{1+r^2}
\bigl(a+c-\sqrt\Delta\sqrt{1-r^2}\bigr).
\]
It is strictly increasing: the first factor
$r/(1+r^2)$ is strictly increasing, and
$r\sqrt{1-r^2}/(1+r^2)$ has derivative at most
$(1-r^2)/(1+r^2)^2$, while $a+c>\sqrt\Delta$.
The endpoint limits of $\phi$ are
$\pm(a+c)/2$, whose absolute values exceed $|b|$.
Thus, $\phi(r)=-b$ has a unique solution $r_*$.
Since the transform $x/\sqrt{1-x^2}$ is strictly
increasing on $(-1,1)$, comparison using
\eqref{twoline} gives
\[
\operatorname{sign}(g(r)-r)
=
\operatorname{sign}(\phi(r)+b).
\]
Consequently, $g(r)<r$ for $r<r_*$, whereas
$g(r)>r$ for $r>r_*$.
Every nonfixed orbit is therefore monotone
toward $-1$ or $1$ and converges to a
nonconstant sign-fixed matrix.

Since there are finitely many choices of $E$ and
each configuration in which $E$ has at least three distinct rows has a unique
scalar fixed point $r_*$, the set of two-line
fixed matrices is finite.
For four rows, the two lines contain either
two rows each (the $2+2$ partition) or three
rows on one line and one on the other
(the $3+1$ partition).
Enumeration of these configurations yields only
the square $\Gram(u,-u,v,-v)$, with $u\perp v$
(the member $t=0$ of the family \eqref{Cfamily}
below), and the fixed-point types $A$ and $B$.
For the $2+2$ partition, a line is called
balanced if its two rows have opposite signs.
If both lines are balanced, $r_*=0$ gives
the square; if only one line is balanced,
the fixed point is of type $A$.
If neither line is balanced, centering
reduces the rank to one.
For the $3+1$ partition, a rank-two fixed point
requires the three rows on the same line to
contain both signs.
Reversing their common basis direction if
necessary gives two copies of $x$ and one
of $-x$.
The corresponding fixed point is of type $B$,
with $\rho$ satisfying \eqref{rho}.
Squaring this equation gives
\[
33\rho^4-28\rho^3+166\rho^2-28\rho+1=0,
\]
while the original unsquared equation selects
the root specified in \eqref{rho}.

\subsection{Positive-definite matrices and their boundary}
\label{metricboundary}

Fix a rank-two Gram factor $X$ whose rows
$x_i^\top$ occupy at least three distinct lines.
Its orbit stays in the family
\[
R_X(M)_{ij}
=
\frac{x_i^\top Mx_j}
{\sqrt{x_i^\top Mx_i}\sqrt{x_j^\top Mx_j}},
\qquad M\succ0.
\]
Indeed, the normalized Gram factor is
$Y=D_M^{-1}XM^{1/2}$, where
$D_M=\operatorname{diag}(\sqrt{x_i^\top Mx_i})$.
The Gram update gives
\[
M'=M^{1/2}\Sigma_YM^{1/2}\succ0,
\]
since the centered scatter matrix $\Sigma_Y$
is positive definite when the Gram vectors
occupy at least three distinct lines.
Thus, the orbit remains in this family, with
$M_k$ positive definite at every finite iteration.
For fixed $X$, the positive-definite matrix $M$ with a given value of $R_X(M)$
is unique up to a positive scalar multiple.
Indeed, equality of two normalized Gram
configurations implies that an invertible planar
linear map preserves at least three distinct
lines, forcing it to be scalar.
Normalize $\tr M_k=1$ at every iteration.
To analyze the boundary behavior, suppose that
a subsequence $\{M_{k_j}\}$ converges to a
singular matrix $M_\infty$.
Since each $M_{k_j}$ is positive definite
with unit trace, $M_\infty$ has rank one.
Choose an orthonormal basis $(v,w)$ in which
\[
M_{k_j}=
\begin{pmatrix}
\alpha_j&\beta_j\\
\beta_j&\gamma_j
\end{pmatrix}
\longrightarrow
\begin{pmatrix}
1&0\\
0&0
\end{pmatrix}.
\]
Passing to a further subsequence if necessary,
we may assume that
\[
\frac{\beta_j}{\sqrt{\alpha_j\gamma_j}}
\longrightarrow \xi\in[-1,1].
\]
For $x_i=a_i v+b_i w$, the normalized Gram
vectors with $a_i\ne0$ collapse to a single
line, with signs $\operatorname{sign}(a_i)$.
Those with $a_i=0$, if any, lie on a second
line, with signs $\operatorname{sign}(b_i)$.
The cross correlations between these two
sets approach $\operatorname{sign}(a_i b_j)\xi$
for $a_i\ne0$ and $a_j=0$.
Hence every Gram limit arising from a singular
matrix limit has at most two lines.

For four distinct original lines, at most
one row can satisfy $a_i=0$.
Thus, if the limiting configuration has
rank two, it has a $3+1$ partition.
Singularity of the limiting matrix $M_\infty$
alone does not imply a rank-one Gram limit.

\begin{lemma}[Boundary principle]
\label{boundaryprinciple}
If every cluster point of a legal rank-two
orbit has at most two lines, the orbit converges.
\end{lemma}

\begin{proof}
If a cluster point is nonfixed, it has rank
two and, by the preceding subsection, its
orbit eventually enters a sign trap.
Lemma~\ref{finite} then implies convergence
of the original orbit.
Otherwise, every cluster point belongs to
the finite collection of sign-fixed matrices
and two-line fixed matrices.
Convergence again follows from
Lemma~\ref{finite}.
\end{proof}
In particular, if every cluster point of the
trace-normalized sequence $\{M_k\}$ is singular,
then the orbit $\{R_X(M_k)\}$ converges.

\subsection{Open half-planes and three-line configurations}

\paragraph{Open half-planes.} We first consider configurations with at least three
distinct lines whose Gram vectors lie in an open
half-plane, meaning that all four vectors lie
strictly on the same side of a line through the origin.
The two extreme rays bound an angle less than $\pi$.
Choosing the horizontal axis along the bisector
of this angle, we may represent the extreme rays
by $(c,\pm s)$, where $c,s>0$ and $c^2+s^2=1$.
All first coordinates then lie in $[c,1]$.
For the centered scatter matrix
$S=\left(\begin{smallmatrix}a&b\\b&C\end{smallmatrix}\right)$,
the elementary variance bound gives
$a\le(1-c)^2$, whereas $C\ge2s^2$.
If $\eta=c^2/s^2$, the updated correlation
between the two extreme rays is
\[
r'=\frac{c^2a-s^2C}
{\sqrt{(c^2a+s^2C)^2-4c^2s^2b^2}}.
\]
Its numerator is negative, since
\[
\frac{c^2a}{s^2C}
\le\frac{c^2}{2(1+c)^2}<1.
\]
Consequently,
\begin{equation}\label{halfplane}
\eta'=\frac{1+r'}{1-r'}
\le\eta\,\frac{a}{C}\le\frac{\eta}{2}.
\end{equation}
Since each update applies an invertible planar
transformation followed by positive normalization,
the extreme rays remain extreme.
The inequality~\eqref{halfplane} above implies that the angle between
them tends to $\pi$.
A positive-definite limit of the trace-normalized
matrices $M_k$ is therefore impossible, since an
invertible linear transformation cannot map two
independent rays to antipodal rays.
Thus every cluster point of $\{M_k\}$ is singular,
and Lemma~\ref{boundaryprinciple} gives convergence.

\paragraph{Three-line configurations outside an open half-plane.}
We next consider configurations with exactly three
distinct lines whose Gram vectors are not contained in an open half-plane.
Since there are four Gram vectors, one line contains either an antipodal pair or an identical pair.
Suppose first that the repeated line contains an antipodal pair.
Write the configuration as $u,-u,v,w$, with
$u=(1,0)$, $v=(x,y)$, and $w=(z,t)$.
Then
\[
a=2+\tfrac12(x^2+z^2)+\tfrac14(x-z)^2\ge2,
\qquad
C=y^2+t^2-\tfrac14(y+t)^2\le2.
\]
Cholesky normalization transforms a cotangent
coordinate $q$ into $(aq+b)/\sqrt{\det S}$.
Thus,
\[
D=|\cot v-\cot w|>0
\]
satisfies
\[
D'=\frac{aD}{\sqrt{\det S}}\ge D.
\]
If $D_k$ were bounded, the multipliers
$a/\sqrt{\det S}$ would tend to one, forcing
$a,C\to2$, then $x,z\to0$, and consequently
$D_k\to0$, a contradiction.
Hence $D_k\to\infty$, so every cluster point
has at most two lines.
Convergence follows from Lemma~\ref{boundaryprinciple}.
Now suppose the repeated line contains an
identical pair.
The open-half-plane case has already been settled,
so it remains to consider $u,u,v,w$ surrounding
the origin.
Write $u=(1,0)$, $(v+w)/2=-re$, where
$e=(c,\sigma)$, $c^2+\sigma^2=1$, and
$0<r<c\le1$.
Then
\[
v,w=-re\pm\sqrt{1-r^2}\,e^\perp.
\]
Here $r>0$ because $v$ and $w$ are not opposite,
while $r<c$ characterizes the configuration
in which the three rays $u,v,w$ surround
the origin.
The midpoint $m$ of $\cot v$ and $\cot w$ and the centered scatter $S$ are
\[
m=-\frac{\sigma c}{c^2-r^2},
\qquad
S=(u+re)(u+re)^\top
+2(1-r^2)e^\perp(e^\perp)^\top.
\]
Substitution into the cotangent update gives,
when $m\ne0$,
\begin{equation}\label{threeexpand}
\frac{m'}m=
\frac{r(c+r^2/c)+3r^4-4r^2+3}
{\sqrt2\sqrt{1-r^2}(c+r)}
\ge\frac{32}{9\sqrt6}>1.
\end{equation}
Indeed, $c+r^2/c\ge2r$, so the numerator
is at least $3(r^2-1/3)^2+8/3$.
The denominator is at most $3\sqrt6/4$,
since $c\le1$ and
\[
\frac{27}{16}-(1-r^2)(1+r)^2
=\frac{(2r-1)^2(4r^2+12r+11)}{16}.
\]
Thus, if $m\ne0$, then $|m_k|\to\infty$,
so at every cluster point at least one of the rays $v,w$
lies on the line of $u$.
Every cluster point therefore has at most
two lines, and Lemma~\ref{boundaryprinciple}
gives convergence.
If $m=0$, then $c=1$, and reflection
symmetry gives
\[
r'=\frac{r}{\sqrt{r^2+2(1-r)^2}}.
\]
For $r<1/3$, the iterates converge to zero,
giving $A$; for $r>1/3$, they converge to
one, giving a sign-fixed matrix.
The case $r=1/3$ is stationary.

\subsection{Four surrounding lines: uniform skew expansion}
\label{fourlines}

We consider the remaining rank-two configurations,
in which the four Gram vectors lie on four distinct lines
and are not all contained in any open half-plane.
The proof proceeds by representing these configurations
in a canonical form and describing their evolution
through two parameters, $d$ and $\zeta$, defined below.
For $\zeta\ne0$, the main step is to establish
a uniform expansion of $|\zeta|$.
This forces the trace-normalized matrices toward
the singular boundary, allowing us to apply
the boundary principle (Lemma~\ref{boundaryprinciple}).
The symmetric case $\zeta=0$ is treated separately.

\paragraph{Canonical representation.}
The four rays surround the origin. Call a triple of rays positive if their representative vectors admit a linear relation with strictly positive coefficients, or equivalently, if the origin lies in the interior of the triangle formed by the three unit vectors.
We first show that, among the four possible triples of rays, exactly two are positive. These two triples share a pair of rays. Label the four rays $r_1,\ldots,r_4$ in cyclic order, and let $g_i$ denote the angular gap from $r_i$ to $r_{i+1}$, with indices interpreted modulo four. Since the rays surround the origin and no two are antipodal, each gap is strictly less than $\pi$, and $\sum_{i=1}^4 g_i=2\pi$.
Removing $r_1$ leaves a positive triple precisely when $g_4+g_1<\pi$, while removing $r_3$ leaves a positive triple precisely when $g_2+g_3<\pi$. Since these two sums add to $2\pi$ and neither equals $\pi$, exactly one of these removals produces a positive triple. The same argument applies to removing $r_2$ or $r_4$. Thus exactly two removals produce positive triples. The removed rays must be adjacent in the cyclic order, so the two positive triples share a pair of rays.

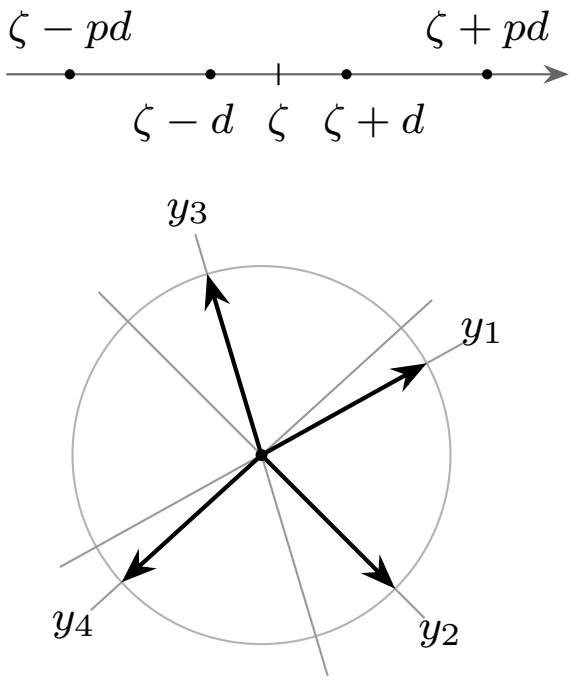
\begin{figure}[ht]
\centering
\begin{tikzpicture}[scale=0.6,>=Stealth,every node/.style={font=\scriptsize}]
  \draw[->,black!60] (-2.9,0)--(3.3,0);
  \foreach \x in {-2.2,-0.65,0.85,2.4} \fill (\x,0) circle (1.6pt);
  \draw (0.1,-0.12)--(0.1,0.12);
  \node[below] at (0.1,-0.08) {$\zeta$};
  \node[above] at (-2.2,0.05) {$\zeta-pd$}; \node[above] at (2.4,0.05) {$\zeta+pd$};
  \node[below] at (-0.95,-0.08) {$\zeta-d$}; \node[below] at (1.15,-0.08) {$\zeta+d$};
\end{tikzpicture}

\medskip
\cfig[1.25]{\oline{29.05}\oline{135}\oline{106.70}\oline{42.27}\ray{29.05}\ray{-45}\ray{106.70}\ray{222.27}\rlab[1.34]{29.05}{$y_1$}\rlab[1.34]{-45}{$y_2$}\rlab[1.34]{106.70}{$y_3$}\rlab[1.34]{222.27}{$y_4$}}
\caption{The canonical representation for four surrounding lines. Top: the four numbers $\zeta\pm pd$ and $\zeta\pm d$ that enter the Gram rows through $f$. Bottom: the Gram rows $y_1=f(\zeta+pd)$, $y_2=-f(\zeta-pd)$, $y_3=f(\zeta-d)$, and $y_4=-f(\zeta+d)$ for $p=2$, $d=0.7$, and $\zeta=0.4$.}
\label{fig:canonical}
\end{figure}

Let $q_1,q_2\in\R^2$ be unit vectors representing the two rays shared by the positive triples. Since each of the two positive triples admits a strictly positive linear relation, the unit vectors representing the other two rays can be written as $-a_iq_1-b_iq_2$, where $a_i,b_i>0$, $i=1,2$. After relabeling, we may assume
\[
\lambda=\frac{b_1a_2}{a_1b_2}>1.
\]
To obtain a canonical representation,
apply an invertible planar transformation
that maps $q_1,q_2$ to
$c_1(-1,1)$ and $c_2(-1,-1)$,
respectively, where $c_1,c_2>0$ are chosen so that
\[
\frac{b_1c_2}{a_1c_1}=\sqrt{\lambda},
\qquad
\frac{b_2c_2}{a_2c_1}=\frac1{\sqrt{\lambda}}.
\]
The other two rays can then be positively
rescaled to $(p,1)$ and $(p,-1)$, where
\[
p=\frac{\sqrt{\lambda}+1}
{\sqrt{\lambda}-1}>1.
\]
Thus, up to positive row scalings and a common
invertible planar transformation, the configuration
has the canonical form
\[
X_p=
\begin{pmatrix}
p&1\\
p&-1\\
-1&1\\
-1&-1
\end{pmatrix}.
\]
Since scaling the positive-definite matrix $M$
does not change $R_{X_p}(M)$, we normalize
$\det M=1$.
Every such matrix can be written as
\[
M=
\begin{pmatrix}
d&\zeta\\
\zeta&(1+\zeta^2)/d
\end{pmatrix},
\qquad d>0.
\]
A Cholesky factor of $M$ is
\[
L=
\begin{pmatrix}
\sqrt d&0\\
\zeta/\sqrt d&1/\sqrt d
\end{pmatrix},
\qquad M=LL^\top.
\]
Multiplying the rows of $X_p$ by $L$
and normalizing gives the Gram rows
\[
f(\zeta+pd),\quad -f(\zeta-pd),\quad
f(\zeta-d),\quad -f(\zeta+d),
\qquad
f(q)=\frac{(q,1)}{\sqrt{1+q^2}}.
\]
Let
\[
S=\begin{pmatrix}a&b\\b&C\end{pmatrix}
\]
denote their centered scatter matrix.
Under the Pearson map, the Gram factor is
updated by right multiplication with $S^{1/2}$,
followed by row normalization.
Thus the corresponding unnormalized
positive-definite matrix becomes
\[
\widetilde M'=LSL^\top.
\]
Since $\det L=1$, we have
$\det\widetilde M'=\det S$.
Renormalizing to determinant one gives
$M'=\widetilde M'/\sqrt{\det S}$, and hence
\begin{equation}\label{skewupdate}
\zeta'=\frac{a\zeta+b}{\sqrt{\det S}},
\qquad
d'=\frac{ad}{\sqrt{\det S}}.
\end{equation}
The parameter $p$ remains fixed throughout the iteration.
Figure~\ref{fig:canonical} shows an example.

\paragraph{A key centering estimate.}

To establish the expansion of $\zeta$, we first
derive a lower bound for a suitable functional
of the centered scatter matrix $S$.
For $\zeta\ne0$, we may assume $\zeta>0$
by reflection.
Put
\[
K=
\begin{pmatrix}
1&1/\zeta\\
1/\zeta&-1
\end{pmatrix},
\qquad
\kappa=\sqrt{1+\zeta^{-2}},
\]
and define
\[
k_r=
\frac{1+\zeta^2-r^2}
{\sqrt{(1+\zeta^2-r^2)^2+4r^2}},
\qquad
k=k_{pd},\quad l=k_d.
\]
For
\[
a_r=f(\zeta+r)^\top,\qquad
b_r=f(\zeta-r)^\top,
\]
let
\[
v_r=a_r-b_r,\qquad
U_r=a_ra_r^\top+b_rb_r^\top.
\]
Note that $k_r=a_r^\top b_r$.
Direct multiplication gives
\[
\tr(KU_r)=2k_r^2,\qquad
a_r^\top Kb_r=k_r,
\]
and
\[
\|v_r\|^2=2(1-k_r),\qquad
v_r^\top Kv_r=-2k_r(1-k_r).
\]
The eigenvalues of $K$ are $\pm\kappa$. Choose an orthonormal eigenbasis with both eigenvectors having positive first coordinates. Using the preceding identities for $\|v_r\|^2$ and $v_r^\top Kv_r$, for every $r>0$ the squares of the two components of $v_r$ in this eigenbasis are
\[
(1-k_r)(1\mp k_r/\kappa)>0.
\]
As $r\to\infty$, $v_r\to(2,0)^\top$. Since both components of $v_r$ in this eigenbasis are continuous and never vanish for $r>0$, they are positive throughout.
Writing $t=1/\kappa$, we obtain
\[
v_{pd}^\top Kv_d
=\kappa\sqrt{(1-k)(1-l)}
\bigl[
\sqrt{(1-tk)(1-tl)}
-\sqrt{(1+tk)(1+tl)}
\bigr]
=-\beta(k+l),
\]
where
\[
\beta=
\frac{2\sqrt{(1-k)(1-l)}}
{\sqrt{(1-tk)(1-tl)}
+\sqrt{(1+tk)(1+tl)}}.
\]
To bound $\beta$, let
\[
U=\sqrt{(1-k)(1-l)},\qquad
V=\sqrt{(1+k)(1+l)}.
\]
Write
\[
D_t=
\sqrt{(1-tk)(1-tl)}
+\sqrt{(1+tk)(1+tl)}
\]
for the denominator of $\beta$.
Then
\[
U+V\le D_t\le2.
\]
The upper bound follows from Cauchy--Schwarz. For the lower bound, put $\omega=(1+t)/2$. By concavity of the geometric mean,
\[
\begin{aligned}
\sqrt{(1-tk)(1-tl)}
&\ge \omega U+(1-\omega)V,\\
\sqrt{(1+tk)(1+tl)}
&\ge (1-\omega)U+\omega V.
\end{aligned}
\]
Adding these inequalities gives $D_t\ge U+V$. Consequently,
\[
U\le\beta\le\frac{2U}{U+V}.
\]
We now derive the desired centering estimate.
Since the sum of the four normalized Gram rows
is $v_{pd}-v_d$, the centered scatter matrix
can be written as
\[
S=U_{pd}+U_d
-\frac14(v_{pd}-v_d)(v_{pd}-v_d)^\top.
\]
Using the identities above, we obtain
\begin{equation}\label{centerfunctional}
\tr(KS)
=
\tfrac32(k^2+l^2)
+\tfrac12(k+l)(1-\beta)
\ge k^2+l^2.
\end{equation}
To verify the inequality, it suffices to show
\[
(k+l)(1-\beta)\ge-(k^2+l^2).
\]
If $k+l\ge0$, then $U\le V$, so $\beta\le1$
and the product is nonnegative.
If $k+l<0$ and $\beta\ge1$, the product
is again nonnegative.
In the remaining case, $k+l<0$ and $\beta<1$.
Since $\beta\ge U$, we have $U<1$. As $U^2=1-k-l+kl$, this implies $kl<k+l<0$. Moreover,
\[
0<1-\beta\le1-U
=\frac{k+l-kl}{1+U}\le-kl.
\]
Using $|k+l|\le2$, we obtain
\[
(k+l)(1-\beta)
\ge-2|kl|
\ge-(k^2+l^2),
\]
proving \eqref{centerfunctional}.

\paragraph{Uniform skew expansion.}

We now use the preceding estimate to establish
a uniform expansion of $|\zeta|$.
Set $h=\sqrt{1+\zeta^2}$.
The expression for $k_r$ gives
\[
|k_r|
\ge
\frac{|1-(r/h)^2|}{1+(r/h)^2}.
\]
Since $p>1$, either
$d/h\le1/\sqrt p$ or $pd/h>\sqrt p$.
In the first case, the lower bound applies
to $|l|=|k_d|$, while in the second it applies
to $|k|=|k_{pd}|$.
Therefore,
\[
k^2+l^2
\ge\left(\frac{p-1}{p+1}\right)^2.
\]
Recall that
\[
a+\frac b\zeta
=\frac{\tr S+\tr(KS)}2.
\]
Moreover, since $S$ is the centered scatter
matrix of four unit vectors,
\[
\sqrt{\det S}\le\frac{\tr S}{2}\le2.
\]
Using \eqref{skewupdate} and
\eqref{centerfunctional}, we obtain
\[
\frac{\zeta'}{\zeta}
=\frac{a+b/\zeta}{\sqrt{\det S}}
=\frac{\tr S+\tr(KS)}{2\sqrt{\det S}}
\ge 1+\frac{\tr(KS)}{\tr S}
\ge 1+\frac{k^2+l^2}{4}.
\]
Consequently,
\begin{equation}\label{skewexp}
\frac{\zeta'}{\zeta}
\ge
1+\frac14\left(\frac{p-1}{p+1}\right)^2
>1.
\end{equation}
Since $p$ is fixed, the expansion factor
is uniformly greater than one.
Thus, for $\zeta\ne0$, the sequence
$|\zeta_k|$ grows geometrically and tends
to infinity.
Since $\det M_k=1$, we have
\[
\det\left(\frac{M_k}{\tr M_k}\right)
=\frac{1}{(\tr M_k)^2}
\le\frac{1}{4(1+\zeta_k^2)}
\longrightarrow0.
\]
Hence every cluster point of the
trace-normalized matrices is singular.
Convergence follows from the boundary
principle (Lemma~\ref{boundaryprinciple}).

\paragraph{The symmetric case $\zeta=0$.}

It remains to consider $\zeta=0$, for which
the skew expansion argument does not apply.
The normalized Gram rows can be written as
\[
(u,\pm\sqrt{1-u^2}),\qquad
(-v,\pm\sqrt{1-v^2}),
\qquad 0<u,v<1.
\]
The centered scatter matrix is diagonal,
with diagonal entries
\[
A_0=(u+v)^2,\qquad
B_0=4-2(u^2+v^2).
\]
The Gram update gives
\[
u'=\frac{u\sqrt{A_0}}
{\sqrt{A_0u^2+B_0(1-u^2)}},
\qquad
v'=\frac{v\sqrt{A_0}}
{\sqrt{A_0v^2+B_0(1-v^2)}}.
\]
Put
\[
G=A_0-B_0=3u^2+2uv+3v^2-4.
\]
If $G>0$, both $u$ and $v$ strictly increase.
Since $G$ is increasing in both variables,
its value remains positive.
Their limits must therefore both equal one.
Similarly, if $G<0$, both $u$ and $v$
strictly decrease, and their limits must
both equal zero.
Both cases give sign-fixed limits.
If $G=0$, the centered scatter matrix is a scalar
multiple of the identity, so the
configuration is already fixed.

\subsection{Scalar fixed points and the no-return property}
\label{scalar}

The preceding subsections establish convergence
for all rank-at-most-two configurations.
To complete the proof of Theorem~\ref{ranktwotheorem},
it remains to characterize the continuous fixed-point
family $\calC$ and establish the no-return property,
which rules out convergence of nonstationary
rank-at-most-two orbits to $\calC$.

We first characterize the rank-two fixed points
with at least three distinct lines.
Suppose $R=YY^\top$ is such a fixed point,
with centered scatter matrix $S=Y^\top HY$.
Since $F(R)=R$, the updated Gram factor
$Y'=\operatorname{rownorm}(YS^{1/2})$
differs from $Y$ by a common orthogonal
transformation $Q$.
Consequently, each row of $Y$ is an eigenvector
of $S^{1/2}Q^\top$.
Since an invertible planar linear map with
three distinct eigenlines must be scalar,
$S^{1/2}Q^\top$ is a scalar matrix.
It follows that $S$ is a scalar multiple of the identity matrix.
The two-line classification in Appendix B.1
shows that the only scalar-scatter rank-two
fixed point with two lines is the square.
To characterize the scalar-scatter configurations,
write $z_i=e^{i\theta_i}$ and
$p_j=\sum_i z_i^j$.
By a common rotation, we may assume
$p_1=4t\ge0$.
The scalar-scatter condition is equivalent to
\[
\sum_{i=1}^4(z_i-p_1/4)^2=0,
\]
or equivalently, $p_2=p_1^2/4$.
Let $\sigma_j$ denote the elementary symmetric
coefficients of $z_1,\ldots,z_4$.
Since $|z_i|=1$, these coefficients satisfy
$\sigma_{4-j}=\sigma_4\overline{\sigma_j}$.
For $t>0$, Newton's identities give
$\sigma_2=6t^2$, and hence
$\sigma_4=1$ and $\sigma_3=4t$.
Therefore, the roots satisfy
\[
z^4-4tz^3+6t^2z^2-4tz+1=0.
\]
Dividing by $z^2$ and using
$z+z^{-1}=2\operatorname{Re}(z)$ for $|z|=1$
shows that the real parts of the roots are
\[
t\pm\sqrt{(1-t^2)/2}.
\]
Requiring these values to lie in $[-1,1]$
gives $0<t\le1/3$, apart from the endpoint
$t=1$, which corresponds to $J$.
When $t=0$, the monic polynomial with roots $z_1,\ldots,z_4$ becomes
$z^4+\sigma_4$, giving a rotated square.
Thus, up to permutation and rotation,
all scalar-scatter rank-two fixed matrices are
\begin{equation}\label{Cfamily}
R_t=Y_tY_t^\top,\qquad
Y_t=
\begin{pmatrix}
u&s\\
u&-s\\
-v&h\\
-v&-h
\end{pmatrix},
\qquad
\begin{gathered}
a=\sqrt{(1-t^2)/2},\\
u=a+t,\quad v=a-t,\\
s=\sqrt{1-u^2},\quad h=\sqrt{1-v^2},\\
0\le t\le1/3.
\end{gathered}
\end{equation}
Their permutation union is $\calC$, which is
compact.
Each configuration surrounds the origin,
has centered scatter matrix $2(1-t^2)I$,
and has nonzero Gram eigenvalues
$2(1+t^2)$ and $2(1-t^2)\ge16/9$.
The square has a $2+2$ line partition and
four distinct oriented rows.
For $0<t<1/3$, there are four distinct lines;
at $t=1/3$, there are three lines and
one identical pair.

\begin{proof}[\bf Completion of the proof of
Theorem~\ref{ranktwotheorem}]
Convergence follows from the exhaustive cases
analyzed above: at most two lines;
configurations in an open half-plane;
three-line configurations with an opposite
or identical pair; and four surrounding lines.
Rank-one orbits are stationary at nonconstant
sign-fixed matrices.
It remains to establish the no-return property
of $\calC$.
We consider the same cases, retaining their
oriented multiplicities.
Nonfixed two-line orbits converge to
sign-fixed matrices.
An open-half-plane orbit has a limiting
configuration in a closed half-plane, by
taking a subsequence of its unit separating
normals. No member of $\calC$ has the property of lying in a closed half-plane.
For a four-line orbit with nonzero skew,
every cluster point of the trace-normalized
sequence $\{M_k\}$ is singular.
If the limiting Gram configuration has
rank two, it therefore has a $3+1$ partition
and cannot belong to $\calC$.
The nonfixed reflection family converges
to sign-fixed matrices.
For a three-line configuration with an
antipodal pair, a scalar-scatter limit
could only be the square.
At such a limit, the cotangents of the other
two vectors relative to the antipodal pair
would both tend to zero, contradicting
$D_k\ge D_0>0$.
For a three-line configuration with an
identical pair and nonzero midpoint,
the limiting configuration has at most
two lines and retains an identical pair.
It therefore cannot be the square.
In the zero-midpoint family, the nonfixed
orbits converge to $A$ or sign-fixed matrices.
This excludes convergence of any nonstationary
rank-at-most-two orbit to $\calC$, including
its square endpoint.
Since every member of $\calC$ is fixed,
the no-return property follows.
Together with the fixed-point classification,
this completes the proof.
\end{proof}

\section{Proofs for Section~\ref{sec:rankthree}: Rank-three dynamics}\label{app:rankthree}

The purpose of this section is to prove the rank-three results presented in
Section~\ref{sec:rankthree}. The proofs are organized into four parts:
\begin{itemize}
\item[(1)]
We establish strict drift and convergence in the positive-support-two (antipodal) sector.

\item[(2)]
We establish volume monotonicity and convergence for positive support three.

\item[(3)]
We analyze mixed-sign kernels using convex-hull contraction and boundary capture.

\item[(4)]
We establish condition-number monotonicity and convergence for positive full support.
\end{itemize}

Some of the convergence arguments below rely on the boundary-capture results established in
Appendix~\ref{app:capture}. The logical order of the supporting arguments
and their dependencies is summarized in Appendix~\ref{app:final}.

\subsection{Positive support two: The antipodal sector}
\label{app:antipodal}

Recall the parametrization $R(a,b,c)$ of the
antipodal sector introduced in
Section~\ref{subsec:pstwo}, with $a,b,c$
as defined there.
To derive the update formulas, write
$R=EGE^\top$, where
\[
G=
\begin{pmatrix}
1&a&b\\
a&1&c\\
b&c&1
\end{pmatrix}\succeq0,
\qquad
E=
\begin{pmatrix}
1&0&0\\
-1&0&0\\
0&1&0\\
0&0&1
\end{pmatrix}.
\]
Then
\[
C=E^\top HE=
\begin{pmatrix}
2&0&0\\
0&3/4&-1/4\\
0&-1/4&3/4
\end{pmatrix}\succ0,
\]
and $RHR=E(GCG)E^\top$. Thus, the updated correlations are obtained
by normalizing $GCG$. Put
\[
\begin{aligned}
u_0&=2+(3a^2-2ab+3b^2)/4,\\
u_1&=2a^2+s(c),\qquad
u_2=2b^2+s(c),\\
s(c)&=(3c^2-2c+3)/4.
\end{aligned}
\]
Here $u_0,u_1,u_2$ are the diagonal entries
of $GCG$. Direct calculation gives the parameter update
$F(R(a,b,c))=R(a',b',c')$, where
\begin{equation}\label{pairmap}
\begin{split}
a'&=\frac{(11-c)a+(3c-1)b}
{4\sqrt{u_0u_1}},\\
b'&=\frac{(11-c)b+(3c-1)a}
{4\sqrt{u_0u_2}},\\
c'&=\frac{2ab+(6c-1-c^2)/4}
{\sqrt{u_1u_2}}.
\end{split}
\end{equation}
These update formulas will be used to establish
the strict drift of $\tau=\max\{|a|,|b|\}$ and the convergence results below.

\begin{proof}[Proof of Lemma~\ref{pairdrift}]
Write $R_k=R(a,b,c)$ and $R_{k+1}=R(a',b',c')$, using the update formulas in \eqref{pairmap}. By interchanging the first two antipodal labels and the last two labels if necessary, we may assume $a=\tau(R_k)>0$ and $b=ta$, where $-1\le t\le1$. Write $r=a^2$ and $L(z)=3z^2-2z+3$.
To prove $\tau(R_{k+1})>\tau(R_k)$, it suffices to show $a'>a$. The numerator of $a'/a$ is positive, since $11-c>|3c-1|$ for $|c|\le1$. Using \eqref{pairmap}, the inequality $a'>a$ is therefore equivalent to
\[
\mathcal P(r,t,c)
=[11-c+(3c-1)t]^2
-[8+L(t)r][8r+L(c)]>0.
\]
Observe that
\[
-\frac{\partial\mathcal P}{\partial r}
=64+L(c)L(t)+16L(t)r>0.
\]
Thus, $\mathcal P$ is strictly decreasing in $r$.
Suppose first that $|c|<1$. Put
\[
d=1+t^2-2ct
=(t-c)^2+1-c^2>0.
\]
Since $G\succeq0$, its determinant satisfies
\[
\det G=1-c^2-rd\ge0.
\]
Consequently,
\[
r\le U=\frac{1-c^2}{d}\le1.
\]
At $r=U$, direct algebra gives
\[
d^2\mathcal P(U,t,c)
=(t-c)^2\mathcal Q(c,t),
\]
where
\[
\begin{split}
\mathcal Q={}&c^3(-18t^3+12t^2-18t)\\
&+c^2(9t^4+6t^3-142t^2+22t-15)\\
&+c(-6t^4+66t^3+32t^2-62t-6)\\
&+t^4-22t^3+90t^2-38t+89.
\end{split}
\]
To verify the positivity of $\mathcal Q$, express it in the Bernstein basis of degrees $(3,4)$ for $x=(c+1)/2$ and $y=(t+1)/2$. Its coefficient matrix is
\[
\begin{pmatrix}
0&0&128&128&0\\
1024/3&256/3&448/9&320/3&128\\
256&128&128/3&64&192\\
128&128&224/3&0&0
\end{pmatrix}.
\]
All coefficients are nonnegative, and the interior rows have strictly positive coefficients. Since $0<x<1$ when $|c|<1$, this proves $\mathcal Q(c,t)>0$ for $-1\le t\le1$.
It follows that $\mathcal P(U,t,c)\ge0$. If $r<U$, strict monotonicity in $r$ gives $\mathcal P(r,t,c)>0$. If $r=U<1$, then $t\ne c$, so $\mathcal P(U,t,c)>0$ as well.
Finally, consider $|c|=1$. Positive semidefiniteness forces $t=1$ when $c=1$, and $t=-1$ when $c=-1$. In these cases,
\[
\begin{aligned}
\mathcal P(r,1,1)
&=16(1-r)(7+2r),\\
\mathcal P(r,-1,-1)
&=64(1-r)(3+r).
\end{aligned}
\]
Both expressions are positive for $r<1$. Thus $\mathcal P(r,t,c)>0$ whenever $0<\tau(R_k)<1$, proving $\tau(R_{k+1})>\tau(R_k)$.
\end{proof}

\begin{proof}[Proof of Proposition~\ref{pairglobal}]
(1) The case $\tau_0=0$.
Since $\tau_0=0$, we have $a_0=b_0=0$. This condition is preserved by \eqref{pairmap}, and the iteration reduces to
\[
c'=\frac{6c-1-c^2}{3c^2-2c+3}.
\]
Moreover,
\[
c'-c=\frac{(1-c^2)(3c-1)}{3c^2-2c+3}.
\]
Thus, if $c_0<1/3$, the sequence converges monotonically to $-1$, giving the square configuration in $\calC$. If $c_0>1/3$, it converges monotonically to $1$, giving the fixed point $A$. The case $c_0=1/3$ is stationary at $P$. In all three cases, $\tau_k=0$ for every $k\ge0$.

(2) The case $0<\tau_0<1$.
By Lemma~\ref{pairdrift}, the sequence $\{\tau_k\}$ is strictly increasing and bounded above by one. Hence $\tau_k\to\tau_\infty\in(0,1]$.
We claim that $\tau_\infty=1$. Otherwise, compactness gives a cluster point $L$ with $\tau(L)=\tau_\infty<1$. Continuity of the Pearson map and the strict drift at $L$ would imply
\[
\tau(F(L))>\tau(L),
\]
contradicting the convergence of $\{\tau_k\}$ to $\tau_\infty$. Therefore,
\[
\tau_k\longrightarrow1.
\]
Every cluster point consequently lies on the boundary $\tau=1$, which consists of four edges. After relabeling, one such edge is given by $(a,b,c)=(1,r,r)$, on which the scalar iteration is
\[
r'=\frac{14r-1-r^2}{\sqrt{(11-2r+3r^2)(3-2r+11r^2)}}.
\]
The edge $(a,b,c)=(1,r,r)$ is a two-line configuration of the $3+1$ type studied in Appendix B.1. Its only interior fixed point is $\rho$, corresponding to type $B$, and every nonfixed boundary orbit converges to a sign-fixed matrix.
Suppose the original orbit has a nonfixed cluster point $L$ on this boundary. The forward orbit of $L$ then eventually enters a sign trap. By Lemma~\ref{finite}, the original orbit converges to the corresponding sign-fixed matrix.
Otherwise, every cluster point belongs to the finite collection of boundary fixed points of type $B$ and sign-fixed matrices. The second assertion of Lemma~\ref{finite} then gives convergence. Thus, $R_k$ converges to either a permutation of $B$ or a sign-fixed matrix.

(3) The case $\tau_0=1$.
Since $\tau_0=1$, either $|a_0|=1$ or $|b_0|=1$. The corresponding unit Gram vectors are identical or antipodal, so $\rank R_0\le2$.
After relabeling, we may assume $(a_0,b_0,c_0)=(1,r_0,r_0)$, where $-1\le r_0\le1$. The Pearson map preserves this configuration type, and hence $\tau_k=1$ for all $k\ge0$.
The scalar iteration is the same as that displayed in part (2). By the two-line analysis in Appendix B.1, the only fixed points on this edge are the interior fixed point $r=\rho$, corresponding to type $B$, and the endpoints $r=\pm1$, corresponding to sign-fixed matrices. Every other orbit on this edge converges to a sign-fixed matrix.
This establishes convergence in all three cases. In particular, the only possible rank-three limit is $P$, which occurs precisely when $R_0$ is a simultaneous row and column permutation of $P$. In that case, the orbit is stationary.
\end{proof}

\subsection{Positive support three}
\label{app:supportthree}

\begin{proof}[Proof of Proposition~\ref{supportthree}]

The proof proceeds in four steps:
\begin{enumerate}
\item[(a)] Establish two inequalities for the planar
Gram vectors associated with the positive kernel relation.
\item[(b)] Combine these inequalities with the volume-update
formula to show that $V$ strictly decreases except at $Q$.
\item[(c)] Use the fact that $Q$ uniquely maximizes $V$
to show that every nonstationary orbit satisfies $V_k\to0$.
\item[(d)] Apply the convergence result for the antipodal
sector and the boundary-capture argument to establish
convergence of the original orbit.
\end{enumerate}

We retain the notation of Section~\ref{sec:rankthree}. Normalize the positive kernel vector as
$(q_1,q_2,q_3,0)^\top$, where $q_i>0$ and $\sum_{i=1}^3q_i=1$.
Choose Gram vectors $y_i=(u_i,0)$ for $i\le3$ and $y_4=(v,h)$, where $u_i\in S^1$,
$v\in\R^2$, $\sum_{i=1}^3q_i u_i=0$, and $h>0$. Put $e=h^2=1-\|v\|^2$.
We first derive the volume-update formula used in (b).
Write $S=\Sigma_Y=Y^\top HY$ for the centered scatter matrix.
Under the Gram update $Y'=D^{-1}YS^{1/2}$, the principal order-three minors satisfy
\[
\Delta_i'
=
\frac{\det S}{\prod_{j\ne i}d_j^2}
\Delta_i,\qquad i=1,2,3.
\]
Taking their geometric mean gives
\begin{equation}\label{Vupdate}
\frac{V'}{V}
=
\frac{\det S}
{(d_1^2d_2^2d_3^2)^{2/3}d_4^2}.
\end{equation}

\paragraph{(a) Planar inequalities.}
Let
\[
m=\frac{u_1+u_2+u_3}{3},\qquad
B=\sum_{i=1}^3(u_i-m)(u_i-m)^\top\succ0,
\]
and define
\[
b_i=u_i^\top Bu_i,\qquad
Q_0=\sum_{i=1}^3q_i^2.
\]
We claim that
\begin{equation}\label{planeineq}
b_1b_2b_3\ge(\tr B/2)^3,\qquad
(\tr B/2)^2\ge\tfrac34(1+Q_0)\det B.
\end{equation}
Equality in either inequality holds if and only if $u_i^\top u_j=-1/2$ for all $i\ne j$, or equivalently, $q_1=q_2=q_3=1/3$.

Since $\sum_iq_i u_i=0$ and the three unit vectors are not collinear,
the coefficients $q_i$ satisfy the strict triangle inequalities, giving $q_i<1/2$. Set
\[
x_i=1-2q_i>0,\qquad
\sum_{i=1}^3x_i=1,
\]
and
\[
p=\sum_{i<j}x_ix_j,\qquad
r=x_1x_2x_3.
\]
Then
\[
0<p\le1/3,\qquad
0<r\le p^2/3,\qquad
Q_0=(1-p)/2.
\]
We obtain
\begin{equation}\label{planarform}
\tr B=\frac{8p}{3(p-r)},\qquad
\det B=\frac{16r}{3(p-r)^2},
\qquad
b_i=\frac{8(p^2-r-2rx_i)}{3(p-r)^2}.
\end{equation}
To verify these formulas, first note that
\[
u_i\cdot u_j
=
\frac{q_k^2-q_i^2-q_j^2}{2q_iq_j},
\]
where $\{i,j,k\}=\{1,2,3\}$. Summation yields
\[
\left\|\sum_{i=1}^3u_i\right\|^2 =9-\frac{8p}{p-r},
\]
which gives the formula for $\tr B$. Let $K$ be the area of the triangle with
side lengths $q_1,q_2,q_3$. Heron's formula gives $16K^2=r$.
The determinant of the augmented matrix with rows $(u_i^\top,1)$ has absolute value
\[
\frac{2K}{q_1q_2q_3},
\qquad
q_1q_2q_3=\frac{p-r}{8}.
\]
Its squared determinant divided by three equals $\det B$, giving the second formula
in \eqref{planarform}. Finally, let $U$ have rows $u_i^\top$,
and put $Z=(I_3-J_3/3)U$. Writing $q=(q_1,q_2,q_3)^\top$ and $\mathbf{1}_3=(1,1,1)^\top$, we have
\[
ZB^{-1}Z^\top=I_3-J_3/3,
\qquad
U=(I_3-\mathbf{1}_3q^\top)Z.
\]
Consequently,
\[
u_i^\top B^{-1}u_i=1-2q_i+Q_0.
\]
Using the two-dimensional identity
\[
B=(\tr B)I_2-(\det B)B^{-1}
\]
gives the formula for $b_i$ in~\eqref{planarform}. We now prove the second inequality in~\eqref{planeineq}.
For fixed $p$, the largest possible $r$ is attained when two of the $x_i$ are equal.
Writing these two values as $a$, we have
\[
r_{\max}=a^2(1-2a),\qquad
p=2a-3a^2,\qquad 0<a\le1/3.
\]
Indeed, at an interior maximum, the Lagrange multiplier equation
\[
\frac1{x_i}=\lambda+\mu(1-x_i)
\]
admits at most two distinct values of $x_i$. The two equal coordinates are
\[
a=\frac{1\pm\sqrt{1-3p}}3,
\]
and the smaller branch gives the larger product. Boundary products vanish.
Substituting~\eqref{planarform} into the second inequality in~\eqref{planeineq} reduces it to
\[
8p^2-9(3-p)r\ge0.
\]
The left side is decreasing in $r$. At $r=r_{\max}$, it becomes
\[
8p^2-9(3-p)r_{\max}
=a^2(3a-1)^2(6a+5)\ge0.
\]
This proves the second inequality. For the first inequality, put
$L=p^2-r$ and define
\[
\mathcal Q= 8(L^3-2rL^2+4pr^2L-8r^4) -p^3(p-r)^3.
\]
By \eqref{planarform},
\[
b_1b_2b_3-(\tr B/2)^3 = \frac{64\mathcal Q}{27(p-r)^6}.
\]
Thus, it suffices to prove $\mathcal Q\ge0$. With $z=r/p^2$, write $\mathcal Q=p^6f(p,z)$, where
\[
f(p,z)=7-40z+56z^2-24z^3+p(3z+32z^2-32z^3)-p^2(3z^2+64z^4)+p^3z^3.
\]
On $0\le p,z\le1/3$, the four terms of $f_z$, grouped by powers of $p$, are bounded above by
\[
-\frac{32}{3},\qquad
\frac{73}{9},\qquad
0,\qquad
\frac1{81},
\]
respectively. Hence $f_z\le-206/81<0$. For fixed $p$, $f(p,z)$ is therefore decreasing in $z$. Since $r\le r_{\max}$, it suffices to verify the inequality $\mathcal Q\ge0$ at $r_{\max}$. At this value,
\[
\mathcal Q
=
8a^6(1-a)^2(3a-1)^2g(a),
\]
where
\[
g(a)=3a^5-16a^4+35a^3-21a^2+2a+1.
\]
In the degree-five Bernstein basis on $3a\in[0,1]$, the coefficients of $g$ are
\[
(1,\ 17/15,\ 31/30,\ 112/135,\
248/405,\ 4/9).
\]
All coefficients are strictly positive, so $g(a)>0$. The first inequality follows. Both inequalities in \eqref{planeineq} are strict except when $a=1/3$, which forces $x_i=q_i=1/3$ for all~$i$. This is precisely the equilateral triple.

\paragraph{(b) Strict volume descent except at the fixed point $Q$.}
We now use the planar inequalities~\eqref{planeineq} to establish the monotonic decrease of $V$. The full centered scatter matrix decomposes as
\[
S=
\begin{pmatrix}B&0\\0&0\end{pmatrix}
+
\frac34
\binom{v-m}{h}
\binom{v-m}{h}^{\!\top}.
\]
Consequently,
\[
\det S=\tfrac34 e\det B,
\]
and, for $i=1,2,3$,
\[
d_i^2
=
b_i+\tfrac34[u_i\cdot(v-m)]^2
\ge b_i.
\]
To bound $d_4$, consider
\[
z=(-q_1,-q_2,-q_3,1)^\top.
\]
Since $z^\top\one=0$ and $R(q_1,q_2,q_3,0)^\top=0$, we have
\[
e_4^\top RHz=1.
\]
By Cauchy--Schwarz,
\[
d_4\|z\|\ge1,
\qquad
d_4^2\ge\frac1{1+Q_0}.
\]
Combining these bounds with~\eqref{Vupdate} gives
\[
\frac{V'}V
\le
\frac{\tfrac34e(1+Q_0)\det B}
{(b_1b_2b_3)^{2/3}}.
\]
The two inequalities in \eqref{planeineq} then imply
\begin{equation}\label{Vdescent}
\frac{V'}V\le e\le1.
\end{equation}
Equality $V'=V$ requires $e=1$ and equality in both inequalities in \eqref{planeineq}. Consequently, $v=0$ and $u_i^\top u_j=-1/2$ for all $i\ne j$, which characterizes the fixed point $Q$, up to permutation.

\paragraph{(c) Vanishing of the volume.} We also have the sharp upper bound
\begin{equation}\label{Vmax}
V\le3/4,
\end{equation}
with equality only at $Q$.
Indeed, let $\theta_i\in(0,\pi)$
denote the three angular gaps between
the planar vectors, so that
$\sum_i\theta_i=2\pi$.
Then
\[
V=e\left(\prod_{i=1}^3
\sin\theta_i\right)^{2/3}.
\]
By concavity of $\log\sin\theta$,
\[
\prod_{i=1}^3\sin\theta_i
\le\left(\frac{\sqrt3}{2}\right)^3.
\]
Since $e\le1$, this proves~\eqref{Vmax}, with equality only at $Q$. It remains to establish convergence.
Write $V_k=V(R_k)$. Since $\{V_k\}$ is nonincreasing
and nonnegative, it has a limit $\ell\ge0$.
Suppose first that $\ell>0$. Then $\Delta_1\Delta_2\Delta_3$ stays bounded away from zero.
Since each $\Delta_i$ is bounded above, all three minors remain positive at every cluster point.
Thus every cluster point still has
rank three and positive support three.
Moreover, $V_{k+1}/V_k\to1$. By continuity, every cluster point
must satisfy $V'=V$, and hence must be $Q$, up to permutation.
Consequently, $\ell=3/4$. Since $V_0\le3/4$ and $V_k$ is
nonincreasing, we must have $V_0=3/4$, forcing $R_0=Q$.
Therefore, for every nonstationary orbit,
\[
V_k\longrightarrow0.
\]

\paragraph{(d) Boundary capture and convergence.}
It follows that every cluster point
has rank at most two or has rank three
with a nonnegative kernel vector supported
on two coordinates. Indeed, at a rank-three matrix, the principal
minors $\Delta_i$ are proportional to the squared coordinates of its kernel vector. Thus, $V=0$ forces at least one of the
first three kernel coordinates to vanish. Support one is impossible for a
correlation matrix, since its diagonal entries equal one.
A rank-three cluster point with positive support two belongs to the
antipodal sector. Its forward orbit converges by
Proposition~\ref{pairglobal}, with limit either of rank at most two or of type $P$. Since the cluster set $\Omega$ is closed
and forward invariant, this limit also belongs to $\Omega$.
Thus the original orbit has a cluster point of rank at most two or of type $P$.
Proposition~\ref{capture1} now implies convergence of the original orbit.

Therefore, every nonstationary orbit in the positive-support-three sector converges to either a rank-three fixed point of type $P$ or a fixed point of rank at most two, and never to $Q$, establishing cases (2) and (3). Together with the equality characterization in part (b), which gives the stationary case (1), this completes the proof.
\end{proof}

\subsection{Mixed-sign kernels}
\label{app:mixed}

Recall from Section~\ref{sec:rankthree} that
\[
\mu(R)^2
=
\min_{\alpha_i\ge0,\ \sum_i\alpha_i=1}
\alpha^\top R\alpha.
\]
If $R=YY^\top$ with unit Gram vectors $y_1,\ldots,y_4$, then $\mu(R)$ is the
distance from the origin to $\operatorname{conv}\{y_1,\ldots,y_4\}$.
Hence $\mu(R)=0$ if and only if $R$ has a nonzero nonnegative kernel vector.

\begin{proof}[Proof of Lemma~\ref{mu}]
If $\mu=0$, a nonzero nonnegative kernel vector $w$ of $R$ gives the nonzero nonnegative kernel vector $Dw$ of $F(R)$, so $\mu(F(R))=0$. Suppose $\mu>0$. Let $\alpha$ minimize the convex quadratic, set
\[
 z=\sum_i\alpha_i y_i,\qquad u=z/\mu,\qquad Q_0=\sum_i\alpha_i^2.
\]
The first-order optimality conditions give $u\cdot y_i\in[\mu,1]$, with equality to $\mu$ for every index $i$ with $\alpha_i>0$. For such an index the contrast $e_i-\alpha$ has zero sum, and its inner product with row $i$ equals $1-\mu^2$. Hence
\[
 d_i\|e_i-\alpha\|\ge1-\mu^2.
\]
Weighted Cauchy--Schwarz gives
\[
 L:=\sum_i\alpha_i d_i
 \ge\frac{1-\mu^2}{\sqrt{1-Q_0}},
 \qquad
 \sum_i\alpha_i\|e_i-\alpha\|^2=1-Q_0.
\]
Writing $S=Y^\top HY$, the four numbers $t_i=u\cdot y_i\in[\mu,1]$ satisfy
\[
 u^\top Su\le(1-\mu)^2.
\]
Use the weights $\beta_i=\alpha_i d_i/L$ on the updated Gram rows. Their mean is $zS^{1/2}/L$, and therefore
\[
 \mu(F(R))
 \le\frac{\mu\sqrt{u^\top Su}}{L}
 \le\sqrt{1-Q_0}\,\frac{\mu}{1+\mu}
 \le\frac{\sqrt3}{2}\,\frac{\mu}{1+\mu},
\]
because $Q_0\ge1/4$.
\end{proof}

\begin{proof}[Proof of Proposition~\ref{boundary}]
A nonnegative rank-three kernel with a zero coordinate has support
two or three. The orbit of the rank-three cluster point whose kernel contains a nonnegative vector with at least one zero coordinate is covered by
Proposition~\ref{pairglobal} or Proposition~\ref{supportthree}, including their
stationary cases. Its limit is rank at most two, $P$, or $Q$.
It belongs to $\Omega$ and is captured by
Proposition~\ref{capture1} or Lemma~\ref{Qcapture}.
For a mixed-sign orbit, a finite rank drop is settled by the
rank-two theorem. Otherwise positive diagonal kernel transport
preserves signs and zeros at every finite time. Take a cluster
point. If its rank is at most two it is captured by Proposition~\ref{capture1}.
If it has rank three, its one-dimensional kernel is the limit of
normalized kernels (pass to a subsequence). By $\mu\to0$ it has
one sign, allowing zeros. Since both signs were present with a
fixed finite sign pattern, at least one coordinate has vanished
in the limit. The first assertion of Proposition~\ref{boundary}, proved above, applies to this cluster point.
\end{proof}

\subsection{Positive full support}
\label{app:fullsupport}

We show that the scalar-matrix configuration corresponding to $T$ is stationary, whereas
every other orbit in the positive-full-support sector approaches the boundary.
The key tool is the monotonicity of the condition number of the associated positive-definite matrix $M$.
The argument proceeds in three parts. We first derive the matrix representation and update formula, then establish strict
condition-number growth and divergence for nonstationary orbits, and finally apply the
boundary-capture results to establish convergence.

\paragraph{Matrix representation and update formula.} 
Let $X$ have the four unit regular-simplex rows in $\R^3$, so that
\[
X^\top X=\tfrac43 I,\qquad
XX^\top=\tfrac43 H,\qquad
X^\top\one=0,
\]
and distinct rows have inner product $-1/3$. A rank-three correlation matrix with a strictly positive kernel has the representation
\[
R_M=\Lambda^{-1}XMX^\top\Lambda^{-1},
\qquad
\ell_i=\sqrt{x_i^\top Mx_i},\quad i=1,\ldots,4,
\qquad
\Lambda=\diag(\ell_1,\ldots,\ell_4),
\]
where $M\succ0$ is unique up to a positive scalar multiple. For completeness, we explain this representation.
Let $w$ be the positive unit kernel vector and put $W=\diag(w)$. Since $Rw=0$, the matrix $WRW$ annihilates
$\one$ and is positive definite on $\one^\perp$. Define
\begin{equation}\label{Minverse}
M=(\tfrac34)^2X^\top WRW X,
\qquad
\tr M=\tfrac34,\quad \ell_i=w_i.
\end{equation}
Indeed, using $XX^\top=(4/3)H$ gives
\[
XMX^\top=HWRWH=WRW.
\]
The trace identity follows from
\[
\tr M=\tfrac34\tr(WRW)
=\tfrac34\sum_iw_i^2=\tfrac34.
\]
Thus $M$ is a positive-definite matrix representing $R$, normalized by $\tr M=3/4$.
In these coordinates, define
\[
C(M)=X^\top\Lambda^{-1}H\Lambda^{-1}X.
\]
This matrix is positive definite. Indeed, if $H\Lambda^{-1}Xv=0$, then $Xv=t\Lambda\one$ for some scalar $t$.
Taking coordinate sums gives $t\sum_i\ell_i=0$, since $X^\top\one=0$. As every $\ell_i>0$, we have $t=0$,
and hence $v=0$. The Pearson map has the exact unnormalized matrix update
\begin{equation}\label{Mupdate}
M'=M C(M)M,\qquad C(M)\succ0.
\end{equation}
To see this, note that
\[
RHR
=
\Lambda^{-1}X M C(M)M X^\top\Lambda^{-1}.
\]
After diagonal normalization, the resulting correlation matrix is $R_{M'}$, where
\[
\ell_i'^2=x_i^\top M'x_i
=\ell_i^2d_i^2.
\]
Since multiplying $M'$ by a positive scalar does not change $R_{M'}$, we may renormalize
$M'$ to trace $3/4$ after each iteration. The displayed length relation refers to the unnormalized update.

\paragraph{Condition-number monotonicity and divergence.}
\begin{proof}[Proof of Lemma~\ref{condition}]
Write
\[
m=\lambda_{\min}(M),\qquad
M_+=\lambda_{\max}(M),\qquad
B=\Lambda^{-1}=\diag(b_1,\ldots,b_4).
\]
Because the simplex rows have unit norm,
\[
m\le\ell_i^2=x_i^\top Mx_i\le M_+.
\]
Consequently,
\[
M_+^{-1/2}\le b_i\le m^{-1/2}.
\]
For any $z\perp\one$, we have
\[
\|HBz\|\|z\|
\ge z^\top HBz=z^\top Bz
\ge\frac{\|z\|^2}{\sqrt{M_+}},
\]
and
\[
\|HBz\|\le\|Bz\|
\le\frac{\|z\|}{\sqrt m}.
\]
Since
\[
v^\top C(M)v=\|HBXv\|^2,
\qquad
\|Xv\|^2=\tfrac43\|v\|^2,
\]
these bounds imply
\[
\frac{4}{3M_+}I
\preceq C(M)\preceq
\frac{4}{3m}I.
\]
Let $v_+$ and $v_-$ be unit eigenvectors of $M$ corresponding to $M_+$ and $m$,
respectively. Using \eqref{Mupdate}, we obtain
\[
\begin{aligned}
\lambda_{\max}(M')
&\ge v_+^\top M'v_+
=M_+^2v_+^\top C(M)v_+
\ge\tfrac43 M_+,\\
\lambda_{\min}(M')
&\le v_-^\top M'v_-
=m^2v_-^\top C(M)v_-
\le\tfrac43 m.
\end{aligned}
\]
Therefore,
\[
\kappa(M')
=\frac{\lambda_{\max}(M')}
{\lambda_{\min}(M')}
\ge\frac{M_+}{m}
=\kappa(M).
\]
We next show that the inequality is strict whenever $M$ is not a scalar multiple of the identity matrix.
Suppose $M_+>m$ and $\kappa(M')=\kappa(M)$. Then both extremal eigenvalue inequalities above must be equalities.
Equality at $v_+$ forces equality in the lower bound for $\|HBXv_+\|$. In particular, for every index $i$ with
$x_i^\top v_+\ne0$, we must have $b_i=M_+^{-1/2}$. Equivalently, $x_i^\top Mx_i=M_+$, so $x_i$ belongs to the maximum eigenspace of $M$.
Similarly, equality at $v_-$ forces $b_j=m^{-1/2}$ for every index $j$ with $x_j^\top v_-\ne0$. Thus such an $x_j$ belongs to the minimum eigenspace of $M$.
Since $X$ has full column rank, both sets of indices are nonempty. We can therefore choose simplex rows $x_i$ and $x_j$ belonging to the maximum and minimum eigenspaces, respectively. These eigenspaces are orthogonal,
so $x_i^\top x_j=0$. This is impossible: a simplex row has unit norm, and distinct simplex rows have inner product $-1/3$. Hence
\[
\kappa(M')>\kappa(M)
\]
whenever $M$ is nonscalar.
Finally, we show that the condition number of every nonscalar orbit diverges. Suppose instead that $\kappa(M_k)$
remains bounded. Normalize each matrix to have trace $3/4$. Bounded condition numbers then keep all eigenvalues bounded away from zero, so the matrices lie in a compact subset of the positive-definite cone.
Since $\kappa(M_k)$ is strictly increasing, it converges to some finite $L>1$. Choose a subsequence of the normalized
matrices converging to $M_*\succ0$. Continuity of the matrix update and the condition number gives
\[
\kappa(M_*')=\kappa(M_*)=L,
\]
contradicting the strict inequality for nonscalar matrices. Therefore,
\[
\kappa(M_k)\longrightarrow\infty
\]
for every nonscalar orbit.
\end{proof}

\paragraph{Convergence via boundary capture.}
The scalar matrix corresponds to $R_M=T$ and is stationary. For every other positive-full-support
rank-three orbit, Lemma~\ref{condition} implies
\[
\kappa(M_k)\longrightarrow\infty.
\]
We claim that such an orbit cannot have a rank-three cluster point with a strictly positive kernel vector.
Indeed, suppose $R_{k_j}\to R_*$, where $R_*$ has rank three and a strictly positive kernel. The corresponding positive unit kernel vectors then converge to the positive unit kernel vector of $R_*$. By \eqref{Minverse}, the trace-normalized
matrices $M_{k_j}$ converge to the positive-definite matrix representing
$R_*$. Their condition numbers would therefore remain bounded, a contradiction.
Consequently, every cluster point has rank at most two or has rank three with at least one zero kernel coordinate.
Moreover, $\mu(R_k)=0$ throughout the orbit by Lemma~\ref{mu}. By continuity of $\mu$, every cluster point
admits a nonzero nonnegative kernel vector. Thus, any rank-three cluster point has a nonzero nonnegative kernel vector with at least one zero coordinate. The boundary-capture results in
Proposition~\ref{capture1} and Proposition~\ref{boundary} now imply convergence of the original orbit.

\section{Proofs for Section~\ref{sec:capture}: Boundary capture}
\label{app:capture}

This appendix establishes the boundary-capture
results of Section~\ref{sec:capture}.
We first prove quadratic contraction near the
rank-two fixed points and fixed set.
We then establish local convergence for orbits
that remain in sufficiently small neighborhoods
of the relevant fixed configurations.
Next, we use a first-exit argument to show that
certain boundary cluster points force convergence
of the entire orbit.
Finally, we establish capture at $Q$ and complete
the proof of the rank-three convergence theorem.

\subsection{Quadratic contraction near rank two}
\label{proof_quadratic}

\begin{proof}[Proof of Lemma~\ref{quadratic}]
We prove the quadratic contraction estimate by representing a correlation matrix near a rank-two
fixed configuration in terms of its Schur complement. We then show that the Schur complement contracts
quadratically under the Pearson map and relate this contraction to $\nu(R)=\lambda_3(R)$.

\paragraph{Local representation near rank two.}
We first work near a fixed rank-two matrix.
After relabeling, choose two linearly independent
Gram rows as anchors.
For every sufficiently nearby $R$, write
\[
R=XX^\top+ZEZ^\top,
\qquad
X=
\begin{pmatrix}
U\\
V
\end{pmatrix},
\qquad
Z=
\begin{pmatrix}
0\\
I_2
\end{pmatrix},
\]
where $U$ is a nonsingular $2\times2$ matrix and $E\succeq0$.
To see this representation, choose $U$ so that the leading $2\times2$ block of $R$ is $UU^\top$.
The off-diagonal block then determines $V$, and $E$ is the Schur complement of $UU^\top$ in $R$.
In particular, $E=0$ if and only if $R$ has rank two. Put
\[
S=X^\top HX,\qquad
C=X^\top HZ,\qquad
T=Z^\top HZ.
\]
In the rest of this subsection, $T$ denotes this block and not the fixed point of type $T$; likewise $A$ and $B$ below denote blocks of $RHR$, not the fixed points of types $A$ and $B$.
At the rank-two fixed matrix, $S$ is positive definite because the centered Gram rows span
a two-dimensional space. This property persists in a sufficiently small neighborhood.

\paragraph{Quadratic contraction of the Schur complement.}
Expanding $RHR$ gives
\[
RHR
=
XSX^\top
+
XCEZ^\top
+
ZEC^\top X^\top
+
ZETE Z^\top.
\]
With respect to the first two and last two
coordinates, its leading block is
\[
A=USU^\top,
\]
the upper-right block is
\[
B=U(SV^\top+CE),
\]
and the lower-right block is
\[
C_0
=
VSV^\top+VCE+EC^\top V^\top+ETE.
\]
Since $U$ and $S$ are nonsingular,
\[
A^{-1}=U^{-\top}S^{-1}U^{-1}.
\]
A direct calculation gives the Schur complement
\[
C_0-B^\top A^{-1}B
=ETE-EC^\top S^{-1}CE  =EWE,
\]
where
\[
W=T-C^\top S^{-1}C
=
Z^\top
\left(
H-HXS^{-1}X^\top H
\right)Z.
\]
Let
\[
D=
\begin{pmatrix}
D_{\rm head}&0\\
0&D_{\rm tail}
\end{pmatrix}
\]
be the diagonal normalizing matrix in the Pearson map. Since $F(R)=D^{-1}(RHR)D^{-1}$, the Schur complement of its leading block is
\begin{equation}\label{Eprime}
E'
=
D_{\rm tail}^{-1}EWE D_{\rm tail}^{-1}.
\end{equation}
This identity is the key step. Both $W$ and $D_{\rm tail}^{-1}$ remain
uniformly bounded near the fixed rank-two matrix. Consequently, for some $C_1>0$ and every sufficiently nearby $R$,
\[
\|E'\|\le C_1\|E\|^2.
\]
Here and below, $\|\cdot\|$ denotes the operator norm.

\paragraph{Comparison with $\nu(R)$ and uniformity.}
We next relate $\|E\|$ to $\nu(R)=\lambda_3(R)$. The matrix $R$ has the exact congruence representation
\[
R=
G
\begin{pmatrix}
UU^\top&0\\
0&E
\end{pmatrix}
G^\top,
\qquad
G=
\begin{pmatrix}
I&0\\
VU^{-1}&I
\end{pmatrix}.
\]
Both $G$ and $G^{-1}$ are uniformly bounded in the chosen neighborhood.
Moreover, $UU^\top$ remains uniformly positive definite, while $E$ approaches
zero as $R$ approaches the fixed rank-two matrix. Thus, after shrinking the neighborhood,
\[
\lambda_3
\left(
\begin{pmatrix}
UU^\top&0\\
0&E
\end{pmatrix}
\right)
=
\lambda_{\max}(E)=\|E\|.
\]
Eigenvalue bounds under a bounded nonsingular congruence therefore give constants $c_1,c_2>0$ such that, for every $R$ in the chosen neighborhood,
\begin{equation}\label{Eequiv}
c_1\|E\|
\le\nu(R)\le
c_2\|E\|.
\end{equation}
The leading $2\times2$ block of $F(R)$ also remains uniformly positive definite. Applying the same block-factorization
argument to $F(R)$ gives a constant $C_2>0$ such that
\[
\nu(F(R))\le C_2\|E'\|.
\]
Combining this bound with \eqref{Eprime} and \eqref{Eequiv}, we obtain
\[
\nu(F(R))
\le C_1C_2\|E\|^2
\le
\frac{C_1C_2}{c_1^2}\nu(R)^2.
\]
Hence
\[
\nu(F(R))\le K\nu(R)^2,
\qquad
K=\frac{C_1C_2}{c_1^2}.
\]
The argument applies in sufficiently small neighborhoods of the isolated rank-two fixed points $A$ and $B$.
For the compact fixed set $\calC$, each point admits an anchor representation of the form used above.
A finite subcover of $\calC$ provides uniform bounds for the required constants. Thus a single constant $K$ can be chosen
on a neighborhood of the whole set $\calC$.
\end{proof}

\subsection{Local estimates and retained convergence}
\label{app:capturelocal}

This subsection establishes local convergence
for orbits retained near the relevant fixed points
and fixed sets. An orbit is said to be
\emph{retained} in a neighborhood $\mathcal U$
if all its sufficiently late iterates belong to
$\mathcal U$.
We first collect the quadratic contraction and
derivative estimates needed for the analysis.
We then establish retained convergence near the
isolated fixed points and, separately, near the
compact fixed set $\calC$.

\paragraph{Quadratic contraction toward rank two.}

The Schur-complement calculation in
Appendix~\ref{proof_quadratic} gives
\eqref{Eprime} and the comparison
\eqref{Eequiv}.
Together, these imply
\begin{equation}\label{nusquare}
\nu(F(R))\le K\nu(R)^2,
\end{equation}
where $\nu(R)=\lambda_3(R)$. As established there, $K$ can be chosen uniformly on sufficiently small neighborhoods
of $A$ and $B$, and on a uniform neighborhood of the compact fixed set $\calC$. Thus, near these rank-two fixed configurations, the component transverse to the rank-two stratum contracts quadratically.

\paragraph{Derivative spectra at isolated fixed points.}
\label{spectra}

For a fixed matrix $R_*$, consider a symmetric,
zero-diagonal variation $Z$ and put
\[
N=ZHR_*+R_*HZ.
\]
Let $d_i^2=(R_*HR_*)_{ii}$.
Differentiating the Pearson map gives
\begin{equation}\label{DF}
(DF_{R_*}Z)_{ij}
=
\frac{N_{ij}}{d_id_j}
-\frac{(R_*)_{ij}}2
\left(
\frac{N_{ii}}{d_i^2}
+\frac{N_{jj}}{d_j^2}
\right).
\end{equation}
The spectra of these derivatives on the six-dimensional space of symmetric, zero-diagonal variations are
\[
\begin{array}{c|l}
A&0,0,0,\ 1/\sqrt2,\sqrt2,3/\sqrt2\\
B&0,0,0,\ \eta,\eta,L\\
P&0,\ 1/\sqrt3,1/\sqrt3,4/\sqrt3,4/\sqrt3,2\\
Q&0,\ 3/2,3/2,1/\sqrt2,3/\sqrt2,3/\sqrt2\\
T&0,\ 2,2,4/3,4/3,4/3
\end{array}
\]
For $B$, the two nonzero eigenvalues other than $L$ are equal to
\[
\eta
=
\sqrt{
\frac{11\rho^2-2\rho+3}
{3\rho^2-2\rho+11}
}<1,
\]
whereas
\[
L=
\frac{2\rho(7\rho^2-2\rho+7)}
{14\rho-1-\rho^2}>1.
\]
Indeed, the difference between the numerator and denominator in the expression for $L$ is
\[
14\rho^3-3\rho^2+1>0
\]
for $3/25<\rho<1/8$. We provide coordinate calculations supporting the listed spectra. 

At $A$, use the cross coordinates
$(z_{13},z_{14},z_{23},z_{24})$. The rank-two tangent relation is
\[
z_{13}-z_{14}+z_{23}-z_{24}=0.
\]
The derivative on these four coordinates has matrix
\[
\frac{\sqrt2}{4}
\begin{pmatrix}
3&1&-2&0\\
1&3&0&-2\\
-2&0&3&1\\
0&-2&1&3
\end{pmatrix}.
\]

At $B$, use the coordinates $(z_{14},z_{24},z_{34})$ and put
$\epsilon=(1,1,-1)^\top$. The corresponding derivative matrix is
\[
\alpha I+
\epsilon(\beta\epsilon^\top+\delta\one^\top),
\]
where
\[
\begin{aligned}
a_0&=(3\rho^2-2\rho+11)/4,\\
b_0&=(11\rho^2-2\rho+3)/4,\\
h_0&=(14\rho-1-\rho^2)/(4\rho)
=\sqrt{a_0b_0},
\end{aligned}
\]
and
\[
\begin{aligned}
\alpha
&=\frac{3-\rho}{4h_0}
-\frac{\rho(3\rho-1)}{4a_0}
=\eta,\\
\beta
&=\frac1{h_0}-\frac{\rho^2}{b_0},\\
\delta
&=-\frac{1+\rho}{4h_0}
+\frac{\rho(1+\rho)}{4b_0}.
\end{aligned}
\]
Its eigenvalues are
$\alpha,\alpha,\alpha+3\beta+\delta$,
with the last equal to $L$.
The three transverse eigenvalues at
$A$ and $B$ are zero, since
\eqref{Eprime} is quadratic in $E$.

At $Q$, group the coordinates as
\[
a=(z_{12},z_{13},z_{23}),\qquad
b=(z_{14},z_{24},z_{34}).
\]
The derivative is block lower triangular
with diagonal blocks
\[
\frac32I_3-\frac12J_3,
\qquad
\frac{3\sqrt2}{2}I_3-\frac{\sqrt2}{3}J_3.
\]
Their eigenvalues give the spectrum
listed for $Q$.

At $P$, introduce the coordinates
\[
\begin{gathered}
a=z_{12},\qquad
u=(z_{13}+z_{23})/2,\qquad
v=(z_{14}+z_{24})/2,\\
r=(z_{13}-z_{23})/2,\qquad
t=(z_{14}-z_{24})/2,\qquad
z=z_{34}.
\end{gathered}
\]
Writing $\sigma=1/\sqrt3$, the
linearized update is
\[
\begin{aligned}
a'&=0,\\
u'&=\sigma u-\sqrt3a/6,\qquad
v'=\sigma v-\sqrt3a/6,\\
r'&=4\sigma r,\qquad
t'=4\sigma t,\\
z'&=2z-\tfrac23(u+v).
\end{aligned}
\]
The corresponding eigenvalues are
those listed for $P$.

At $T$, the derivative in edge
coordinates is
\[
DF_T=\frac{4I-\mathsf A}{3},
\]
where $\mathsf A$ is the adjacency
matrix of the octahedral graph.
Since the eigenvalues of $\mathsf A$
are $4,-2,-2,0,0,0$, the eigenvalues
of $DF_T$ are
$0,2,2,4/3,4/3,4/3$.

\paragraph{Retained convergence near isolated fixed points.}
We now use these spectra to establish local retained convergence. None of the eigenvalues at $A,B,P,Q,T$ has modulus one. Since the Pearson map is continuously differentiable in a full affine neighborhood of each of these matrices, the inverse function theorem applied to $F-\operatorname{Id}$ shows that each of these fixed points is isolated.
Let $R_*$ be any one of these five fixed points. After translating $R_*$ to the origin, decompose the local coordinate space into the stable and unstable generalized eigenspaces of $DF_{R_*}$. In the corresponding coordinates, the map takes the form
\[
x'=Ax+f(x,y),\qquad y'=By+h(x,y),
\]
where $f(0,0)=h(0,0)=0$ and $Df(0,0)=Dh(0,0)=0$. Here, and until the end of this paragraph, $A$ and $B$ denote the linear parts on the stable and unstable subspaces, not the fixed points of types $A$ and $B$. By choosing equivalent norms on the two invariant subspaces, we may assume
\[
\|A\|<1,\qquad \|B^{-1}\|<1.
\]
After multiplying $f$ and $h$ by a smooth cutoff supported in a sufficiently small neighborhood, we may further assume that they are globally Lipschitz, with a common Lipschitz constant $\varepsilon>0$ as small as desired, without changing the map on a smaller neighborhood of the origin.
Put $z_k=(x_k,y_k)$. For a bounded forward orbit with $x_0=\xi$, iteration of the stable equation gives
\[
x_k=A^k\xi+\sum_{j=0}^{k-1}A^{k-1-j}f(z_j).
\]
For the unstable equation, for every $N>k$,
\[
y_k=B^{-(N-k)}y_N-\sum_{j=k}^{N-1}B^{-(j-k+1)}h(z_j).
\]
Since $\|B^{-1}\|<1$ and the orbit is bounded, letting $N\to\infty$ gives
\[
y_k=-\sum_{j=k}^{\infty}B^{k-1-j}h(z_j).
\]
For fixed $\xi$, these two formulas define an operator $\mathcal T_\xi$ on the Banach space of bounded sequences, equipped with
\[
\|z\|_\infty=\sup_{k\ge0}\max\{\|x_k\|,\|y_k\|\}.
\]
Its Lipschitz constant is at most
\[
\varepsilon\max\left\{
\frac{1}{1-\|A\|},
\frac{\|B^{-1}\|}{1-\|B^{-1}\|}
\right\}.
\]
Thus, after reducing $\varepsilon$, $\mathcal T_\xi$ is a contraction and has a unique bounded fixed point.
Choose $\gamma$ with
\[
\|A\|<\gamma<1
\]
and consider the weighted Banach space with norm
\[
\|z\|_\gamma
=
\sup_{k\ge0}\gamma^{-k}
\max\{\|x_k\|,\|y_k\|\}.
\]
The same operator maps this space into itself, since $\sup_k\gamma^{-k}\|A^k\xi\|\le\|\xi\|$, and its Lipschitz constant is at most
\[
\varepsilon\max\left\{
\frac{1}{\gamma-\|A\|},
\frac{\|B^{-1}\|}{1-\gamma\|B^{-1}\|}
\right\}.
\]
After a further reduction of $\varepsilon$, it is therefore also a contraction in the weighted norm. Its fixed point in the weighted space is bounded, so uniqueness in the bounded-sequence space implies that it is the same fixed point. Consequently,
\[
\max\{\|x_k\|,\|y_k\|\}=O(\gamma^k).
\]
Every orbit retained in a sufficiently small neighborhood of $R_*$ becomes, after discarding finitely many initial terms, a bounded orbit of the cutoff system. It therefore converges geometrically to $R_*$. The argument also applies when some stable eigenvalues are zero.

\paragraph{Local invertibility near $\calC$.}
\label{Cretention}
The compact fixed set $\calC$ requires a
different argument because the derivative
has an eigenvalue equal to one.
The rank-two stratum is a smooth
three-dimensional manifold near $\calC$.
Indeed, its Gram representation uses four
unit vectors in the plane, determined by
four angles modulo a common rotation.
Independent anchor rows provide regular
local coordinates, including configurations
where two other rows coincide.
Let $G$ denote the restriction of the
Pearson map to this rank-two stratum.
Its derivative along $\calC$ has
eigenvalues
\begin{equation}\label{Cspectrum}
1,\qquad 1+6t^2,\qquad 2-6t^2,
\qquad 0\le t\le1/3.
\end{equation}
All three eigenvalues are positive.
Thus $DG$ is invertible throughout
$\calC$, including the square
configuration.
For completeness, we indicate the
calculation of these eigenvalues.
As in Appendix B.5, and for the Gram rows of $Y_t$ in \eqref{Cfamily}, write
\[
z_i=e^{i\theta_i},\qquad
p_j=\sum_i z_i^j,\qquad
p_1=4t,\qquad
c=2(1-t^2).
\]
Before removing the common rotation,
the derivative in angular coordinates is
\[
I_4+\frac{\mathsf B\mathsf C}{2c},
\]
where row $i$ of $\mathsf B$ is
\[
\bigl(\Re(iz_i^2),\Im(iz_i^2)\bigr),
\]
and column $i$ of $\mathsf C$ is
\[
\binom{\Re(i(z_i^2-tz_i))}
{\Im(i(z_i^2-tz_i))}.
\]
A calculation gives
\[
\mathsf C\mathsf B
=
cI_2+
\frac12
\begin{pmatrix}
\Re\Xi&\Im\Xi\\
\Im\Xi&-\Re\Xi
\end{pmatrix},
\]
where
\[
\Xi=tp_3-p_4
=4(1-t^2)(1-12t^2).
\]
Here we use
\[
p_3=12t-8t^3,\qquad
p_4=-4+64t^2-56t^4.
\]
Removing the common rotation direction
gives \eqref{Cspectrum}.
Because $DG$ is invertible at every
point of $\calC$, the map $G$ is
locally invertible near each such point.
Moreover, since $G$ fixes $\calC$
pointwise and $\calC$ is compact,
these local inverses can be combined
into a single inverse $h$ on a
sufficiently small neighborhood
of $\calC$.
To justify this, suppose no common
injectivity neighborhood existed.
There would then be distinct nearby
points $x_n,y_n$ with
$G(x_n)=G(y_n)$ and both approaching
$\calC$.
Passing to subsequences gives
$x_n\to p$ and $y_n\to q$ in $\calC$.
Since $G$ fixes $\calC$, we obtain
$p=q$, contradicting local injectivity
near $p$.
By compactness, the inverse $h$
has a uniform local Lipschitz constant
$L_h$ for sufficiently close pairs
near $\calC$.

\paragraph{Rank-two approximation and retained convergence near $\calC$.}

Next, let $\pi(R)$ be obtained by retaining the two largest eigenvalues of $R$ and renormalizing its diagonal.
Because the second eigenvalue is
uniformly separated from the third
on $\calC$, this defines a smooth
rank-two projection nearby.
There exist constants $C_\pi,C_e>0$
such that, for every $R$ near $\calC$,
\[
\|\pi(R)-R\|\le C_\pi\nu(R)
\]
and
\[
\|\pi(F(R))-G(\pi(R))\|
\le C_e\nu(R).
\]
Thus, the projected rank-two sequence
is an approximate orbit of $G$,
with an error controlled by the
transverse component $\nu(R)$.
We now construct a genuine rank-two
orbit that follows this projected
sequence.
Choose three nested neighborhoods
$T_{\rm in}\subset T_{\rm mid}
\subset T_{\rm out}$
of $\calC$, with positive margins
between them.
Choose them so that
\eqref{nusquare} and the preceding
projection estimates hold on
$T_{\rm out}$, while the inverse
$h$ is defined and locally
$L_h$-Lipschitz on the relevant
part of $T_{\rm mid}$.
Shrink $T_{\rm in}$ so that
$\pi(T_{\rm in})$ lies a positive
distance $\delta_0$ from the
boundary of $T_{\rm mid}$, and
\[
K\nu(R)\le\chi,\qquad
L_h\chi<1/2,
\]
together with
\[
\frac{L_hC_e}{1-L_h\chi}\nu(R)
<\delta_0
\]
for every $R\in T_{\rm in}$.
Consider an orbit retained in
$T_{\rm in}$.
Discarding finitely many initial
iterates, assume $R_j\in T_{\rm in}$
for all $j\ge0$.
Put $z_j=\pi(R_j)$.
By \eqref{nusquare},
\[
\nu(R_{j+\ell})
\le\chi^\ell\nu(R_j).
\]
For each $N$, construct a finite
rank-two orbit backward from $z_N$:
\[
b_N^{(N)}=z_N,\qquad
b_j^{(N)}=h(b_{j+1}^{(N)}),
\quad j=N-1,\ldots,0.
\]
The projection error and the
Lipschitz property of $h$ give
\[
\|b_j^{(N)}-z_j\|
\le
L_h\|b_{j+1}^{(N)}-z_{j+1}\|
+L_hC_e\nu(R_j).
\]
Iterating this inequality backward, we obtain
\[
\|b_j^{(N)}-z_j\|
\le L_hC_e\sum_{\ell=0}^{N-j-1}L_h^\ell\nu(R_{j+\ell})
\le \frac{L_hC_e}{1-L_h\chi}\nu(R_j)<\delta_0.
\]
The last bound ensures that the
backward iterates remain in the
neighborhood where $h$ is defined.
It therefore also justifies the
backward construction inductively.
Taking compact subsequences and
then a diagonal limit produces a
genuine rank-two forward orbit
$\{b_j\}$ satisfying
\[
G(b_j)=b_{j+1},
\qquad
\|b_j-z_j\|\le C\nu(R_j)
\]
for some uniform constant $C$.
Together with the projection estimate,
this gives
\[
\|b_j-R_j\|\le C'\nu(R_j)\to0.
\]
By Theorem~\ref{ranktwotheorem},
the rank-two orbit $\{b_j\}$
converges to a fixed point.
The outer neighborhood can be
chosen to exclude all rank-two
fixed points outside $\calC$.
Consequently, the limit belongs
to $\calC$.
Since $\|b_j-R_j\|\to0$,
the original retained orbit
converges to the same point.
Finally, we may choose
$T_{\rm out}$ sufficiently small
that $K\nu(R)<1$ throughout.
Then \eqref{nusquare} excludes
fixed points of rank at least three
in this neighborhood, because
a fixed point with $\nu(R)>0$
would satisfy
\[
\nu(R)\le K\nu(R)^2,
\]
contradicting $K\nu(R)<1$. This proves retained convergence near the entire fixed set $\calC$, without requiring $\calC$ itself to be a smooth manifold.

\subsection{First-exit capture}\label{capture}
We now use the local convergence results of Appendix~\ref{app:capturelocal}
to establish capture of boundary cluster points. The main idea is to argue by contradiction.
If an orbit repeatedly approaches a fixed configuration but fails to converge,
we construct a backward chain of cluster points. Local contraction then forces this chain
into a simpler configuration whose convergence has already been established.

\begin{proof}[Proof of Lemma~\ref{exit}]
Let $\mathcal F$ denote the target fixed set, either $\calC$ or one of the isolated fixed points $A,B,P,Q,T$.
Choose sufficiently small open neighborhoods $U$ and $V$ of $\mathcal F$ such that
\[
\overline U\subset V,
\qquad
F(\overline U)\subset V.
\]
We also choose $V$ so that every orbit retained in $V$ converges, by
Appendix~\ref{app:capturelocal}, and $V$ contains no fixed points outside $\mathcal F$.
Suppose that the original orbit is nonconvergent but has a cluster point in $\mathcal F$.
Choose times $n_j\to\infty$ such that
\[
\operatorname{dist}(R_{n_j},\mathcal F)\to0.
\]
Since the orbit cannot remain in $U$
forever (it is nonconvergent, $\overline U\subset V$, and every orbit retained in $V$ converges), each sufficiently late visit
has a first subsequent exit from $U$.
Denote its time by $t_j>n_j$.
We claim that the residence lengths $t_j-n_j$ tend to infinity.
Indeed, $F$ fixes every point of $\mathcal F$.
Since $\mathcal F$ is compact, continuity
of $F,F^2,\ldots,F^N$ implies that,
for each fixed integer $N$, every point
sufficiently close to $\mathcal F$
remains in $U$ for at least $N$ iterations.
Hence
\[
t_j-n_j\longrightarrow\infty.
\]
By the definition of the first exit,
\[
R_{t_j}\notin U,\qquad
R_{t_j-1}\in U,
\]
and therefore
\[
R_{t_j}\in F(\overline U)\setminus U
\subset V\setminus U.
\]
For every fixed $m\ge1$, we also have $R_{t_j-m}\in U$ for all sufficiently large $j$.
By compactness, take a convergent
subsequence of the exit points
$R_{t_j}$, then of their predecessors
$R_{t_j-1}$, and successively of
$R_{t_j-2},R_{t_j-3},\ldots$.
A diagonal subsequence gives limits
\[
L_0,L_{-1},L_{-2},\ldots
\]
belonging to the cluster set $\Omega$.
Continuity of $F$ yields
\[
F(L_{-m})=L_{-m+1},
\qquad m\ge1.
\]
Moreover,
\[
L_{-m}\in\overline U
\quad(m\ge1),
\qquad
L_0\in F(\overline U)\setminus U
\subset V\setminus U.
\]
Since $\mathcal F\subset U$, the exit point $L_0$ is separated from $\mathcal F$.
By our choice of $V$, it cannot be another fixed point. Thus $L_0$ is a nonfixed first-exit
point, completing the construction of the backward chain.
\end{proof}

\paragraph{Rank-two reduction of backward chains.}

Near $A$, $B$, and $\calC$, we may choose the neighborhoods so that, by \eqref{nusquare},
\[
\nu(F(R))\le K\nu(R)^2
\le q\nu(R),\qquad q<1,
\]
throughout $\overline U$. Fix $m\ge0$. Iterating this inequality along the backward chain gives
\[
\nu(L_{-m})
\le q^j\nu(L_{-(m+j)})
\le q^j\sup_{R\in\calE_4}\nu(R).
\]
Because the backward chain extends indefinitely and $\nu$ is uniformly bounded, letting $j\to\infty$ yields $\nu(L_{-m})=0$.
Thus every point of the backward chain has rank at most two.
Since the second eigenvalue remains uniformly positive in these neighborhoods, all these
points have rank exactly two.
We further examine the Gram vectors near $A$ and $B$.
For a rank-two configuration, write
a unit Gram vector as
$u(\theta)=(\cos\theta,\sin\theta)^\top$.
For a fixed centered scatter matrix
$S\succ0$, the angular map induced
by the Pearson transformation satisfies
\begin{equation}\label{angle}
f_R'(\theta)
=
\frac{\sqrt{\det S}}
{u(\theta)^\top S u(\theta)},
\qquad
f_R(\theta+\pi)=f_R(\theta)+\pi.
\end{equation}
At $A$, the angular defect from the antipodal relation between
the first two Gram vectors contracts with derivative $1/\sqrt2<1$.
At $B$, the two angular defects from the configuration
$\Gram(x,x,-x,y)$ contract with derivative $\eta<1$,
as computed in Appendix~\ref{app:capturelocal}.
By continuity, these contractions remain uniform in sufficiently small
neighborhoods of the respective fixed points.
Choosing $U$ so that $\overline U$ lies in such a neighborhood, we obtain $q_0<1$ such that each defect along the backward chain is bounded by
$q_0^j$ times the maximal defect $j$ steps earlier.
The defects are uniformly bounded, so letting $j\to\infty$ shows that they vanish identically.
Consequently, a backward chain near $A$ has an exact antipodal pair,
whereas one near $B$ has three Gram vectors on the same line.

\begin{proof}[Proof of Proposition~\ref{capture1}]
Suppose the original orbit has a cluster point of rank at most two or of type $P$.
We prove convergence by contradiction, successively considering sign-fixed, rank-two,
and type $P$ cluster points. Each case reduces to a convergence result
established earlier in the argument.

\paragraph{Capture of rank-at-most-two cluster points.}
We first note that a sign-fixed cluster point is captured by its
sign trap, by Lemma~\ref{finite}. Suppose next that a fixed point
of type $B$ belongs to $\Omega$, but the original orbit does not converge.
By Lemma~\ref{exit}, there exists a nonfixed first-exit point
$L_0\in\Omega$ near $B$. The preceding argument shows that
$L_0$ has rank two, with three Gram vectors on the same line.
Thus $L_0$ has at most two distinct Gram lines. The two-line analysis in
Appendix~\ref{app:ranktwo} shows that its nonstationary forward orbit converges to a sign-fixed matrix.
Since $\Omega$ is closed and forward invariant, this sign-fixed limit also belongs to $\Omega$.
The sign-trap result then forces convergence of the original orbit, a contradiction.
Now suppose a fixed point of type $A$ belongs to $\Omega$.
Again, Lemma~\ref{exit} produces a nonfixed rank-two exit point $L_0\in\Omega$.
The angular contraction argument shows that $L_0$ has an exact antipodal pair.
Use the parametrization $R(a,b,c)$ of the antipodal sector, with $\tau=\max\{|a|,|b|\}$.
If $\tau=0$, then $a=b=0$. Since $L_0$ has rank two, the determinant of the $3\times3$ Gram matrix of its Gram vectors $y_1,y_3,y_4$ gives
$c=\pm1$. Proximity to $A$ selects $c=1$, so $L_0=A$, contradicting the fact that $L_0$ is nonfixed.
Therefore $\tau(L_0)>0$.
Since $L_0$ has an antipodal pair and $\tau(L_0)>0$, Proposition~\ref{pairglobal}(2)--(3) shows that the forward
orbit of $L_0$ converges to a fixed point of type $B$ or a sign-fixed matrix.
Both cases have already been captured. As before, closedness and forward invariance of $\Omega$ give a
contradiction.

Suppose instead that $\calC$ meets $\Omega$. The first-exit lemma produces a nonfixed rank-two point
$L_0\in\Omega$ near $\calC$. By Theorem~\ref{ranktwotheorem}, its forward orbit converges to
a rank-at-most-two fixed point. The no-return assertion of that theorem excludes a limit in $\calC$,
since $L_0$ is not fixed. Hence its limit is of type $A$ or $B$, or is sign-fixed.
These possibilities have already been captured, again contradicting nonconvergence.
Finally, let $L\in\Omega$ be any cluster point of rank at most two. By Theorem~\ref{ranktwotheorem},
the forward orbit of $L$ converges to a rank-at-most-two fixed point.
This limit belongs to $\Omega$ because $\Omega$ is closed and forward invariant.
The preceding arguments therefore imply convergence of the original orbit.
Since the original orbit has a cluster point of rank at most two, its limit must also have rank at most two.

\paragraph{Capture at $P$.}
It remains to consider a cluster point of type $P$. Suppose that $P\in\Omega$ but the original orbit does not converge.
By the retained-convergence result near $P$ and Lemma~\ref{exit}, there exists a backward chain
\[
L_0,L_{-1},L_{-2},\ldots
\]
in $\Omega$, with $L_0$ a nonfixed first-exit point.
Choose the neighborhoods sufficiently small that the third eigenvalue is
uniformly positive. Since every point of $\Omega$ has rank at most three, all points
of this backward chain have rank exactly three.
Near $P$, normalize the kernel vectors by $w_1=1$. The kernel transport formula gives
\[
w_j'=\frac{d_j}{d_1}w_j,
\qquad j=3,4.
\]
At $P$, both multipliers equal $1/\sqrt3<1$. By continuity, we may choose the neighborhoods so that
\[
\frac{d_j}{d_1}\le q_0<1,
\qquad j=3,4.
\]
Applying these inequalities along the backward chain gives, for $m\ge0$, $s\ge1$, and $j=3,4$,
\[
|w_j(L_{-m})|
\le q_0^s
|w_j(L_{-(m+s)})|.
\]
The normalized kernel coordinates remain uniformly bounded in the chosen neighborhood.
Letting $s\to\infty$ therefore yields
\[
w_3(L_{-m})=w_4(L_{-m})=0.
\]
The other two kernel coordinates remain strictly positive near $P$. Thus every point of the backward
chain, including the nonfixed exit $L_0$, has a kernel with positive support two.
In particular, $L_0$ belongs to the antipodal sector.
By Proposition~\ref{pairglobal}, the forward orbit of this nonfixed point converges to a fixed matrix
of rank at most two. Since $L_0\in\Omega$, its limit also belongs to $\Omega$.
But we have already proved that a rank-at-most-two cluster point
forces convergence of the original orbit. This contradicts our assumption.
Therefore a cluster point of type $P$ also forces convergence, completing the proof.
\end{proof}

\subsection{Capture at $Q$ and rank-three convergence}
\label{app:Qcapture}

We first establish capture at $Q$ using the first-exit argument. We then complete the
proof of rank-three convergence.

\begin{proof}[Proof of Lemma~\ref{Qcapture}]
Suppose that $Q\in\Omega$, but the original
orbit does not converge.
By retained convergence near $Q$ and
Lemma~\ref{exit}, there exists a backward chain
\[
L_0,L_{-1},L_{-2},\ldots
\]
in $\Omega$, with $L_0$ a nonfixed first-exit point near $Q$.
Choose the neighborhoods sufficiently small that the third eigenvalue remains positive.
Since every point of $\Omega$ has rank at most three (Appendix~\ref{app:structural}),
all points of the backward chain have rank exactly three.
Normalize their kernel vectors by $w_1=1$.
Under the Pearson map, the normalized
fourth kernel coordinate is multiplied by
$d_4/d_1$. At $Q$, this ratio equals $1/\sqrt2<1$.
By continuity, we may choose the neighborhoods so that
\[
\frac{d_4}{d_1}\le q<1.
\]
Consequently, for every $m\ge0$ and $j\ge1$,
\[
|w_4(L_{-m})|
\le q^j|w_4(L_{-(m+j)})|.
\]
The normalized kernel coordinates remain uniformly bounded near $Q$. Letting $j\to\infty$ gives
\[
w_4(L_{-m})=0,\qquad m\ge0.
\]
The first three kernel coordinates remain
strictly positive near $Q$.
Thus the nonfixed exit point $L_0$ belongs
to the positive-support-three sector.
By Proposition~\ref{supportthree}, the
forward orbit of $L_0$ converges to a
fixed matrix of rank at most two or of
type $P$.
Since $\Omega$ is closed and forward
invariant, this limit also belongs to
$\Omega$.
Proposition~\ref{capture1} then implies
convergence of the original orbit,
contradicting our assumption.
\end{proof}

\begin{proof}[Proof of Theorem~\ref{rankthreetheorem}]
If a rank-three orbit undergoes a rank drop, its convergence follows from Theorem~\ref{ranktwotheorem}.
Otherwise, the rank remains three, and Lemma~\ref{compact} ensures that
the kernel support and sign pattern are preserved at every finite iteration.
Up to permutation and overall sign reversal, the four possible cases are
positive support two, positive support three, mixed-sign kernels, and positive full support.
Convergence in these four cases follows from Propositions~\ref{pairglobal}, \ref{supportthree}, \ref{boundary}, and
\ref{fullsupport}, respectively. This completes the proof.
\end{proof}

\section{Proofs for Section~\ref{sec:global}:
Global convergence and fixed points}
\label{app:final}

We first summarize the logical order of the results
used to establish global convergence.
Although the appendices are organized according to
the sections where the results are stated, their
proofs have dependencies that do not follow this order.
The following sequence clarifies these dependencies
and shows that the argument is noncircular.

\begin{enumerate}
\item
Lemmas~\ref{compact} and~\ref{finite} establish
well-posedness, the rank-transition formula,
and the convergence principles involving sign traps
and finite cluster sets
(Appendix~\ref{app:structural}).

\item
Theorem~\ref{ranktwotheorem} establishes
rank-two convergence, including the no-return
property of the fixed-point family $\calC$
(Appendix~\ref{app:ranktwo}).

\item
Lemma~\ref{pairdrift} and Proposition~\ref{pairglobal}
establish convergence in the antipodal sector,
using the preceding structural results and the
rank-two analysis
(Appendix~\ref{app:rankthree}).

\item
The local estimates near $A$, $B$, $P$, $Q$, $T$,
and along $\calC$, together with
Lemmas~\ref{quadratic} and~\ref{exit}
and Proposition~\ref{capture1},
provide the initial boundary-capture results
(Appendix~\ref{app:capture}).
These arguments are established independently
of the remaining rank-three convergence results.

\item
Proposition~\ref{supportthree} establishes
convergence for positive kernel support of size three,
using the antipodal-sector and boundary-capture results
(Appendix~\ref{app:rankthree}).
Lemma~\ref{Qcapture} then establishes capture at $Q$
using Proposition~\ref{supportthree}
(Appendix~\ref{app:capture}).

\item
Lemma~\ref{mu} and Proposition~\ref{boundary}
control mixed-sign kernels and establish convergence
in this sector, using the preceding results
(Appendix~\ref{app:rankthree}).

\item
Lemma~\ref{condition}, together with the
boundary-capture results, completes the convergence
analysis for positive full support
(Appendix~\ref{app:rankthree}).

\item
Finally, Theorem~\ref{main} follows by combining
the rank transition with convergence in all
possible rank and kernel configurations.
Corollary~\ref{fixedpoints} then gives the complete
fixed-point classification.
\end{enumerate}

\begin{proof}[\bf Proof of Theorem~\ref{main}]
By Lemma~\ref{compact}, every legal orbit is well defined
and enters the compact invariant set $\mathcal K_4$.
After its first iteration, the rank is at most three.
Rank-one orbits are stationary, and convergence
of rank-at-most-two orbits follows from
Theorem~\ref{ranktwotheorem}.
Convergence of rank-three orbits is Theorem~\ref{rankthreetheorem}.
Thus, every legal orbit converges.
Since $F$ is continuous on $\mathcal K_4$,
its limit is a legal fixed point.
\end{proof}

\begin{proof}[Proof of Corollary~\ref{fixedpoints}]
The rank-one fixed points are precisely the
nonconstant sign-fixed matrices.
The rank-two classification gives the types
$A$ and $B$ and the continuous family $\calC$,
including all simultaneous row and column
permutations.
For rank three, the strict contraction of $\mu$
rules out fixed points with mixed-sign kernels.
The positive-support-two case admits only $P$,
by Proposition~\ref{pairglobal}.
The positive-support-three case admits only $Q$,
by the strict volume descent in \eqref{Vdescent}.
The positive-full-support case admits only $T$,
by Lemma~\ref{condition}.
There are no rank-four fixed points by the
rank-transition formula.
Conversely, all the listed types are fixed
points, as established by the preceding
classification and direct substitution.
Finally, there are six distinct permutations of
$P$, corresponding to the choice of an antipodal
pair, four distinct permutations of $Q$,
corresponding to the choice of the distinguished
fourth vertex, and one matrix of type $T$.
Thus, there are exactly $6+4+1=11$ labeled
rank-three fixed matrices.
\end{proof}

\begin{proof}[\bf Proof of Theorem~\ref{generic}]
Let $\mathcal E_4^\circ$ denote the positive-definite interior of $\mathcal E_4$, and let
\[
\mathcal V_r=\{R\in\mathcal E_4:\rank R=r\}.
\]
The set $\mathcal V_3$ is a smooth five-dimensional real-analytic manifold. Indeed, the symmetric $4\times4$ matrices with unit diagonal form a six-dimensional affine space, parametrized by their six off-diagonal entries. For $R\in\mathcal V_3$, let $\lambda_1,\lambda_2,\lambda_3>0$ denote its nonzero eigenvalues. The path $(1-\varepsilon)R+\varepsilon I_4$ lies in this affine space and satisfies
\[
\left.\frac{d}{d\varepsilon}\det\bigl((1-\varepsilon)R+\varepsilon I_4\bigr)\right|_{\varepsilon=0}
=\lambda_1\lambda_2\lambda_3>0.
\]
Thus the determinant has nonzero differential within this affine space at every point of $\mathcal V_3$. By continuity of eigenvalues, every symmetric matrix $\widetilde R$ with unit diagonal sufficiently close to $R$ has its three largest eigenvalues strictly positive. If $\det\widetilde R=0$, its remaining eigenvalue must be zero. Hence, locally near $R$, the determinant-zero set consists precisely of rank-three correlation matrices. The equation $\det\widetilde R=0$ therefore imposes one independent constraint on the six off-diagonal entries, giving the local dimension $6-1=5$. Since the determinant is polynomial, the real-analytic implicit function theorem allows one off-diagonal entry to be expressed locally as a real-analytic function of the other five. These five entries provide real-analytic local coordinates on $\mathcal V_3$, establishing the claimed manifold structure.

The rest of the proof is organized as follows. We first show that, near every non-sign fixed point, that is, every legal fixed point that is not a sign-fixed matrix, the set of rank-three initial states whose forward orbits remain in a sufficiently small neighborhood has zero five-dimensional measure in $\mathcal V_3$. We then use the analyticity of the maps $F^k$ to establish rank three at every finite iteration after the first for almost every initial matrix in $\mathcal E_4^\circ$. The submersion property of these maps at almost every initial matrix allows us to transfer the local null-set statements to $\mathcal E_4^\circ$. Finally, global convergence and the fixed-point classification imply that almost every initial matrix converges to a sign-fixed matrix.

\paragraph{Local null sets near rank-three fixed points.}

Consider a rank-three fixed point $R_*$ of type $P$, $Q$, or $T$. The Pearson formula extends smoothly to a sufficiently small neighborhood of $R_*$ in the affine space of symmetric matrices with unit diagonal, because its normalization denominators remain positive there. For every matrix $R$ in this neighborhood, the output is a correlation matrix of rank at most three: since $R$ and $H$ are symmetric and $H^2=H$, the matrix $RHR=(HR)^\top(HR)$ is positive semidefinite of rank at most $\rank H=3$, and the normalization preserves both properties and makes the diagonal equal to one. Since $F(R_*)=R_*$ has rank three, a positive principal minor of order three remains positive for all sufficiently nearby outputs. Thus, after shrinking the neighborhood, $F$ maps it into $\mathcal V_3$. Consequently,
\[
\operatorname{im}DF_{R_*}\subseteq T_{R_*}\mathcal V_3.
\]
In a basis whose first five vectors span $T_{R_*}\mathcal V_3$, the full derivative has the matrix form
\[
\begin{pmatrix}
L_*&b_*\\
0&0
\end{pmatrix},
\]
where $L_*$ represents the restriction of $DF_{R_*}$ to $T_{R_*}\mathcal V_3$. The full six-dimensional spectra calculated in Appendix~\ref{app:capturelocal} each contain exactly one zero eigenvalue. Hence the spectra of the tangent-space restrictions consist of the following five nonzero eigenvalues:
\[
\begin{array}{c|l}
P&
1/\sqrt3,\ 1/\sqrt3,\ 4/\sqrt3,\ 4/\sqrt3,\ 2\\
Q&
3/2,\ 3/2,\ 1/\sqrt2,\ 3/\sqrt2,\ 3/\sqrt2\\
T&
2,\ 2,\ 4/3,\ 4/3,\ 4/3.
\end{array}
\]
All these eigenvalues have modulus different from one, so $P$, $Q$, and $T$ are hyperbolic fixed points on $\mathcal V_3$. At $P$ and $Q$, some directions are contracting and others are expanding, making these points hyperbolic saddles. At $T$, all five directions are expanding, so $T$ is a hyperbolic repeller.
Since all five tangent eigenvalues are nonzero, the restriction of $F$ to $\mathcal V_3$ is a local diffeomorphism near each of these fixed points. The local stable-manifold theorem therefore gives a sufficiently small neighborhood of each point in which the set of rank-three initial states whose entire forward orbits remain in that neighborhood is contained in a local stable manifold. These stable manifolds have dimensions two at $P$, one at $Q$, and zero at $T$. Each dimension is less than five, so the corresponding set of rank-three initial states whose entire forward orbits remain in the neighborhood has zero five-dimensional measure in $\mathcal V_3$.

\paragraph{Rank-two fixed points and transverse contraction.}

We next consider a rank-two fixed point $R_*$ of type $A$, $B$, or in $\calC$. We construct local coordinates in the full six-dimensional affine space of symmetric matrices with unit diagonal, extending the Schur-complement representation of Appendix~\ref{proof_quadratic}.

After relabeling, choose the first two Gram rows to be linearly independent. Fix the common rotation and reflection so that these rows are $(1,0)$ and $(\cos\theta_2,\sin\theta_2)$, with $0<\theta_2<\pi$. For
\[
\xi=(\theta_2,\theta_3,\theta_4)
\]
near its value $\xi_*$ at $R_*$ and any sufficiently small symmetric matrix $E\in\operatorname{Sym}_2$, put
\[
X=
\begin{pmatrix}
1&0\\
\cos\theta_2&\sin\theta_2\\
\sqrt{1-E_{11}}\cos\theta_3&\sqrt{1-E_{11}}\sin\theta_3\\
\sqrt{1-E_{22}}\cos\theta_4&\sqrt{1-E_{22}}\sin\theta_4
\end{pmatrix},
\qquad
Z=
\begin{pmatrix}
0_{2\times2}\\
I_2
\end{pmatrix},
\]
and define
\[
R=XX^\top+ZEZ^\top.
\]
This matrix has unit diagonal. Here $E$ is allowed to be any sufficiently small symmetric matrix; positive semidefiniteness is imposed only when restricting to correlation matrices.

These parameters give genuine local coordinates. To see this, write $X=\binom{U}{V}$, where $U$ consists of the first two rows and is invertible. The leading block of $R$ determines $\theta_2$ and hence $U$. The remaining parameters are recovered from
\[
V=R_{\{3,4\},\{1,2\}}U^{-\top},
\qquad
E=R_{\{3,4\},\{3,4\}}-VV^\top.
\]
The two rows of $V$ remain nonzero near $R_*$, so their directions determine $\theta_3$ and $\theta_4$ through local angular coordinates. Thus the correspondence between $R$ and $(\xi,E)$ is locally real analytic in both directions.

Since the leading block $UU^\top$ is positive definite, the Schur-complement identities give
\[
R\succeq0\quad\Longleftrightarrow\quad E\succeq0,
\qquad
\rank R=2+\rank E.
\]
In particular, $E=0$ describes the rank-two stratum, with $\xi$ providing its three local coordinates. Rank-three correlation matrices correspond exactly to $E\succeq0$ with $\rank E=1$.

The Pearson formula is real analytic on a sufficiently small ambient neighborhood of $R_*$, because its normalization denominators remain positive. Since $F(R_*)=R_*$, the same coordinate chart can also be used for the updated matrices. The exact Schur-complement update \eqref{Eprime} is
\[
E'=D_{\mathrm{tail}}^{-1}EWE D_{\mathrm{tail}}^{-1}.
\]
This algebraic identity remains valid for arbitrary sufficiently small symmetric $E$: the inverses and normalization factors used in its derivation remain well defined. Moreover, $W$ and $D_{\mathrm{tail}}^{-1}$ are smooth and bounded in this neighborhood. Consequently,
\[
E'=O(\|E\|^2),
\]
uniformly for nearby angular coordinates. Thus the derivative of the transverse update vanishes at $E=0$.

Let $A_2$ denote the derivative of the restriction of $F$ to the rank-two stratum at $R_*$. In the coordinate order $(\xi,E_{11},E_{12},E_{22})$, the full derivative therefore has the block form
\[
\begin{pmatrix}
A_2&B_0\\
0&0
\end{pmatrix},
\]
where $B_0$ is a $3\times3$ matrix describing the possible linear dependence of the angular update on $E$.

For $A$ and $B$, this block structure shows that the three nonzero eigenvalues of the full derivative calculated in Appendix~\ref{app:capturelocal} are precisely the eigenvalues of $A_2$. The same appendix gives the rank-two tangent spectrum along $\calC$. Hence
\[
\begin{array}{c|l}
A&1/\sqrt2,\ \sqrt2,\ 3/\sqrt2\\
B&\eta,\ \eta,\ L,\qquad 0<\eta<1<L\\
\calC&1,\ 1+6t^2,\ 2-6t^2,\qquad 0\le t\le1/3.
\end{array}
\]
All these eigenvalues are nonzero, so $A_2$ is invertible. Every such fixed point also has at least one expanding direction within the rank-two stratum. In particular, along $\calC$ we have $2-6t^2\ge4/3>1$, including at the square endpoint.

\paragraph{The center-stable graph and dimension count.}

We work in the full ambient coordinate neighborhood constructed above, allowing $E$ to be any sufficiently small symmetric matrix. The Pearson formula is smooth on this neighborhood because its normalization denominators remain positive. Translate the angular coordinates so that $R_*$ corresponds to the origin, and write
\[
x=\xi-\xi_*,
\qquad
e=(E_{11},E_{12},E_{22})^\top.
\]
The derivative in these coordinates is
\[
\begin{pmatrix}
A_2&B_0\\
0&0
\end{pmatrix}.
\]
All eigenvalues of $A_2$ listed above are nonzero, so $A_2$ is invertible. The linear change of coordinates
\[
\widehat x=x+A_2^{-1}B_0e
\]
leaves $E$ unchanged and transforms the linear part of the update into
\[
\widehat x'=A_2\widehat x,\qquad e'=0.
\]

Let $u\ge1$ be the number of eigenvalues of $A_2$ with modulus greater than one, counted with algebraic multiplicity. Split $\widehat x$ into coordinates $s\in\mathbb R^{3-u}$ and $y\in\mathbb R^u$ along the invariant generalized eigenspaces corresponding to eigenvalues of modulus at most one and greater than one, respectively. Setting $v=(s,e)\in\mathbb R^{6-u}$ and writing $\rho(M)$ for the spectral radius of a square matrix $M$ (not the parameter $\rho$ of type $B$), we obtain
\[
v'=Cv+f(v,y),\qquad
y'=A_u y+g(v,y),
\]
where
\[
\rho(C)\le1,\qquad
\rho(A_u^{-1})<1,
\]
and
\[
f(0)=g(0)=0,\qquad Df(0)=Dg(0)=0.
\]
All coordinate changes made so far preserve $E$.

We now construct a Lipschitz graph containing every initial state whose entire forward orbit remains in a sufficiently small neighborhood of the origin. Choose
\[
1<\gamma<\rho(A_u^{-1})^{-1}.
\]
By choosing equivalent norms on the two coordinate spaces, we may arrange that
\[
a:=\|C\|<\gamma,
\qquad
b:=\|A_u^{-1}\|<\gamma^{-1}.
\]
Use the product norm
\[
\|(v,y)\|=\max\{\|v\|,\|y\|\}.
\]
Multiplying the nonlinear terms by a smooth cutoff supported in a sufficiently small neighborhood gives globally defined functions, still denoted by $f$ and $g$, whose Lipschitz constants are at most $\delta$, where $\delta>0$ can be made arbitrarily small. This is possible because the nonlinear terms and their first derivatives vanish at the origin. The cutoff leaves the original map unchanged on a smaller neighborhood.

Consider the Banach space of sequences
\[
\mathcal X_\gamma
=
\left\{
\mathbf z=((v_k,y_k))_{k\ge0}:
\|\mathbf z\|_\gamma
:=
\sup_{k\ge0}\gamma^{-k}
\max\{\|v_k\|,\|y_k\|\}<\infty
\right\}.
\]
The choice $\gamma>1$ ensures that every bounded forward sequence belongs to this space. For each prescribed initial value $v_0=\bar v$, define an operator $\mathcal T_{\bar v}$ by
\[
\begin{aligned}
(\mathcal T_{\bar v}\mathbf z)^v_k
&=
C^k\bar v+
\sum_{j=0}^{k-1}C^{k-1-j}f(v_j,y_j),\\
(\mathcal T_{\bar v}\mathbf z)^y_k
&=
-\sum_{j=k}^{\infty}A_u^{k-1-j}g(v_j,y_j).
\end{aligned}
\]
The first sum is empty when $k=0$. The second sum converges absolutely because $\gamma b<1$.
The geometric-series estimates
\[
\gamma^{-k}\sum_{j=0}^{k-1}a^{k-1-j}\gamma^j
\le\frac1{\gamma-a},
\qquad
\gamma^{-k}\sum_{j=k}^{\infty}b^{j-k+1}\gamma^j
=\frac{b}{1-\gamma b}
\]
show that
\[
\begin{aligned}
\|\mathcal T_{\bar v}\mathbf z\|_\gamma
&\le \|\bar v\|+q\|\mathbf z\|_\gamma,\\
\|\mathcal T_{\bar v}\mathbf z-\mathcal T_{\bar v}\widetilde{\mathbf z}\|_\gamma
&\le q\|\mathbf z-\widetilde{\mathbf z}\|_\gamma,
\end{aligned}
\]
where
\[
q=\delta\max\left\{\frac1{\gamma-a},\frac{b}{1-\gamma b}\right\}.
\]
Choose the cutoff neighborhood sufficiently small that $q<1$. The contraction mapping theorem then gives, for every $\bar v$, a unique fixed sequence $\mathbf z(\bar v)\in\mathcal X_\gamma$.

The fixed sequence depends Lipschitz continuously on $\bar v$. Indeed, the homogeneous terms satisfy
\[
\sup_{k\ge0}\gamma^{-k}\|C^k(\bar v-\widetilde v)\|
\le\|\bar v-\widetilde v\|,
\]
and hence
\[
\|\mathbf z(\bar v)-\mathbf z(\widetilde v)\|_\gamma
\le\frac{\|\bar v-\widetilde v\|}{1-q}.
\]
Therefore,
\[
\psi(\bar v):=y_0(\bar v)
\]
defines a Lipschitz function, with $\psi(0)=0$.

We next verify the required containment property. Let $\{(v_k,y_k)\}_{k\ge0}$ be an orbit whose entire forward trajectory stays in a sufficiently small bounded neighborhood on which the cutoff has not changed the map. This orbit belongs to $\mathcal X_\gamma$. Iterating the equation for $v_k$ gives the first fixed-point identity defining $\mathcal T_{v_0}$. For the unstable coordinates, repeated substitution gives
\[
y_k
=
A_u^{-N}y_{k+N}
-
\sum_{\ell=0}^{N-1}A_u^{-\ell-1}g(v_{k+\ell},y_{k+\ell}).
\]
Since the orbit is bounded and $b<\gamma^{-1}<1$, the first term tends to zero as $N\to\infty$. Thus the second fixed-point identity also holds. By uniqueness of the fixed sequence,
\[
y_0=\psi(v_0).
\]
Applying the same argument to every forward tail gives $y_k=\psi(v_k)$ for all $k\ge0$. Hence every such orbit lies on the Lipschitz graph
\[
y=\psi(v).
\]

It remains to restrict this graph to rank-three correlation matrices. Since $E$ has been preserved throughout the coordinate changes, these matrices satisfy
\[
E\succeq0,\qquad \rank E=1.
\]
Every such $E$ can be written as
\[
E=zz^\top,\qquad z=(z_1,z_2)^\top\in\mathbb R^2\setminus\{0\}.
\]
Writing
\[
e(z)=(z_1^2,z_1z_2,z_2^2)^\top,
\]
the rank-three part of the graph is therefore parametrized, within the coordinate neighborhood, by
\[
(s,z)\longmapsto
\bigl((s,e(z)),\psi(s,e(z))\bigr),
\qquad
s\in\mathbb R^{3-u},\quad z\in\mathbb R^2\setminus\{0\},
\]
followed by the smooth inverse coordinate map back to $R$.
This parametrization is locally Lipschitz and has
\[
(3-u)+2=5-u<5
\]
parameters. Cover its parameter domain by countably many relatively compact patches on which the parametrization is Lipschitz. Each image has zero five-dimensional Hausdorff measure: on a bounded patch of parameter dimension $d=5-u$, a grid of mesh $\varepsilon$ gives $O(\varepsilon^{-d})$ image sets of diameter $O(\varepsilon)$, whose total fifth powers of diameters are $O(\varepsilon^{5-d})\to0$. Consequently, the rank-three initial states whose entire forward orbits remain in the chosen neighborhood have zero five-dimensional measure in $\mathcal V_3$.

The construction applies at every rank-two non-sign fixed point. At the square endpoint of $\calC$, the tangent eigenvalues are $1,1,2$, so $u=1$ and the set of rank-three initial states whose entire forward orbits remain in the chosen neighborhood is contained in a countable union of Lipschitz images of subsets of $\mathbb R^4$.
The neighborhoods, norms, and cutoff may depend on $R_*$; no uniform spectral gap along the whole family $\calC$ is required.

\paragraph{A countable cover of the non-sign fixed points.}

Since the non-sign fixed-point set is compact, we may cover it by countably many sufficiently small open neighborhoods of the types just described. Let $N_j\subset\mathcal V_3$ denote the set of rank-three initial states whose entire forward orbit remains in the $j$th neighborhood. By the preceding arguments, each $N_j$ has zero five-dimensional measure.

\paragraph{Analytic iterates and the rank of their derivatives.}

It remains to transfer these null-set statements to initial matrices in $\mathcal E_4^\circ$. For $k\ge1$, put
\[
\Phi_k(R)=F^k(R).
\]
The Pearson formula extends real analytically to an ambient neighborhood of every legal correlation matrix, since its normalization denominators remain positive there. Every finite iterate is legal, so each composition $\Phi_k$ is real analytic on $\mathcal E_4^\circ$. Moreover,
\[
\rank\Phi_k(R)\le3.
\]
Let $T=\frac43H$. Then $F(I_4)=T$ and $F(T)=T$. The Pearson formula satisfies
\[
F(aR+bJ)=F(R),\qquad a>0,
\]
whenever both sides are defined. Taking $a=4/3$ and $b=-1/3$, and using $T=\frac43I_4-\frac13J$, gives
\[
F\left(T+\frac43\varepsilon Z\right)=F(I_4+\varepsilon Z)
\]
for every symmetric zero-diagonal matrix $Z$ and all sufficiently small $\varepsilon$. Differentiating at $\varepsilon=0$ yields
\[
DF_{I_4}=\frac43DF_T
\]
on the six-dimensional space of symmetric zero-diagonal variations.
Since every iterate of $I_4$ after the first equals $T$, the chain rule gives
\[
D\Phi_k(I_4)=(DF_T)^{k-1}DF_{I_4}=\frac43(DF_T)^k.
\]
The full six-dimensional derivative $DF_T$ has eigenvalues
\[
0,\quad 2,\quad 2,\quad 4/3,\quad 4/3,\quad 4/3.
\]
Its zero eigenvalue is simple and its other five eigenvalues are nonzero. Consequently,
\[
\rank D\Phi_k(I_4)=5,\qquad k\ge1.
\]
Fix $k\ge1$. Since $D\Phi_k(I_4)$ has rank five, at least one of its $5\times5$ minors is nonzero. The corresponding minor of $D\Phi_k(R)$ is a real-analytic function on the connected open set $\mathcal E_4^\circ$ and is not identically zero. Its zero set therefore has Lebesgue measure zero. Every point where $\rank D\Phi_k(R)<5$ belongs to this zero set. Thus,
\[
\left\{R\in\mathcal E_4^\circ:\rank D\Phi_k(R)<5\right\}
\]
has Lebesgue measure zero.

\paragraph{Rank three at every finite iteration.}

A principal minor of order three of $\Phi_k(I_4)=T$ is positive. As the corresponding minor of $\Phi_k(R)$ is real analytic and not identically zero, its zero set is null. Hence, using $\rank\Phi_k(R)\le3$, we obtain
\[
\rank\Phi_k(R)=3
\]
for almost every $R\in\mathcal E_4^\circ$.
Taking the countable intersection of these full-measure sets over $k\ge1$ shows that
\[
\rank R_k=3,\qquad k\ge1,
\]
for almost every initial matrix in $\mathcal E_4^\circ$.

\paragraph{Pulling back the local null sets.}

At points where $\Phi_k(R)$ has rank three and $D\Phi_k(R)$ has rank five, the map $\Phi_k$ is a submersion into $\mathcal V_3$: a positive principal minor of order three of $\Phi_k(R)$ remains positive nearby and, since $\rank\Phi_k\le3$, $\Phi_k$ maps a neighborhood of $R$ into $\mathcal V_3$; the rank-five derivative is then onto the five-dimensional tangent space of $\mathcal V_3$. The exceptional set of initial matrices where either condition fails has Lebesgue measure zero, by the preceding arguments.
Cover the remaining regular set by countably many submersion charts. In each chart, $\Phi_k$ is represented by a projection from six coordinates onto five. The coordinate changes and their inverses are locally Lipschitz, so they preserve null sets in the respective dimensions. Since $N_j$ has zero five-dimensional measure in $\mathcal V_3$, Fubini's theorem implies that its inverse image within the chart has six-dimensional Lebesgue measure zero.
Taking the countable union over these charts shows that the inverse image of $N_j$ within the regular set is null. Its remaining part is contained in the null exceptional set. Hence
\[
\Phi_k^{-1}(N_j)
\]
has Lebesgue measure zero in $\mathcal E_4^\circ$ for every $j$ and $k\ge1$.

\paragraph{Conclusion using global convergence.}

By Theorem~\ref{main}, every legal orbit converges to a fixed point, and Corollary~\ref{fixedpoints} gives the complete fixed-point classification. Suppose $R_0\in\mathcal E_4^\circ$, with $\rank R_k=3$ for every $k\ge1$, and the orbit converges to a non-sign fixed point. Its tail must remain in one of the neighborhoods above, so $R_k\in N_j$ for some $j$ and some $k\ge1$. Consequently, its initial matrix belongs to
\[
\bigcup_{j\ge1}\bigcup_{k\ge1}\Phi_k^{-1}(N_j),
\]
a countable union of null sets.
Together with the previously established almost-everywhere rank-three property, this shows that, for Lebesgue-almost every initial matrix in $\mathcal E_4^\circ$, the orbit converges to a sign-fixed matrix and has rank three at every finite iteration after the first.
Finally, every matrix in $\mathcal E_4\setminus\mathcal E_4^\circ$ has zero determinant. The determinant is a polynomial in the six off-diagonal entries and is not identically zero, since $\det I_4=1$. Thus this boundary has Lebesgue measure zero. The conclusions therefore hold for Lebesgue-almost every $R_0\in\mathcal E_4$.
\end{proof}

\end{document}